\documentclass[11pt]{article}
\usepackage[T1]{fontenc}
\usepackage{lmodern,amsmath,amssymb,amsthm,mathtools,microtype,indentfirst}
\usepackage[margin=1in]{geometry}
\usepackage{booktabs,array,enumitem}
\usepackage{multicol,needspace}
\usepackage{tikz}
\usetikzlibrary{arrows.meta,positioning,calc,fit,shapes.geometric}
\usepackage[colorlinks=true,linkcolor=blue,urlcolor=blue,citecolor=blue]{hyperref}
\hypersetup{pdftitle={A proof of the Conformability Conjecture},pdfauthor={Guantao Chen, Frederic Folz and Songling Shan}}
\newtheorem{theorem}{Theorem}[section]
\newtheorem{lemma}[theorem]{Lemma}
\newtheorem{corollary}[theorem]{Corollary}
\theoremstyle{remark}
\newcommand{\defi}{\operatorname{def}_{\Delta}}
\newcommand{\Pal}{\mathcal P}
\setlist[enumerate]{label=(\arabic*)}
\title{A proof of the Conformability Conjecture}
\author{Guantao Chen \thanks{Georgia State
		University, Department of Mathematics and Statistics,  Atlanta, GA 30303, USA. Email: \href{mailto:gchen@gsu.edu}{\texttt{gchen@gsu.edu}}.  Partially supported by NSF grant DMS-2154331.}
	\quad
	Frederic Folz\thanks{Altifina Discovery Lab,
		66802 \"Uberherrn, Germany. Email:
		\href{mailto:research@altifina.com}{\texttt{research@altifina.com}}.}
	\quad
	Songling Shan\thanks{Auburn University, Department of Mathematics
		and Statistics, Auburn, AL 36849, USA. Email:
		\href{mailto:szs0398@auburn.edu}{\texttt{szs0398@auburn.edu}}.
		Partially supported by NSF grant DMS-2451895.}}
\date{\today}
\begin{document}
\maketitle
\begin{abstract}
A graph $H$ of maximum degree $\Delta$ is conformable if it has a proper $(\Delta+1)$-vertex-coloring in which at most $\sum_{v\in V(H)}(\Delta-d_H(v))$ classes have parity opposite to $|V(H)|$, counting empty classes. We prove the corrected Conformability Conjecture for all sufficiently large graphs. Specifically, let $G$ have sufficiently large order $n$ and maximum degree $\Delta\ge(n+1)/2$. Then $G$ has a total $(\Delta+1)$-coloring if and only if every subgraph $H\subseteq G$ with $\Delta(H)=\Delta$ is conformable and, when $\Delta$ is even, $G$ contains no subgraph obtained from $K_{\Delta+1}$ by subdividing one edge once. The degree bound is sharp. As a consequence, every sufficiently large graph of order $n$ and maximum degree $\Delta\ge(n-1)/2$ satisfies the Total Coloring Conjecture, namely $\chi''(G)\le\Delta+2$.
\end{abstract}

\begingroup
\small
\setlength{\columnsep}{1.5em}
\hyphenpenalty=10000
\begin{multicols}{2}[\section*{\normalsize Contents}]
\makeatletter
\renewcommand{\ref}[1]{\getrefnumber{#1}}
\@starttoc{toc}
\makeatother
\end{multicols}
\endgroup
\clearpage

\section{Introduction}
All graphs are finite and simple unless stated otherwise. A \emph{total coloring} of a graph $G$ is a coloring of $V(G)\cup E(G)$ in which adjacent vertices receive different colors, adjacent edges receive different colors, and the color of each edge differs from the colors of its ends. The least number of colors in a total coloring is the \emph{total chromatic number} $\chi''(G)$. If $G$ has maximum degree $\Delta$, then a vertex of degree $\Delta$ together with its incident edges requires $\Delta+1$ colors. Behzad~\cite{Behzad65} and Vizing~\cite{Vizing68} independently conjectured that one additional color always suffices.

\medskip\noindent\textbf{Total Coloring Conjecture (Behzad--Vizing).} Every graph $G$ satisfies
\[
   \chi''(G)\le \Delta(G)+2.
\]
\medskip

A graph with $\chi''(G)=\Delta+1$ is \emph{Type~1}, while a graph with $\chi''(G)=\Delta+2$ is \emph{Type~2}. McDiarmid and S\'anchez-Arroyo~\cite{MSA94} proved that determining the total chromatic number is NP-hard even for $k$-regular bipartite graphs, for every fixed $k\ge3$. Chetwynd and Hilton~\cite{CH88} introduced conformability to distinguish Type~1 and Type~2 graphs when the maximum degree is large compared with the order.

Fix a color $i$ in a total $(\Delta+1)$-coloring of $G$. A vertex misses $i$ if $i$ occurs on neither the vertex nor an incident edge. The vertices of $G$ are partitioned into the vertices of color $i$, the ends of edges of color $i$, and the vertices missing $i$. The edges of color $i$ form a matching, so the second set has even size. Thus if the size of the vertex class of $i$ has parity opposite to $|V(G)|$, then an odd number of vertices are missing $i$. Exactly $\Delta-d_G(v)$ colors occur on neither $v$ nor any edge at $v$.

For a graph $H$ of maximum degree at most $\Delta$, define its \emph{deficiency relative to $\Delta$} by
\[
 \defi(H)=\sum_{v\in V(H)}(\Delta-d_H(v))=\Delta|V(H)|-2e(H).
\]
A vertex $v$ is \emph{full} if $d_H(v)=\Delta$ and \emph{deficient} otherwise. Its deficiency is $\Delta-d_H(v)$.
Consider a proper vertex-coloring of $H$ with colors in $\{1,\ldots,\Delta+1\}$, and count the classes whose size has parity opposite to $|V(H)|$. Empty classes are included. We say that $H$ is \emph{conformable relative to $\Delta$} if some such coloring has at most $\defi(H)$ classes of the opposite parity. When $\Delta(H)=\Delta$, this is the usual notion of conformability. Restricting a total $(\Delta+1)$-coloring of $G$ to a subgraph of maximum degree $\Delta$ shows that the subgraph is conformable. Pint\'er~\cite[Theorem~2]{Pinter26} proved that deciding conformability is NP-complete even for connected regular graphs of odd order $n$ with $\Delta\ge n/2$.

Chetwynd and Hilton originally conjectured that a graph $G$ with maximum degree $\Delta\ge (|V(G)|+1)/2$ is Type~1 if and only if every subgraph of $G$ with maximum degree $\Delta$ is conformable. Chen and Fu~\cite{ChenFu92} found one further obstruction. When $\Delta$ is even, the graph obtained from $K_{\Delta+1}$ by subdividing exactly one edge once is conformable but Type~2. Hamilton, Hilton and Hind~\cite{HHH96} conjectured that these are the only obstructions when $\Delta\ge (|V(G)|+1)/2$. We call a graph $G$ of maximum degree at most $\Delta$ \emph{admissible} if every subgraph of $G$ with maximum degree $\Delta$ is conformable and, when $\Delta$ is even, $G$ contains no subgraph obtained from $K_{\Delta+1}$ by subdividing exactly one edge once.

For regular graphs of odd order $n$, Chetwynd, Hilton and Zhao~\cite[Theorem~2]{CHZ91} proved the conjecture when $\Delta\ge(\sqrt7/3)n$. Chew~\cite[Theorem~3]{Chew96} lowered the bound to $\Delta>((\sqrt{37}-1)/6)n$. In both results, such a graph is Type~1 if and only if it is conformable. We prove the corrected conjecture throughout its proposed degree range for all sufficiently large graphs of either parity, without a regularity assumption.

\begin{theorem}\label{thm:main}
There is an integer $n_0$ such that the following holds. Let $G$ be a graph on $n\ge n_0$ vertices with maximum degree $\Delta\ge(n+1)/2$. Then $G$ has a total $(\Delta+1)$-coloring if and only if it is admissible.
\end{theorem}

The degree bound is sharp. For every even $r\ge4$, the graph $K_{r,r}$ is admissible and has total chromatic number $r+2$, as noted by Hilton and Hind~\cite[p.~205]{HiltonHind02}. These examples have $\Delta=n/2$.

Theorem~\ref{thm:main} also gives a wider range for the Total Coloring Conjecture. Hilton and Hind~\cite{HiltonHind93} proved it when $\Delta(G)\ge3|V(G)|/4$. Dalal, McDonald and Shan~\cite{DMS25} proved that every graph satisfies $\chi''(G)\le\Delta(G)+2\lceil |V(G)|/(\Delta(G)+1)\rceil$, giving $\chi''(G)\le\Delta+4$ when $\Delta\ge |V(G)|/2$. For every fixed $\varepsilon>0$, they also proved the conjecture for sufficiently large regular graphs with $\Delta\ge(1/2+\varepsilon)|V(G)|$. Henderschedt, McDonald and Shan~\cite{HMS25} extended this to sufficiently large graphs with $\delta(G)\ge(1/2+\varepsilon)|V(G)|$. The following corollary assumes only $\Delta\ge(n-1)/2$.

\begin{corollary}\label{cor:total}
Let $n_0$ be as in Theorem~\ref{thm:main}, and let $G$ be a graph on $n\ge n_0$ vertices with maximum degree $\Delta\ge(n-1)/2$. Then
\[
   \chi''(G)\le\Delta+2.
\]
\end{corollary}

Our proof first colors the vertices and some edges. At each vertex, the colors still needed on the uncolored incident edges form its remaining palette. We choose the partial coloring so that these palettes satisfy the parity or balance conditions in the prescribed-palette theorem of Chen, Folz and Shan~\cite[Theorem~2.3]{Sharp}, stated as Theorem~\ref{thm:palettes} below. That theorem completes the edge-coloring.

\smallskip\noindent\textbf{Notation.}
All auxiliary multigraphs are loopless, and parallel edges are counted with multiplicity. We write $e(G)=|E(G)|$ for the number of edges of $G$.
We write $[r]=\{1,\ldots,r\}$, $a^+=\max\{a,0\}$, and $A\oplus B=(A\setminus B)\cup(B\setminus A)$. A $k$-vertex-coloring or $k$-edge-coloring uses colors from $[k]$, allowing empty classes. For disjoint $A,B\subseteq V(G)$, let $G[A,B]$ be the graph on $A\cup B$ consisting of the edges between $A$ and $B$. Write $e_G(A,B)=e(G[A,B])$ and $e_G(A)=e(G[A])$.

For $S\subseteq V(G)$, let $N_G(S)$ be the set of vertices outside $S$ with a neighbor in $S$, and let $\partial_G(S)$ be the edge cut consisting of all edges with exactly one end in $S$. Write $N_G(v)=N_G(\{v\})$ and $d_G(v,S)=|N_G(v)\cap S|$. For a matching $M$, let $V(M)$ be the set of vertices incident with an edge of $M$.

For a graph $H$ and $S\subseteq V(H)$, write $\defi(H;S)=\sum_{v\in S}(\Delta-d_H(v))$ for the deficiency on $S$ measured in $H$. Thus $\defi(H[S])=\defi(H;S)+e_H(S,V(H)\setminus S)$.

In Section~\ref{sec:mainproof} we prove Corollary~\ref{cor:total} and deduce Theorem~\ref{thm:main} from three completion theorems. Section~\ref{sec:tools} gives the matching and coloring results used in their proofs. We prove the completion theorems for two cores, one core, and a bipartite core in Sections~\ref{sec:two}, \ref{sec:one-core}, and~\ref{sec:bipartite}, respectively.

The main results of this paper have been formally verified in Lean 4 (v4.12.0). The complete formalization is available on GitHub at \url{https://github.com/Altifina-Dev/conformability-lean}.

\section{Proof of Theorem~\ref{thm:main}}\label{sec:mainproof}
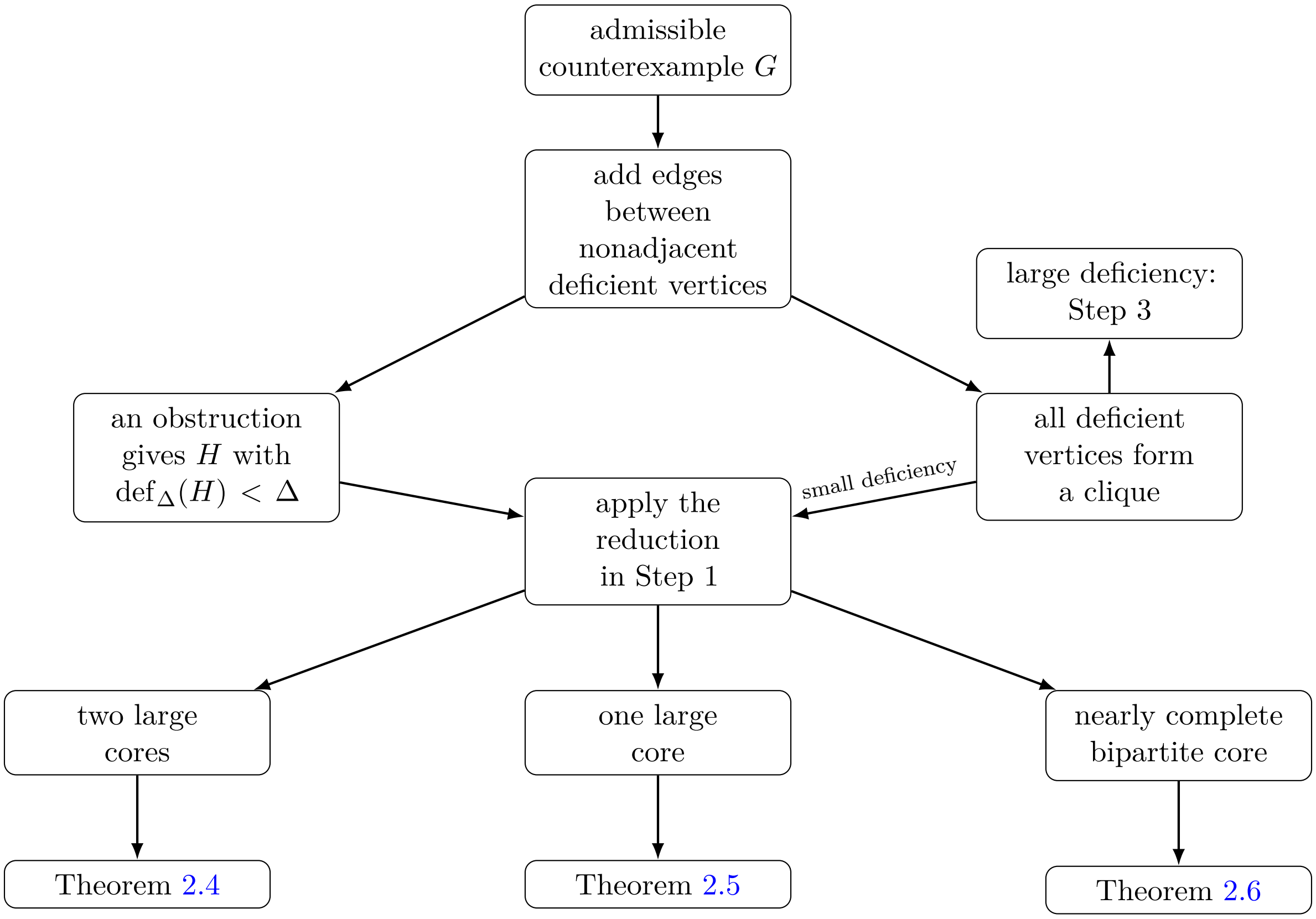
\begin{figure}[ht]
\centering
\begin{tikzpicture}[scale=.92,transform shape,
  node distance=7mm and 11mm,
  box/.style={draw,rounded corners,align=center,inner sep=5pt,text width=31mm},
  arr/.style={-{Latex[length=2mm]},thick}
]
\node[box] (g) {admissible counterexample $G$};
\node[box,below=of g] (add) {add edges between\\nonadjacent deficient vertices};
\node[box,below left=11mm and 24mm of add] (small) {an obstruction\\gives $H$ with\\$\defi(H)<\Delta$};
\node[box,below right=11mm and 24mm of add] (clique) {all deficient\\vertices form\\a clique};
\node[box,above=7mm of clique] (large) {large deficiency:\\Step~3};
\node[box,below=22mm of add] (structure) {apply the reduction\\in Step~1};
\node[box,below left=11mm and 33mm of structure] (two) {two large\\cores};
\node[box,below=11mm of structure] (one) {one large\\core};
\node[box,below right=11mm and 33mm of structure] (bip) {nearly complete\\bipartite core};
\node[box,below=11mm of two] (p2) {Theorem~\ref{thm:two}};
\node[box,below=11mm of one] (p1) {Theorem~\ref{thm:one}};
\node[box,below=11mm of bip] (p3) {Theorem~\ref{thm:bip}};
\draw[arr] (g)--(add);
\draw[arr] (add)--(small);
\draw[arr] (add)--(clique);
\draw[arr] (small)--(structure);
\draw[arr] (clique)--(large);
\draw[arr] (clique)--node[above,sloped,font=\scriptsize]{small deficiency}(structure);
\draw[arr] (structure)--(one);
\draw[arr] (structure)--(two);
\draw[arr] (structure)--(bip);
\draw[arr] (one)--(p1);
\draw[arr] (two)--(p2);
\draw[arr] (bip)--(p3);
\end{tikzpicture}
\caption{The proof of Theorem~\ref{thm:main}. Step~1 handles small deficiency. In the large-deficiency case, Step~3 uses the one-core theorem if few edges leave the clique of deficient vertices. Otherwise it constructs a regular supergraph.}
\label{fig:proof-architecture}
\end{figure}

We add as many edges as possible to an admissible graph $G$ while preserving its maximum degree and admissibility. If two deficient vertices remain nonadjacent, adding their edge creates an obstruction from which we obtain an induced subgraph of small deficiency. Otherwise the deficient vertices form a clique. Figure~\ref{fig:proof-architecture} shows how these cases lead to the three completion theorems.

\Needspace{14\baselineskip}
\subsection{Conformability, padding, and the proof of Corollary~\ref{cor:total}}\label{sec:elementary}
We use the parity of the deficiency to show that an admissible graph can be enlarged to order $2\Delta-1$ by adding isolated vertices.
\begin{lemma}\label{lem:parity}
Let $\Delta$ be a nonnegative integer, and let $H$ be a graph with $\Delta(H)\le\Delta$. In any proper $(\Delta+1)$-vertex-coloring of $H$, let $p$ be the number of color classes whose parity is opposite to $|V(H)|$, including empty classes. Then $p\equiv\defi(H)\pmod2$. If $\defi(H)\ge\Delta$, every such coloring is conformable relative to $\Delta$.
\end{lemma}
\begin{proof}
Let $V_1,\ldots,V_{\Delta+1}$ be the color classes. Exactly $p$ of the integers $|V(H)|-|V_i|$ are odd. Thus
\[
 p\equiv\sum_i\bigl(|V(H)|-|V_i|\bigr)=\Delta|V(H)|\equiv\defi(H)\pmod2 .
\]
If $p>\defi(H)\ge\Delta$, then $p\ge\Delta+2$ by parity, contrary to $p\le\Delta+1$.
\end{proof}

We use classes of size one or two to control the number of classes of each parity.
\begin{lemma}\label{lem:pairs}
Let $k$ be a positive integer, and let $G$ be a simple graph with
$\Delta(G)\le k-1$ and $n=|V(G)|\le2k$.
Then $G$ has a proper $k$-vertex-coloring whose classes consist of
$(n-k)^+$ pairs, $n-2(n-k)^+$ singletons, and $(k-n)^+$ empty classes.
\end{lemma}
\begin{proof}
We construct the required vertex-coloring with $k$ colors. If $n\le k$, give each vertex a different color. Thus suppose $n>k$. It suffices to partition $V(G)$ into $n-k$ pairs of nonadjacent vertices and $2k-n$ singletons.

Among partitions with these class sizes, choose one with as few adjacent pairs as possible.
Suppose $u,v$ form an adjacent pair. Since $e_G(\{u,v\},V(G)\setminus\{u,v\})=d_G(u)+d_G(v)-2\le 2k-4$, one of the other $k-1$ classes, say $A$, satisfies $e_G(A,\{u,v\})\le1$.
Pair each vertex of $A$ with a distinct nonneighbor in $\{u,v\}$, leaving a singleton if $|A|=1$.
This preserves the class sizes and reduces the number of adjacent pairs, a contradiction.
\end{proof}

\begin{lemma}\label{lem:conformability}
Let $G$ be a graph of order $n\le2\Delta-1$ and maximum degree $\Delta$. Then the following hold.
\begin{enumerate}[ref=(\arabic*)]
\item\label{lem:padding} If $G$ is admissible, then adding isolated vertices to $G$ to reach order $2\Delta-1$ preserves admissibility.
\item\label{lem:small-def} If $G$ is nonconformable and $\Delta\ge3$, then $\defi(G)\le\Delta-3$.
\end{enumerate}
\end{lemma}
\begin{proof}
(1) It suffices to check subgraphs containing an added vertex. Any such subgraph of maximum degree $\Delta$ has deficiency at least $\Delta$, so Lemma~\ref{lem:parity} applies. A copy of the connected graph obtained from $K_{\Delta+1}$ by subdividing exactly one edge once cannot contain an added isolated vertex.

\smallskip\noindent(2) Suppose $\defi(G)\ge\Delta-2$. We show that $G$ is conformable. If $n$ is odd, Lemma~\ref{lem:pairs} gives a coloring with $n-\Delta-1\le\defi(G)$ even classes, as required.

Thus suppose $n$ is even. We need a coloring with at most $\defi(G)$ odd classes. Let $M$ be a maximum matching in $\overline G$, and set $T=V(G)\setminus V(M)$. Since $\defi(G)\ge\Delta-2>0$, $G$ is not complete and $M\ne\varnothing$. Lemma~\ref{lem:pairs} gives $n-\Delta-1$ disjoint nonedges, so $|M|\ge n-\Delta-1$. Hence the edges of $M$ and the singletons of $T$ form $n-|M|\le\Delta+1$ color classes. Suppose this coloring is not conformable. Its odd classes are the singletons in $T$, so Lemma~\ref{lem:parity} gives $|T|\ge\defi(G)+2\ge\Delta$. Since $|T|+|M|\le\Delta+1$ and $|M|\ge1$, we have $|T|=\Delta$ and $M=\{xy\}$ for some $xy\notin E(G)$. By maximality of $M$ in $\overline G$, the set $T$ is a clique in $G$. Thus $d_G(t,\{x,y\})\le1$ for every $t\in T$, and
\[
 d_G(x)+d_G(y)=e_G(\{x,y\},T)\le |T|=\Delta.
\]
Hence $\defi(G)\ge 2\Delta-d_G(x)-d_G(y)\ge |T|$, contrary to $|T|\ge\defi(G)+2$.
\end{proof}

\begin{proof}[Proof of Corollary~\ref{cor:total}]
It suffices to embed $G$ in an admissible graph of order $2\Delta+1$ and maximum degree $\Delta+1$. We first add isolated vertices to reach this order. Choose $v$ with $d_G(v)=\Delta$ and $u\in V(G)\setminus(N_G(v)\cup\{v\})$, and set $H=G+uv$. Then $\Delta(H)=\Delta+1$, and every vertex of degree $\Delta+1$ in $H$ belongs to $\{u,v\}$. Every subgraph $J$ of $H$ of maximum degree $\Delta+1$ has at least $\Delta+2$ vertices, so its deficiency relative to $\Delta+1$ is at least $|V(J)|-2\ge\Delta$. By Lemma~\ref{lem:conformability}\ref{lem:small-def}, $J$ is conformable. Subdividing one edge of $K_{\Delta+2}$ leaves $\Delta+2$ vertices of degree $\Delta+1$, so $H$ cannot contain that graph. Thus $H$ is admissible, with $|V(H)|=2\Delta+1\ge n\ge n_0$. Theorem~\ref{thm:main} gives a total $(\Delta+2)$-coloring of $H$, which restricts to $G$.
\end{proof}

\subsection{The three completion theorems}\label{sec:completion}
In the first two theorems, a \emph{core} with vertex set $A$ is the induced subgraph $G[A]$, which need not be a connected component. In the third, the \emph{bipartite core} $G[A,B]$ consists of the edges of the given edge cut. The proofs are in Sections~\ref{sec:two}, \ref{sec:one-core}, and~\ref{sec:bipartite}, respectively.

\begin{theorem}[Two cores]\label{thm:two}
There exist $\eta>0$ and $n_0$ such that the following holds. Let $G$ be an admissible graph on $n\ge n_0$ vertices with maximum degree $\Delta\ge(n+1)/2$. Suppose $G$ has an induced subgraph $J$ whose vertex set has a partition $A,B,U$ satisfying
\[
\begin{gathered}
 |U|\le\eta\Delta,\qquad
 \bigl||A|-\Delta\bigr|,\bigl||B|-\Delta\bigr|\le\eta\Delta,\\
 \delta(G[A]),\delta(G[B])\ge(1-\eta)\Delta.
\end{gathered}
\]
Assume in addition that one of the following holds:
\begin{enumerate}[beginpenalty=10000]
\item $J=G$, $\Delta=(n+1)/2$, and the deficient vertices of $G$ form a clique;
\item $\defi(J)<\Delta$.
\end{enumerate}
Then $G$ has a total $(\Delta+1)$-coloring.
\end{theorem}

In the walk counts below, a $(u,v)$-walk of length $\ell$ is a sequence $u=x_0,x_1,\ldots,x_\ell=v$ with $x_{i-1}x_i\in E(G)$ for $1\le i\le\ell$. Vertices and edges may repeat, $u=v$ is allowed, and distinct walks have distinct vertex sequences.

\begin{theorem}[One core]\label{thm:one}
Fix $c,b>0$ and an odd integer $\ell\ge3$. There exist $\eta>0$ and $n_0$ such that the following holds. Let $G$ be an admissible graph on $n\ge n_0$ vertices with maximum degree $\Delta\ge(n+1)/2$. Suppose there is a set $W\subseteq V(G)$ such that
\[
 |W|\ge(1+c)\Delta,\qquad \defi(G[W])\le\eta\Delta^2,
\]
and for all $u,v\in W$ there are at least $b\Delta^{\ell-1}$ $(u,v)$-walks of length $\ell$ in $G[W]$. Then $G$ has a total $(\Delta+1)$-coloring.
\end{theorem}

\begin{theorem}[A bipartite core]\label{thm:bip}
There exist $\eta>0$ and $n_0$ such that the following holds. Let $G$ be a graph on $n\ge n_0$ vertices with maximum degree $\Delta\ge(n+1)/2$. Suppose $G$ has an edge cut of size at least $(1-\eta)\Delta^2$ and every even-order $\Delta$-regular component of $G$ is conformable. Then $G$ has a total $(\Delta+1)$-coloring.
\end{theorem}

\subsection{Completion of the proof}\label{sec:main-conclusion}
The next lemma gives walk counts and bounds how many walks are lost when vertices or edges are deleted.
\begin{lemma}\label{lem:walks}
Let $G$ be a graph.
\begin{enumerate}
\item Suppose $\delta(G)>|V(G)|/2$. Then, for all $u,v\in V(G)$, there are at least
\[
 \delta(G)\bigl(2\delta(G)-|V(G)|\bigr)
\]
$(u,v)$-walks of length three in $G$. If instead $G$ is bipartite with sides $A,B$ and $2\delta(G)>\max\{|A|,|B|\}$, then, for all $u\in A$ and $v\in B$, there are at least
\[
 \delta(G)\bigl(2\delta(G)-\max\{|A|,|B|\}\bigr)
\]
$(u,v)$-walks of length three in $G$.
\item Let $\ell\ge3$ be an integer, let $U\subseteq V(G)$, and let $D$ be a subgraph of $G$. Then, for all $u,v\in V(G)\setminus U$, deleting the vertices in $U$ and the edges in $E(D)$ destroys at most
\[
 \bigl((\ell-1)|U|+\ell\Delta(D)\bigr)|V(G)|^{\ell-2}
\]
$(u,v)$-walks of length $\ell$.
\item Let $\ell\ge2$ be an integer, let $a,b\ge0$, and let $W,X\subseteq V(G)$. Suppose $G[W]$ has at least $b$ $(x,y)$-walks of length $\ell$ for all $x,y\in W$, and $d_G(x,W)\ge a$ for every $x\in X$. Then, for all $u,v\in X$, there are at least $a^2b$ $(u,v)$-walks of length $\ell+2$ in $G$.
\end{enumerate}
\end{lemma}
\begin{proof}
For (1), a walk $u,w,z,v$ is determined by $w\in N_G(u)$ and $z\in N_G(w)\cap N_G(v)$. There are at least $\delta(G)$ choices for $w$. For each $w$, inclusion--exclusion gives $|N_G(w)\cap N_G(v)|\ge 2\delta(G)-|V(G)|$. In the bipartite case $w,v\in B$, so both neighborhoods lie in $A$ and the lower bound is $2\delta(G)-|A|$.

For (2), it suffices to count the walks that meet $U$ or use an edge of $D$. A walk meeting $U$ has one of its $\ell-1$ internal positions in $U$. Fixing the position and its vertex leaves at most $|V(G)|^{\ell-2}$ choices. For a walk using $D$, fix the position of one such edge. Specify the other $\ell-2$ internal vertices first, leaving one internal end of this edge to be chosen among at most $\Delta(D)$ neighbors of its specified end. Summing over positions gives the bound.

For (3), choose $x\in N_G(u)\cap W$ and $y\in N_G(v)\cap W$. Each choice extends to at least $b$ walks through $G[W]$. The first and last internal vertices recover $x,y$, so the number of walks is at least $d_G(u,W)d_G(v,W)b\ge a^2b$.
\end{proof}

\begin{proof}[Proof of Theorem~\ref{thm:main}]

\smallskip\noindent\textbf{Necessity.}
Suppose $G$ has a total $(\Delta+1)$-coloring. The parity argument in the introduction shows that every subgraph of $G$ of maximum degree $\Delta$ is conformable.

Suppose now that $\Delta$ is even and $G$ contains a copy of $K_{\Delta+1}$ with an edge $uv$ subdivided at $x$. Let $S$ consist of the original vertices of the clique. Then $|S|$ is odd, and every vertex of $S$ has degree $\Delta$ in the subgraph. Consider the color of $ux$ or $vx$. The edges of this color inside $S$ cover an even number of vertices, and the boundary edge covers one more. An even number of vertices in $S$ must therefore have this color. Only $u,v$ could share a vertex color in $S$, and one of them is incident with the boundary edge of the chosen color. Thus both colors are absent from the vertices of $S$, leaving only $\Delta-1$ colors for the clique $S\setminus\{u\}$ of order $\Delta$, a contradiction.

\smallskip\noindent\textbf{Sufficiency.}
Choose $0<\eta\le1$ so that Theorems~\ref{thm:two} and~\ref{thm:bip} hold with this value of $\eta$. Let $\lambda>0$ be the constant supplied by Theorem~\ref{thm:one} for $c=1/3$, $b=\eta^2/100$, and $\ell=3$. Set
\[
 \eta_0=\min\{\eta^2/400,\lambda^2/16\}.
\]
Choose $n_0$ so that $\Delta\ge(n_0+1)/2$ implies $\Delta\ge\max\{20,1/\eta_0\}$ and meets the order thresholds in these three theorems and the additional bounds imposed below.

Suppose an admissible graph of order $n\ge n_0$ and maximum degree $\Delta\ge(n+1)/2$ has no total $(\Delta+1)$-coloring. By Lemma~\ref{lem:conformability}\ref{lem:padding}, add isolated vertices to reach order $2\Delta-1$.

Add edges while preserving admissibility and maximum degree $\Delta$, and let $G$ be the resulting edge-maximal graph. It still has no total $(\Delta+1)$-coloring, since such a coloring would restrict to the original graph.

\smallskip\noindent\textbf{Step 1. A reduction for small deficiency.}
Let $J$ be an induced subgraph of $G$ of order at least $(3\Delta+1)/2$ with $\defi(J)\le\eta_0\Delta^2$. Suppose either $\defi(J)<\Delta$, or $J=G$ and the deficient vertices of $G$ form a clique. We show that one of the three completion theorems colors $G$.

We shall use the following degree estimate twice. If a graph has deficiency at most $a^2\Delta^2$, where $0<a\le1$, delete the vertices of deficiency greater than $a\Delta$. There are at most $a\Delta$ of them. Each remaining vertex loses at most $a\Delta$ neighbors. In total, at most $a\Delta^2$ edges join the deleted vertices to the remaining ones. The remaining graph therefore has minimum degree at least $(1-2a)\Delta$ and deficiency at most $(a^2+a)\Delta^2\le2a\Delta^2$.

Apply this estimate to $J$ with $a=\sqrt{\eta_0}$. The remaining graph $J_0$ has order at least $(3\Delta+1)/2-\Delta/20\ge4\Delta/3$ and deficiency at most $\lambda\Delta^2$. Set $h=\eta\Delta/10$. Then $\delta(J_0)\ge\Delta-h$, and Theorem~\ref{thm:one} applies if every ordered pair in $J_0$ has at least $h^2$ walks of length three.

Thus suppose some $x,y\in V(J_0)$ have fewer than $h^2$ three-edge walks between them. Let $A=N_{J_0}(x)$ and $B=N_{J_0}(y)$. Then $|A|,|B|\ge\Delta-h$. Each ordered adjacent pair $(w,z)\in A\times B$ gives the walk $x,w,z,y$, and every three-edge walk from $x$ to $y$ arises this way. Let $A'=\{w\in A:d_{J_0}(w,B)\le h\}$ and $B'=\{z\in B:d_{J_0}(z,A)\le h\}$. Since there are fewer than $h^2$ ordered adjacent pairs, $|A\setminus A'|,|B\setminus B'|<h$.

If $A'\cap B'=\varnothing$, then $|V(J)\setminus(A'\cup B')|\le4h$. Every vertex of $A'\cup B'$ has at most $h$ neighbors in the opposite set, so both internal minimum degrees are at least $\Delta-6h$. The two sets have sizes between $\Delta-2h$ and $\Delta$. Thus $A',B'$ serve as the two cores in Theorem~\ref{thm:two}, and the remaining vertices of $J$ form its exceptional set. The additional hypothesis of that theorem holds by our choice of $J$.

Now suppose $A'\cap B'\ne\varnothing$ and choose $z$ in the intersection. It has at most $2h$ neighbors in $A\cup B$ and hence at least $\Delta-3h$ outside. Thus $|A\cup B|\le\Delta+3h$ and $|A\setminus B|\le4h$. Each vertex of $A'$ has at most $h+4h$ neighbors in $A$, so the edge cut $\partial_{J_0}(A)$ contains at least
\[
 |A'|(\Delta-6h)\ge(\Delta-2h)(\Delta-6h)\ge(1-\eta)\Delta^2
\]
edges. The edge cut $\partial_G(A)$ contains all these edges. Every even-order $\Delta$-regular component of $G$ is conformable by admissibility, so Theorem~\ref{thm:bip} applies.

\smallskip\noindent\textbf{Step 2. Adding an edge creates an obstruction.}
Suppose $u,v$ are nonadjacent deficient vertices. By maximality $G+uv$ is inadmissible. Thus it contains either a nonconformable subgraph of maximum degree $\Delta$ or, for even $\Delta$, a copy of $K_{\Delta+1}$ with one edge subdivided. We call either subgraph an obstruction. Every obstruction in $G+uv$ contains $uv$, since $G$ is admissible. A nonconformable obstruction has deficiency at most $\Delta-3$ by Lemma~\ref{lem:conformability}\ref{lem:small-def}. A subdivided clique has deficiency $\Delta-2$. Thus every obstruction has minimum degree at least two, and a nonconformable one has minimum degree at least three.

Let $S,U$ partition $V(G)$ with $|U|\le\Delta-2$ and $e_G(S,U)\le\Delta-3$. If adding a missing edge $xy$ with $x\in U$, $y\in S$ creates an obstruction, then $x$ is its only vertex in $U$. Indeed, $t\ge2$ such vertices would contribute deficiency at least
\[
 t(\Delta+1-t)-(\Delta-2)\ge2(\Delta-1)-(\Delta-2)=\Delta,
\]
since each has at most $t-1$ neighbors among them and the edge cut $\partial_{G+xy}(U)$ has at most $\Delta-2$ edges. Here $(t-2)(\Delta-1-t)\ge0$. Consequently $x$ had at least one neighbor in $S$ before the addition, and at least two if the obstruction is nonconformable.

If $G+uv$ creates a subdivided clique, let $S$ be its original vertices. They are full in the copy, so all edges from $S$ to the $\Delta-2$ other vertices meet the subdivision vertex. There are at most two such edges. Choose any other vertex $x$ outside $S$ and an end $y\in S$ of $uv$. Both are deficient in $G$. By maximality $G+xy$ creates an obstruction, although $x$ has no neighbor in $S$, contrary to the preceding observation.

Thus every addition between nonadjacent deficient vertices creates a nonconformable obstruction. Let $S$ be the vertex set of such an obstruction in $G+uv$ and set $H=G[S]$, $U=V(G)\setminus S$. Adding edges preserves nonconformability at fixed maximum degree $\Delta$, so $\defi(H)=\defi(H+uv)+2\le\Delta-1$. Also $|S|\ge\Delta+1$ and $e_G(S,U)\le\defi(H)-2\le\Delta-3$, since $u,v$ are deficient in $G$. If $x\in U$ had at most one neighbor in $S$, it would be deficient and miss one of $u,v$. Adding that edge contradicts the same observation. Hence $2|U|\le e_G(S,U)\le\Delta-3$, giving $|S|\ge(3\Delta+1)/2$. Step~1 applies to $H$, since $\defi(H)<\Delta\le\eta_0\Delta^2$.

\smallskip\noindent\textbf{Step 3. A clique of deficient vertices.}
We may now assume that the deficient vertices form a clique. Step~1 with $J=G$ colors $G$ whenever $\defi(G)<\eta_0\Delta^2$.

We may therefore assume $\defi(G)\ge\eta_0\Delta^2$. Let $X$ be the clique of deficient vertices and set $S=V(G)\setminus X$. Since $X$ contains all the deficiency,
\[
 \defi(G)=|X|(\Delta-|X|+1)-e_G(X,S).
\]
Since every member of $X$ is deficient, $|X|\le\Delta$. With $\gamma=\eta_0/8$, the inequalities $\defi(G)\le |X|\Delta$ and $\defi(G)\le\Delta(\Delta-|X|+1)$ give $|X|,\Delta-|X|\ge4\gamma\Delta$ for sufficiently large $\Delta$.

Let $\tau$ be the tolerance of Theorem~\ref{thm:one} for $c=b=\gamma$ and $\ell=3$, and take $0<\beta\le\min\{\gamma,\tau\}/4$. Since $d_G(v)=\Delta$ for all $v\in S$, we have $\defi(G[S])=e_G(X,S)$. If this is at most $\beta^2\Delta^2$, apply the deletion in Step~1 with $a=\beta$. The remaining graph has minimum degree at least $(1-2\beta)\Delta$, deficiency at most $2\beta\Delta^2$, and order between $(1+\gamma)\Delta$ and $(2-4\gamma)\Delta$, since $|S|=2\Delta-1-|X|$. Lemma~\ref{lem:walks}(1) gives at least $\gamma\Delta^2$ walks of length three between each ordered pair, so Theorem~\ref{thm:one} applies.

Now suppose $e_G(X,S)>\beta^2\Delta^2$. We construct a $\Delta$-regular supergraph in which we can prescribe the missing color at each vertex. Arrange a new set $Y$ of $2\Delta+5$ vertices cyclically. In turn join each $x\in X$ to the next $\Delta-d_G(x)$ vertices of $Y$, continuing from where the preceding vertex stopped. These neighbors are distinct for each $x$. Each $y\in Y$ receives either $\lfloor\defi(G)/|Y|\rfloor$ or $\lceil\defi(G)/|Y|\rceil$ neighbors, between $\gamma\Delta$ and $\Delta$ for large $\Delta$ since $8\gamma\Delta^2\le\defi(G)\le\Delta^2$.

The degrees still needed on $Y$ differ by at most one. Their sum is even, since the desired degree sum is $4(\Delta+1)\Delta$ and each edge already present contributes two. To realize them, take a simple graph on $Y$ with half this sum as its edge count and minimize the sum of squared degrees. If $d(u)\ge d(v)+2$, moving an edge $uw$ to $vw$ for some $w\ne v$ not adjacent to $v$ decreases this sum. Thus the degrees differ by at most one, and relabeling $Y$ gives the required $\Delta$-regular supergraph $H$.

For $u,v\in S$ with $d_G(u,X)\le\gamma\Delta$, count walks $u,z,y,v$ inside $S$. Take any $\Delta-|X|$ neighbors $y$ of $v$ in $S$, possible since $v$ is full. By inclusion--exclusion and $|S|=2\Delta-1-|X|$, we have $|N_G(u)\cap N_G(y)\cap S|\ge |X|-d_G(u,X)-d_G(y,X)$. Summing and using the deficiency identity above gives at least
\[
 (\Delta-|X|)(|X|-d_G(u,X))-e_G(X,S)
 =\defi(G)-|X|-(\Delta-|X|)d_G(u,X)\ge\gamma\Delta^2
\]
walks, since $\defi(G)\ge8\gamma\Delta^2$. Set $T_u=S$ for these $u$. Every other vertex of $H$ has at least $\gamma\Delta$ neighbors in the clique $X$, by construction for $u\in Y$ and by $|X|-1\ge\gamma\Delta$ for $u\in X$. Set $T_u=X$ in this case. To reach any vertex of $X$ in three steps, choose the first two internal vertices in $X$, giving at least $\gamma\Delta(|X|-2)$ walks.

Thus every $u$ has at least $\gamma^2\Delta^2$ three-edge walks to each vertex of $T_u$. For any $u,v$, the ordered adjacent pairs in $T_u\times T_v$ number at least $\beta^2\Delta^2$. When $T_u\ne T_v$, the edge cut $\partial_G(X)$ supplies $e_G(X,S)$ such pairs. Within $X$ use its clique edges, and within $S$ use its minimum degree $\Delta-|X|$. Joining the two walks by one such edge gives at least $\gamma^4\beta^2\Delta^6$ distinct seven-edge walks from $u$ to $v$, since the middle edge fixes the decomposition. This is at least $\gamma^4\beta^2|V(H)|^6/5^6$ for $|V(H)|=4(\Delta+1)\le5\Delta$.

By Lemma~\ref{lem:pairs}, $G$ has a proper $(\Delta+1)$-vertex-coloring with $\Delta-2$ pairs and three singletons. Let $V_i$ be the class of color $i$. At each original vertex omit its vertex color from its edge palette. Partition $Y$ into sets of sizes $4-|V_i|$ for $i\in[\Delta+1]$, which is possible since these sizes sum to $4(\Delta+1)-|V(G)|=|Y|$. At each vertex of the $i$th set omit color $i$. Each palette now has size $\Delta=d_H(v)$, and each color belongs to exactly $|V(H)|-4$ palettes, an even number. Apply Theorem~\ref{thm:palettes} with $r=\Delta+1$, $\ell=7$, and the walk-density constant just obtained. Choose $n_0$ so that $|V(H)|$ meets the order threshold and the palette tolerance times $|V(H)|$ is at least four. Restrict the resulting edge-coloring to $G$. Together with the chosen vertex colors, it gives a total $(\Delta+1)$-coloring of $G$.

\end{proof}

\section{Preliminaries}\label{sec:tools}

A prescribed palette $\Pal(v)$ specifies the colors to be used on the edges at $v$. For each color $i$, the edges of color $i$ must form a perfect matching on the vertices that request $i$. Hence an even number of vertices must request $i$. In a bipartite graph, equally many vertices on each side must request $i$. The prescribed-palette theorem of Chen, Folz and Shan~\cite[Theorem~2.3]{Sharp} finds all these matchings simultaneously.

\begin{theorem}[Prescribed palettes]\label{thm:palettes}
For every $b>0$ and odd integer $\ell\ge3$, there are $\eta>0$ and $m_0$ with the following property. Let $r$ be a positive integer, let $H$ be a simple graph, and let $\Pal(v)\subseteq[r]$ be a prescribed set for every $v\in V(H)$. In the general case set $m=|V(H)|$; in the bipartite case suppose $H$ has sides $A,B$ and set $m=\max\{|A|,|B|\}$. Suppose $m\ge m_0$ and:
\begin{enumerate}[endpenalty=10000]
\item $|\Pal(v)|=d_H(v)$ and $r-|\Pal(v)|\le\eta m$ for every $v$;
\item in the general case every color belongs to an even number of palettes and is absent from at most $\eta m$ palettes. In the bipartite case it belongs to equally many palettes on $A$ and $B$ and is absent from at most $\eta m$ palettes on each side;
\item in the general case, $H$ has at least $bm^{\ell-1}$ $(u,v)$-walks of length $\ell$ for all $u,v\in V(H)$; in the bipartite case, this is required for all $u\in A$ and $v\in B$.
\end{enumerate}
Then $H$ has a proper edge-coloring with palette $\Pal(v)$ at each vertex.
\end{theorem}

Here $r$ denotes the number of available colors and may exceed $\Delta(H)$.

\smallskip\noindent\textbf{Encoding vertex colors by edges.}
We encode a proper $(\Delta+1)$-vertex-coloring by a precolored matching. Pair the vertices within each class and add an edge for each pair. Join the remaining vertex of each odd class to a private leaf. These edges form a matching $M$ covering $V(G)$, and $G+M$ is simple since each class is independent. Give each edge of $M$ its class color. At each original vertex, the incident edge of $M$ has the color of that vertex. Hence extending this precoloring to $G+M$ is equivalent to extending the vertex-coloring to a total coloring of $G$.

An encoding edge may join two vertices on the same side of a bipartite core, since the encoding edges are already colored.

A color used on neither $v$ nor an incident edge is an \emph{omission} at $v$. To prescribe the $\Delta-d_G(v)$ colors omitted at $v$, join $v$ to that many new leaves, one for each omission. Color these private edges along with the original edges, avoiding the vertex color at $v$. Their colors become the omissions when we discard the leaves.

For an induced subgraph $J=G[S]$, the \emph{boundary edges} are the edges of $\partial_G(S)$ in the original graph, and the \emph{exterior} is $G[V(G)\setminus S]$. Let $Q$ consist of these boundary edges together with $\Delta-d_G(v)$ private leaf edges at each $v\in S$. The two sides of $Q$ are $S$ and the union of $V(G)\setminus S$ with the private leaves. The \emph{auxiliary degree} of an original vertex is its degree in $Q$, namely
\[
 d_Q(v)=
 \begin{cases}
 \Delta-d_J(v),&v\in S,\\
 d_G(v,S),&v\notin S.
 \end{cases}
\]
Summing over $S$ counts each edge of $Q$ once, so $e(Q)=\defi(J)$.

\smallskip\noindent\textbf{Remaining palettes.}
Once the vertex colors and some edge colors are fixed, $v$ \emph{requests} a color if it differs from the color of $v$, has not been used on a colored edge at $v$, and has not been prescribed as an omission there. These colors form the remaining \emph{palette} $\Pal(v)$. The palette is \emph{exact} if its size equals the uncolored degree. Adding the encoding matching and all private edges gives each original vertex degree $\Delta+1$. Once these auxiliary edges are colored, a proper partial edge-coloring therefore leaves exact palettes on the uncolored original edges. With $r$ available colors, vertex $v$ excludes $r-|\Pal(v)|$ colors, and color $i$ is absent from $|\{v\in S:i\notin\Pal(v)\}|$ palettes on $S$. In the bipartite case, count these absences separately on the two sides. We call the palettes \emph{even} on a set if each color is requested at an even number of its vertices. A color is \emph{completed} when no remaining vertex requests it. Before applying Theorem~\ref{thm:palettes}, delete all completed colors from the set of available colors. This preserves exactness.

\smallskip\noindent\textbf{Moving one vertex across a boundary.}\hypertarget{one-vertex-boundary}{}
To choose $S$ with small deficiency, we compare it with $S'=S\oplus\{v\}$ for a single original vertex $v$. Since $\defi(G[S])=\Delta|S|-2e(G[S])$, the two formulas for $d_Q(v)$ give
\[
 \defi(G[S'])-\defi(G[S])=\Delta-2d_Q(v).
\]
Thus, if $S$ minimizes the deficiency subject to fixed membership of some vertices, then $d_Q(v)\le\Delta/2$ at every vertex $v$ whose membership in $S$ is unrestricted.

Set $q=\Delta+1$. For $|S|\le2q$, consider the coloring of $G[S]$ from Lemma~\ref{lem:pairs}. If $|S|\ge q$, it has $|S|-q$ pairs. If $|S|<q$, it has $q-|S|$ empty classes. Each remaining class is a singleton. Let $p(S)$ be the number of classes whose size has parity opposite to $|S|$. It equals $\bigl||S|-q\bigr|$ in odd order and $q-\bigl||S|-q\bigr|$ in even order. By Lemma~\ref{lem:parity}, $p(S)\equiv e(Q)\pmod2$.

Suppose $|V(G)|\le2q$, $e(Q)>p(S)$ and $2\Delta(Q)>e(Q)+p(S)$. Choose an original vertex $v$ of maximum auxiliary degree. Such a vertex exists since each private leaf has degree one. Moving $v$ changes $\bigl||S|-q\bigr|$ by one and reverses the order parity, so $p(S)+p(S')$ is $q-1$ or $q+1$. As $e(Q)+p(S)$ is even, it is at most $2d_Q(v)-2$. Hence this move gives
\[
 \defi(G[S'])\le\Delta-p(S)-2\le p(S')-2 .
\]
This last move may change the bound on the maximum auxiliary degree.

We shall assign vertex colors with prescribed class sizes while avoiding colors already used on incident edges. The following exchange argument gives such an assignment.
\begin{lemma}\label{src41}
Let $Q$ be a graph with at least one vertex and $I$ a finite set of labels. For each $v\in V(Q)$, let $B_v\subseteq I$ be the labels forbidden at $v$. Let $k_i$, $i\in I$, be nonnegative integers summing to $|V(Q)|$, and set
\[
 k=\max_i k_i,\qquad a=\max_v\sum_{i\in B_v}k_i,
 \qquad b=\max_{i:k_i>0}|\{v:i\in B_v\}|.
\]
If $a+b+2\Delta(Q)k<|V(Q)|$, then each label $i$ can be assigned to exactly $k_i$ vertices so that adjacent vertices receive different labels and each $v$ receives a label outside $B_v$.
\end{lemma}
\begin{proof}
Place the labels with the prescribed multiplicities, minimizing the number of forbidden occurrences plus the number of monochromatic edges. Suppose a vertex $v$ has a label $i$ that is forbidden at $v$ or also occurs at a neighbor. We seek a vertex $w$ whose label can be exchanged with $i$. We exclude at most $a+\Delta(Q)k$ vertices whose labels are forbidden at $v$ or occur at its neighbors, and at most $b+\Delta(Q)k_i$ vertices where $i$ is forbidden or occurs at a neighbor. Since their sum is below $|V(Q)|$, a vertex $w$ remains. The conflict at $v$ excludes $v$ itself. Each vertex of $N_Q(v)$ has a neighbor labeled $i$, so $w\notin N_Q(v)\cup\{v\}$. Exchanging the two labels introduces no conflict and removes the one at $v$, contrary to minimality.
\end{proof}

We use the following \emph{Hall criterion}. Let $H$ be a bipartite graph with sides $X,Y$, where $|X|\le|Y|$. If each $x\in X$ misses at most $\ell$ vertices of $Y$, each $y\in Y$ misses at most $b$ vertices of $X$, and $\ell+b<|Y|$, then a matching covers $X$. To apply Hall's theorem, take a nonempty $T\subseteq X$. We have $|N_H(T)|\ge |Y|-\ell$. If $|T|>|Y|-\ell$, then $|T|>b$ and $N_H(T)=Y$. In either case $|N_H(T)|\ge |T|$.

To color a star at $x$, match its neighbors to distinct colors in $\Pal(x)$, where $|\Pal(x)|\ge d_G(x)$. Count the vertex color at each neighbor as one exclusion and all others as additional. If a set of $j<|\Pal(x)|$ neighbors has fewer than $j$ available colors, each of its vertices has at least $|\Pal(x)|-j$ additional exclusions. Together they require at least $j(|\Pal(x)|-j)\ge|\Pal(x)|-1$. Thus we can color the star if the total number of additional exclusions is less than $|\Pal(x)|-1$. When $|\Pal(x)|=d_G(x)$, we also need every color in $\Pal(x)$ to be available at some neighbor of $x$.

\begin{lemma}\label{src51}
Let $r$ be a positive integer, and let $G$ be a simple graph with $r$ available colors. At $v$ forbid at most one vertex color and $b_v$ additional colors, leaving $\Pal(v)$ with $|\Pal(v)|\ge d_G(v)$. Suppose $\sum_v b_v\le r-3$ and at most $r/8$ vertices forbid any given color. Let $U$ contain all vertices with $b_v>r/8$. Assume $r\ge12|U|+16$. For every vertex $x$ with $b_x>r/2$ and $|\Pal(x)|=d_G(x)$, assume each color in $\Pal(x)$ is available at a neighbor of $x$. Then all edges with at least one end in $U$ can be properly colored, using on each edge a color in both endpoint palettes.

\end{lemma}
\begin{proof}
If some vertex $x$ has $b_x>r/2$, we color its star first. The bound $\sum_v b_v\le r-3$ makes $x$ unique. Then $\sum_{v\ne x}b_v\le r-3-b_x<|\Pal(x)|-1$, since $|\Pal(x)|\ge r-1-b_x$. The single-star Hall argument above colors its star, using the hypothesis when $|\Pal(x)|=d_G(x)$.

Among the uncolored edges inside $U$, first color those $uv$ with $b_u,b_v\ge2$. Every previously colored edge at $u$ or $v$ has its other end at a vertex $w\notin\{u,v\}$ with $b_w\ge2$. This includes edges to the first center, if its star was colored. At most two such edges go to each $w$. Thus the earlier edges and all exclusions at $u,v$ forbid at most $2+\sum_w b_w<r$ colors. On each remaining edge one end has at most one additional exclusion and the other at most $r/2$. The two vertex colors and the at most $2|U|$ earlier edges still leave a choice, since $r/2+3+2|U|<r$.

It remains to color the edges from $U$ to its complement. We color one star at a time by matching its uncolored edges to distinct available colors at the center. Each center has at least $r/2-|U|-1$ colors left and at least as many as its uncolored degree. Each leaf outside $U$ excludes at most $r/8+|U|+1$ colors, counting its original exclusions and at most one edge to each center. Conversely, at most $r/8+|U|$ leaves exclude any given color, since each earlier star used it at most once. The two bounds sum to $r/4+2|U|+1<r/2-|U|-1$. The Hall criterion following Lemma~\ref{src41} matches all uncolored edges of the star to distinct colors at the center available at their leaves.
\end{proof}

The next lemma colors the exterior when its order is smaller than the number of available colors.
\begin{lemma}\label{src52}
Let $0<\gamma<1$, let $r\ge16/\gamma^2$ be an integer, and let $G$ be a simple graph with $|V(G)|\le(1-\gamma)r$. Suppose each edge of $G$ forbids at most $\gamma r/100$ colors from $[r]$. Then $G$ has a proper edge-coloring from $[r]$ in which every edge avoids its forbidden colors.
\end{lemma}
\begin{proof}
We may assume $|V(G)|\ge2$. We first find a proper edge-coloring with few conflicts at each vertex, then use spare colors on the edges that received a forbidden color. Index the vertices by $\mathbb Z/|V(G)|\mathbb Z$ and temporarily give edge $ij$ color $i+j$ in this group. The colors on the edges at each vertex are distinct. Choose an injection from the temporary colors into $[r]$ uniformly at random.

Set $t=\lceil\gamma r/4\rceil$. Fix $t$ edges incident with one vertex. Their temporary colors are distinct, so their images form a uniformly random ordered $t$-tuple of distinct colors. At most $(\gamma r/100)^t$ such tuples are forbidden on all the chosen edges. There are at most $\binom rt$ choices of the edges, so the probability of at least $t$ conflicts at the vertex is at most
\[
 \binom rt\frac{(\gamma r/100)^t}{r(r-1)\cdots(r-t+1)}
 =\frac{(\gamma r/100)^t}{t!}
 \le\left(\frac{e\gamma r}{100t}\right)^t.
\]
Since $e\gamma r/(100t)\le e/25<1/8$, the union bound is at most $r8^{-\gamma r/4}<1$. The last inequality follows from $\gamma r/4\ge\sqrt r$ and $\log r\le\sqrt r$. Thus an injection exists with fewer than $t$ conflicts at each vertex. Recolor these conflicting edges greedily from the $r-|V(G)|\ge\gamma r$ colors outside the injection. An edge excludes at most $\gamma r/100$ colors of its own and at most $2(t-1)$ used on previously repaired adjacent edges. Since $\gamma r/100+2(t-1)<51\gamma r/100<\gamma r$, a color remains at every step. These new colors cannot conflict with any edge whose original color was retained.
\end{proof}

\subsection{Matchings and color classes}
We first record a matching bound that will supply independent pairs in the vertex-colorings.
\begin{lemma}\label{lem:matching-bound}
Every graph $H$ has a matching of size $\min\{\delta(H),\lfloor |V(H)|/2\rfloor\}$.
\end{lemma}
\begin{proof}
Let $M$ be a maximum matching in $H$. We may assume that $|M|\le |V(H)|/2-1$, since otherwise $|M|=\lfloor |V(H)|/2\rfloor$. Choose distinct $u,v\in V(H)\setminus V(M)$. By maximality, $uv\notin E(H)$ and $N_H(\{u,v\})\subseteq V(M)$. For each $xy\in M$, we have $e_H(\{x,y\},\{u,v\})\le2$. Otherwise, after interchanging $x,y$ if needed, we have $ux,vy\in E(H)$, and $(M\setminus\{xy\})\cup\{ux,vy\}$ is a larger matching. Thus
\[
 2\delta(H)\le d_H(u)+d_H(v)
 =\sum_{xy\in M}e_H(\{x,y\},\{u,v\})\le2|M|.\qedhere
\]
\end{proof}

\smallskip\noindent\textbf{Counting the edges between two large sets.}\hypertarget{two-core-degree-count}{}
Let $G$ have order at most $2\Delta-1$ and maximum degree at most
$\Delta$. Suppose $A,B,Y$ partition $V(G)$ and $|A|,|B|\ge0.9\Delta$.
If $e_G(A,B)<\Delta$ and $\defi(G;A),\defi(G;B)\le\Delta$, then $|A|,|B|\le\Delta$ and
\[
  2e_G(A,B)\ge3\Delta+\defi(G;Y)-\defi(G;A)-\defi(G;B)-(|Y|+2)(|Y|+1)+2e_G(Y).
\]
To show $|A|,|B|\le\Delta$, let $a=\Delta+1-|A|$ and $b=\Delta+1-|B|$. The order bound gives $a+b\ge |Y|+3$.
If $a\le0$, then $d_G(v,B\cup Y)\le |B|-1+|Y|$ for $v\in B$, so $d_G(v,A)+\Delta-d_G(v)\ge b-|Y|\ge3$. Summing over $B$ gives $e_G(A,B)+\defi(G;B)\ge3|B|>2\Delta$.
This contradicts the assumptions on $e_G(A,B)$ and $\defi(G;B)$. Thus $a,b\ge1$ by symmetry. To bound $e_G(A,B)$, count the incidences that leave $A$ or $B$. The two sets need at least
$a|A|+b|B|-\defi(G;A)-\defi(G;B)$ external incidences, of which $Y$ supplies
$|Y|\Delta-\defi(G;Y)-2e_G(Y)$. To bound $a|A|+b|B|$ below, decrease $a,b$
to positive integers of sum $|Y|+3$. This can only decrease the sum
since $j(\Delta+1-j)$ is increasing for $j\le0.1\Delta+1$.
At fixed sum the concave quadratic is minimized at $1,|Y|+2$.
Substitution gives the bound.

\smallskip\noindent\textbf{Color classes and omissions.}
We shall complete each color by a matching on the vertices that request it. The following choice of vertex classes controls the order of these matching problems.

Let $H$ be a graph of odd order, maximum degree at most $\Delta$, and deficient set $Z$. A $(\Delta+1)$-vertex-coloring with classes $V_i$, $i\in[\Delta+1]$, is \emph{saturated} if exactly $\defi(H)$ classes are even. In this subsection, call color $i$ even or odd according to $|V_i|$. If each even color is omitted once outside its class, each color is excluded at an odd number of vertices and hence requested at an even number. For $Y\subseteq Z$, the coloring is \emph{supported on $Y$} if each even class leaves at least one vertex of $Y$ outside it. That vertex can receive the omission of the class color. Omissions may also be assigned at deficient vertices outside $Y$. When $\defi(H)>0$, we take $|Y|\ge2$ or let $Y=Z$ if there is just one deficient vertex. We call $|V_i|+\mathbf1_{|V_i|\text{ even}}$ the \emph{augmented size} of $V_i$. This is the number of vertices that exclude $i$ after the omissions are assigned. For a saturated coloring supported on $Y$, set
\begin{equation}\label{eq:potential}
 \Phi=\sum_{i\in[\Delta+1]} (|V_i|+\mathbf1_{|V_i|\text{ even}})^2.
\end{equation}
Call such a coloring \emph{extremal} if it minimizes $\Phi$ and, subject to this, maximizes the number of nonempty classes.

An assignment of omissions is \emph{legal} if each even color $i$ is assigned once to a vertex $w_i\notin V_i$ and each vertex $v$ receives exactly $\Delta-d_H(v)$ omissions. Set $W_i=V_i$ for an odd class and $W_i=V_i\cup\{w_i\}$ for an even class. We call $W_i$ the \emph{augmented class}; it consists of the vertices that exclude $i$. Completing color $i$ means finding a perfect matching in $H-W_i$.

\begin{lemma}\label{src63}
Let $H$ be a graph of odd order and maximum degree at most an integer $\Delta$, with $0\le\defi(H)\le|V(H)|-\Delta-1$. Let $Y$ be a subset of its deficient vertices, where $|Y|\ge2$ or $Y$ is the whole deficient set and has size at most one. Suppose $H$ has a proper saturated $(\Delta+1)$-vertex-coloring supported on $Y$, and let $V_i$, $i\in[\Delta+1]$, be the classes of such a coloring minimizing~\eqref{eq:potential} and then maximizing the number of nonempty classes. Then every class is nonempty, each odd class has size at most $|V(H)|-\Delta-\defi(H)$, and each even class has size at most $|V(H)|-\Delta-\defi(H)+1$.
\end{lemma}
\begin{proof}
Suppose a color class is empty. Some other class then has size at least three, since classes of size at most two would cover fewer than $\Delta+1+\defi(H)\le |V(H)|$ vertices. If such a class is even, move two of its vertices to the empty class. Both even classes still miss a member of $Y$, and the original class had augmented size at least five. Transferring two vertices to a class of augmented size one therefore decreases $\Phi$. If the class is odd, move one vertex, choosing a member of $Y$ if the class contains $Y$. The remaining class is even and omits at least one vertex of $Y$. Its augmented size and that of the newly occupied class are unchanged, contradicting the choice of a coloring with as many nonempty classes as possible.

For $j\ne i$, we have $|V_j|\ge1$, with $|V_j|\ge2$ when $|V_j|$ is even. Counting the $\defi(H)$ even classes gives
\[
 |V(H)|-|V_i|=\sum_{j\ne i}|V_j|
 \ge \Delta+\defi(H)-\mathbf1_{|V_i|\text{ even}},
\]
as required.
\end{proof}

We first choose the omissions so that every requested color is also requested at a neighbor.
\begin{lemma}\label{src72}
Let $H$ have odd order $n\le2\Delta-1$, maximum degree at most $\Delta$, and $\defi(H)\le n-\Delta-1$, where $\Delta\ge6$. Let $Y$ be a subset of the deficient vertices, with $|Y|\ge2$ or $Y$ equal to the whole deficient set of size at most one. Fix an extremal saturated $(\Delta+1)$-vertex-coloring supported on $Y$ and a legal assignment of omissions, with vertex classes $V_i$ and augmented classes $W_i$. If $x\notin W_i$ and $N_H(x)\subseteq W_i$ for some color $i$, then $n=2\Delta-1$, $\defi(H)=\Delta-2$, every class is a singleton or a pair, and $|V_i|=2$. Moreover, one can choose legal omissions so that $N_H(x)\setminus W_i\ne\varnothing$ for every color $i$ and every $x\in V(H)\setminus W_i$.
\end{lemma}
\begin{proof}
Suppose $x\notin W_i$ and $N_H(x)\subseteq W_i$. If $V_i$ is odd, Lemma~\ref{src63} gives $|W_i|=|V_i|\le n-\Delta-\defi(H)<d_H(x)$, a contradiction.

Thus $V_i$ is even, and its omission is at a vertex $y\ne x$. This accounts for at least one unit of deficiency away from $x$. Giving the other classes their minimum sizes now yields
\[
 \Delta-\defi(H)+1\le d_H(x)\le |W_i|
 \le n-\Delta-\defi(H)+2\le\Delta-\defi(H)+1 .
\]
Equality gives $n=2\Delta-1$, $N_H(x)=V_i\cup\{y\}$, and $|V_i|=\Delta-\defi(H)$. The vertex $y$ has deficiency one, all other omissions are at $x$, and every other class has minimum size.

The vertex class of $x$ has odd size. Indeed, $x\notin V_i$, and every even color other than $i$ is omitted at $x$. Thus $x$ is one of the $|V_i|+1$ singletons. Choose another singleton $z\ne y$, possible since $|V_i|\ge2$. Then $z\notin N_H(x)$. Merge $x,z$ into a pair and split one vertex off $V_i$ as a singleton of the freed color. The new pair misses $y$, which belongs to the support set since $x,y$ are the only possible deficient vertices. The other even classes keep their support. The potential decreases by $4(|V_i|-2)$, so $|V_i|=2$ by minimality.

Consequently $\defi(H)=\Delta-2$ and $x$ has deficiency $\Delta-3$. Since $\Delta\ge6$ and $y$ has deficiency one, only $x$ can request a color that none of its neighbors requests. It therefore suffices to change the omissions at $x$ and $y$. Choose an even color $j$ omitted at $x$ different from the vertex color of $y$, and exchange its omission with that of $i$ at $y$. The exchange is allowed because $x$ has an odd vertex class and $y$ does not have color $j$. A failure at $x$ would require the pair $N_H(x)\setminus\{y\}=V_i$, whose color is now omitted at $x$.
\end{proof}

We now complete the colors with large augmented classes by edge-disjoint perfect matchings.
\begin{theorem}\label{src71}
For every $b,\beta>0$ and odd integer $\ell\ge3$, there exist $\eta>0$ and $n_0$ with the following property. Let $H$ be a graph of odd order with $|V(H)|\ge n_0$, and let $\Delta\ge(|V(H)|+1)/2$ be an integer. Suppose
\[
 \Delta(H)\le\Delta,\qquad 0\le\defi(H)\le|V(H)|-\Delta-1.
\]
Let $Y$ be a subset of the deficient vertices, with $|Y|\ge2$ or $Y$ equal to the whole deficient set of size at most one. Suppose $H$ has a proper saturated $(\Delta+1)$-vertex-coloring supported on $Y$. Let $V_i$, $i\in[\Delta+1]$, be the classes of such a coloring minimizing~\eqref{eq:potential} and then maximizing the number of nonempty classes.

This coloring admits a legal assignment of omissions. Fix any such assignment, and let $W_i$ be its augmented classes.
If $T\subseteq V(H)$ satisfies $|T|\ge(1-\eta)|V(H)|$ and $H[T]$ contains at least $b|V(H)|^{\ell-1}$ $(u,v)$-walks of length $\ell$ for all $u,v\in T$, then one can choose a perfect matching $M_i$ of $H-W_i$ for each $i$ with $|W_i|\ge\beta|V(H)|$ so that the matchings $M_i$ are pairwise edge-disjoint.
\end{theorem}
\begin{proof}
Set $n=|V(H)|$. To assign the omissions, give each vertex $v$ exactly $r_v=\Delta-d_H(v)$ positions. By saturation there are $\defi(H)=\sum_v r_v$ even colors. It suffices to match them to the positions so that each color is assigned outside its vertex class. For every even class $V_i$, we have $Y\setminus V_i\ne\varnothing$, so color $i$ is allowed at some omission position. Each position forbids only its vertex color, so at least one of any two even colors is allowed there. Hall's theorem gives the assignment.

Fix an assignment of omissions. We shall use vertices from distinct odd components given by Tutte's theorem to improve the chosen vertex-coloring.

Take $\eta\le\min\{1/100,\beta/4\}$ and consider the colors with $|W_i|\ge\beta n$ in any order. If a matching cannot be chosen, let $V^*$ be the vertex class of the first such color and let $Q$ be the union of the matchings already chosen. Let $W$ be the set of vertices excluding this color. If $|V^*|$ is even, $W$ contains $V^*$ and one omission vertex. Otherwise $W=V^*$. Thus $|W|$ is odd. Set
\[
 \Gamma=2\Delta-n,\qquad k=\Delta-|W|,\qquad t=k-\Gamma .
\]
Lemma~\ref{src63} gives $|V^*|\le n-\Delta-\defi(H)+(|W|-|V^*|)$, that is, $\defi(H)\le t+2(|W|-|V^*|)\le k+1$. The sets $W_i$ have total size $n+\defi(H)\le2n$, so $d=\Delta(Q)\le2/\beta$. By Tutte's theorem the even-order graph $(H-E(Q))-W$ has a vertex set $X$ whose deletion leaves at least $|X|+2$ odd components. Thus $2|X|+2\le n-|W|$ and $\Delta-|X|\ge |W|/2$.

\smallskip\noindent\textbf{Bounding the number of components.}
We have $|V^*|\ge\beta n-1$. To bound $k$ from below, choose two distinct vertices of $V^*\cap T$, using $|V(H)\setminus T|\le\eta n$. Every odd walk between them uses an edge with both ends outside the independent set $V^*$. A fixed such edge occurs on at most $2\ell n^{\ell-3}$ walks, by fixing its orientation and position. Consequently
\[
 \frac b\ell n^2\le 2e(H-V^*)=(n-2|V^*|)\Delta-\defi(H)+2\sum_{v\in V^*}r_v
 \le 2(k+1)\Delta+\defi(H) .
\]
With $\lambda=\min\{\beta/4,b/(8\ell),1/8\}$ we have $|V^*|,k\ge\lambda n$ for sufficiently large $n$.

If $\defi(H)>0$, fix a vertex of $Y$ in an odd class if possible, and otherwise fix vertices of $Y$ in two distinct even classes. Such vertices exist by support. As long as these vertices remain in their original classes and those classes retain their parities, no even class can contain $Y$. For $\defi(H)=0$ fix none. For every other class $V_j$ with $|V_j|\le |V^*|/2$, at most three vertices of $V^*$ have no neighbor in $V_j$. Otherwise two unfixed vertices could move from $V^*$ to $V_j$. Both parities would be preserved, and transferring two from the larger augmented size to the smaller would lower $\Phi$, since the sizes differ by more than two. There are at most $2n/|V^*|$ larger classes. Thus among the $|V^*|\Delta$ pairs $(x,V_j)$ with $x\in V^*$ and $V_j\ne V^*$, at most $3\Delta+2n\le5n$ have $d_H(x,V_j)=0$. Since the sum of these degrees is at most $|V^*|\Delta$, their total excess above one is at most $5n$. In particular $e_H(V^*,V_j)\le |V^*|+5n$ for every such $V_j$, and at most $10n$ edges $xu$ from $V^*$ have $d_H(x,V(u))\ge2$, where $V(u)$ denotes the class of $u$.

We next bound $|X|$. Choose one representative from each odd-order component of $(H-E(Q))-(W\cup X)$. There are at least $|X|+2$ representatives. If $|X|$ were large, we could move two of them into the same class and decrease $\Phi$. To count the vertices of $V^*$ that can replace a representative $u$ in its class, we add the order of its component, its deficiency $r_u$, and the number of its neighbors in $V^*$ that have a second neighbor in its class. Summing over all representatives gives at most $n+\defi(H)+10n\le12n$. For at most $96/\lambda$ representatives, the sum of the three numbers exceeds $|W|/8$. At every other $u$, at least $|W|/4$ vertices of $V^*$ can replace $u$ in $V(u)$. Indeed, outside $V^*$ its neighbors lie in its component, in $X$, at the possible omission vertex, or on edges of $Q$. After also excluding neighbors with a second neighbor in $V(u)$, at least $\Delta-|X|-|W|/8-d-1\ge |W|/4$ remain.

At least $\Delta-|X|-1$ classes other than $V^*$ avoid $X$ and the possible omission vertex. One of them, say $V_j$, has at most $4/\lambda$ vertices. Each vertex of $V_j$ excludes at most $1+d$ representatives through its own component and its edges in $Q$. If
\[
 |X|>96/\lambda+(4/\lambda)(1+d)+d+4,
\]
we can choose two unfixed representatives with the replacement property outside the components meeting $V_j$, nonadjacent to $V_j$ and to each other. For the last choice, a representative has at most $d$ neighbors among the others. Move both into $V_j$, replacing each in its former class by a distinct unfixed vertex of $V^*$. The two representatives may have belonged to the same class, since their replacements both lie in the independent set $V^*$. Only $V^*$ and $V_j$ change size, by $-2$ and $+2$, lowering $\Phi$. Hence $|X|$ is at most the displayed bound.

Set $k'=k-|X|-d\ge\lambda n/2$ for large $n$. A component of order $j$ contributes at least $j(k'-j+1)$ to $\defi(H)$, counting neighbors in $W$, in $X$, in the component and on edges of $Q$. Two isolated vertices would contribute at least $2k'$ to the deficiency. A component of order $2\le j<k'$ would contribute at least $2(k'-1)$. Both bounds exceed $\defi(H)$, since $\defi(H)\le k+1$. Thus every component except a possible singleton has order at least $k'$.

If another augmented class has size at least $\beta n$, its vertex class $V_j$ accounts for at least $\beta n-3$ excess vertices outside $V^*$. Hence $\defi(H)\le k-\beta n+4<k'$. Every component now has more than $k'$ vertices, so there are at most $2/\lambda$ components. At most $|X|+1$ vertices of $V_j$ are in $X\cup W$. Some component therefore contains a set $I$ of at least $\lambda\beta n/4$ vertices of $V_j$. Since $e_H(V^*,V_j)+\defi(H)\le7n$, some $u\in I$ satisfies $d_H(u,V^*)+r_u\le28/(\lambda\beta)$. It has no neighbor in $I$ and at most $d_H(u,V^*)+|X|+1+d$ neighbors outside its component. That component has at least $\Delta+|I|-28/(\lambda\beta)-|X|-1-d$ vertices. Together with any other component, of order at least $k-|X|-d$, this exceeds $n-|W|=\Delta+k-\Gamma$ for large $n$. It follows that the failing color is the only one with $|W_i|\ge\beta n$. No earlier matching was removed, so $Q$ is empty. Vertices in distinct components are now nonadjacent in $H$.

\smallskip\noindent\textbf{Singletons on opposite sides.}
If only one component has order at least $k'$, the other is a singleton and $X=\varnothing$. Lemma~\ref{src72} would give $|W|=3$, contrary to $|W|\ge\beta n$. Divide the components of order at least $k'$ into two nonempty collections with vertex sets $A_1,A_2$. Let $S$ be the union of $X$, the omission vertex if present, and the vertex of the singleton component if present. The two sides $A_1,A_2$ are anticomplete and, with $S$, partition $V(H)\setminus V^*$. Thus $|S|\le |X|+2$.

The same recoloring proves the following assertion, which we also need in Section~\ref{sec:two-small}.

\smallskip\noindent\emph{Separator claim.}\hypertarget{bounded-class-separator}{} Fix a nonnegative integer $s_0$. There is an $\varepsilon>0$ such that the following holds for all sufficiently large $\Delta$. Assume the order, degree, deficiency and extremal coloring hypotheses of the theorem, and suppose $2\Delta-|V(H)|\le\varepsilon\Delta$. Delete a color class $V^*$ with $|V^*|\le\varepsilon\Delta$ and at most $s_0$ other vertices. If $A_1,A_2$ partition the remaining vertices and $|A_1|,|A_2|>\Delta/2$, then $e_H(A_1,A_2)>0$.

To prove the claim, suppose that $e_H(A_1,A_2)=0$. If $\defi(H)>0$, again fix a vertex of $Y$ in an odd class or vertices of $Y$ in two distinct even classes. In both arguments let $S$ be the set of deleted vertices outside $V^*$. Take $\tau=\lambda/2$ for the matching argument and $\tau=1/4$ for the claim. Each side has at least $\tau n$ vertices. Since $\defi(H)\le n$, each side contains a vertex of deficiency at most $1/\tau$. Counting that vertex's neighbors and then subtracting the opposite side from $n-|V^*|-|S|$ gives
\[
 \Delta-|V^*|-g\le |A_i|\le\Delta+g,\qquad g=|S|+\lceil1/\tau\rceil+1 .
\]
We shall use that $|V^*|$ exceeds any fixed constant for sufficiently large order. In the matching argument $|V^*|\ge\lambda n$. For the separator claim take $\varepsilon=1/(100(s_0+5))$. Then $|V^*|\le\varepsilon\Delta$ and the preceding bound gives $|A_i|\ge0.9\Delta$. Since the sides are anticomplete, the \hyperlink{two-core-degree-count}{degree count for two large sets} gives $(|V^*|+|S|+2)^2\ge3\Delta-\defi(H)>2\Delta$.

Keep fixed $V^*$, the classes meeting $S$, and the classes of the vertices of $Y$ fixed above. Of the $\Delta$ classes outside $V^*$, at most $|S|+2\le g$ are thus fixed. The remaining $m\ge\Delta-g$ classes contain at least $2m-(2\Delta-|V^*|)\ge |V^*|-2g$ singletons. If all free singletons lie on one side, call it $A_1$. If a free class lies wholly in $A_2$, exchange one of its vertices with a free singleton. The exchange is possible since $e_H(A_1,A_2)=0$, and a second free singleton remains in $A_1$.

Now suppose that all free singletons lie in $A_1$ and every free class meets $A_1$. At least $2m-|A_1|\ge\Delta-3g$ free classes meet $A_1$ in exactly one vertex. Let $v$ be this vertex in one such class. If $\{v\}$ is not already a class, exchange $v$ with a free singleton in $A_1$. Then $d_H(v,V^*)\ge |V^*|-1$, since otherwise two nonneighbors of $v$ in $V^*$ could join its singleton class and lower $\Phi$. The exchange preserves the fixed witnesses. Moving the two vertices to the singleton then creates an odd triple and leaves any even class contained in its former class. Also $|A_1|\ge m$ gives $|A_2|\le\Delta-|V^*|+g$, so a vertex $v\in A_2$ sees at least $|V^*|-g-|S|-r_v$ members of $V^*$. Together these estimates give
\[
 |V^*|\Delta\ge (\Delta-3g)(|V^*|-1)+|A_2|(|V^*|-g-|S|)-\defi(H) .
\]
This is impossible when $\tau(|V^*|-g-|S|)>3g+2$, since $|A_2|\ge\tau n$, $\Delta,\defi(H),|V^*|\le n$. Thus we can take free singletons on opposite sides.

If $V^*$ is even, merge two such singletons into a pair and move one unfixed vertex of $V^*$ to the freed class. The new pair avoids the fixed witnesses, and $\Phi$ drops by $4|V^*|-8>0$. Hence $|V^*|$ is odd. Every free class has at most three vertices, since two same-side vertices of a larger class could join an opposite singleton and lower $\Phi$. Choose one vertex in each free odd class and both in each free pair. In a triple choose a vertex whose two partners lie on one side. Each chosen vertex is a singleton or can exchange with a free singleton on the side opposite its remaining partners. It therefore sees at least $|V^*|-1$ vertices of $V^*$. The set $B_1$ of chosen vertices has one member per free class and one more per free even class. Thus
\[
 \Delta+\defi(H)-2g\le |B_1|\le\Delta+\defi(H),\qquad (|V^*|-1)|B_1|\le |V^*|\Delta.
\]
It follows that $\defi(H)\le 2g+\Delta/(|V^*|-1)$.

\smallskip\noindent\emph{Finishing the separator claim.}
Here $g=|S|+5$ and $|V^*|\ge\sqrt{2\Delta}-|S|-2$, so the bound above gives $\defi(H)\le\varepsilon\Delta$ for large $\Delta$. Write $B_2=(A_1\cup A_2)\setminus B_1$. Pair vertices of $B_2$ with vertices of $B_1$ on the opposite side, taking as many disjoint pairs as possible in each direction. Pairing in the two directions gives
\[
 \min\{|B_2\cap A_1|,|B_1\cap A_2|\}+\min\{|B_2\cap A_2|,|B_1\cap A_1|\}
 =\min\{|B_2|,|B_1|,|A_1|,|A_2|\}.
\]
Each term in the last minimum is at least $(1-4\varepsilon)\Delta$. Indeed $|B_2|\ge\Delta-\Gamma-|V^*|-|S|-\defi(H)$, $|B_1|\ge\Delta-2g$, and $|A_i|\ge\Delta-|V^*|-g$, with $|S|,g\le\varepsilon\Delta$ for large $\Delta$.

\hypertarget{opposite-side-count}{}For $u\in A_1$ and $v\in A_2$, at most $|A_1|+|A_2|-2$ of their $2\Delta-r_u-r_v$ incidences stay in the sides. Thus at least $|V^*|+|S|+\Gamma+2-r_u-r_v$ go to $V^*\cup S$. Each nonneighbor of $u$ in $A_1\setminus\{u\}$ or of $v$ in $A_2\setminus\{v\}$ adds one to this bound. Count $|V^*|-1$ edges into $V^*$ at each vertex of $B_1$. Each matched pair contributes at least $|S|+\Gamma+3-r_u-r_v$ more. Since $\Gamma\ge1$ and the pairs are disjoint,
\[
(|V^*|+|S|)\Delta\ge(|V^*|-1)(\Delta-2g)+(|S|+4)(1-4\varepsilon)\Delta-\defi(H) .
\]
As $|V^*|\le\varepsilon\Delta$ and $g=|S|+5$, the right side exceeds the left by at least $[3-(6|S|+27)\varepsilon]\Delta>0$. This proves the claim.

\smallskip\noindent\textbf{Returning to the matching.}
Here $W=V^*$ and $|V^*|\ge\lambda n$, so $\defi(H)\le 2g+\Delta/(|V^*|-1)\le\lambda n/4$ for large $n$. An isolated vertex would have deficiency at least $k-|X|>\defi(H)$. Thus all components have at least $k-|X|$ vertices.

Outside $V^*$ there are $\Delta+t$ vertices in $\Delta$ classes. Their augmented sizes are positive odd integers $j$, with $j^2\ge1+4(j-1)$, so their total contribution to $\Phi$ is at least
\begin{equation}\label{eq:cost}
 \Delta+4(t+\defi(H)).
\end{equation}
Equality holds with $p=(t-\defi(H))/2$ triples, $\defi(H)$ pairs and singletons elsewhere. Replacing three singletons by an independent triple increases their contribution to $\Phi$ by six and frees two labels. Giving these labels to two vertices of $V^*$ as singletons therefore lowers the potential by at least $|V^*|^2-(|V^*|-2)^2-2-6=4|V^*|-12>0$.

We show that exactly two components remain. If there are at least three, choose three of them. Take $p+1$ triples with a vertex in each and $\defi(H)$ pairs across two of them. Each component supplies at most $p+1+\defi(H)=(t+\defi(H))/2+1\le5k/8+1$ vertices and has at least $k-|X|$. For large $n$, this leaves at least two choices to spare on each component. If $\defi(H)>0$, keep one vertex of $Y$ in an odd class, using a singleton if it lies outside $V^*$. Leave the remaining vertices as singletons. The extra triple then lowers $\Phi$ as above, a contradiction. The two remaining components are odd, $X=\varnothing$, and each has order at least $k+1$, since a component of order $k$ would contribute at least $k>\defi(H)$ to the deficiency.

\smallskip\noindent\textbf{Counting edges into $V^*$.}
Within each outside class pair the vertices on each side as far as
possible. An odd class leaves one vertex unpaired, an even class at
most two. This leaves at most $\Delta+\defi(H)$ of the $\Delta+t$ vertices
unpaired, giving at least $(t-\defi(H))/2=p$ disjoint nonedges. Mark exactly
$p$ such pairs, with $p_i$ in $A_i$. Extend each marked pair to
an independent triple by taking one vertex from the opposite side.
Take $\defi(H)$ crossing pairs and give the other vertices singleton labels.
The set $A_i$ supplies $2p_i+p_{3-i}+\defi(H)=t-p_{3-i}$ vertices and has at least
$k+1=t+\Gamma+1\ge t+2$. Thus any one unmarked vertex can be made a
singleton. If $\defi(H)>0$, keep a member of $Y$ in an odd class as well. If this member of $Y$ lies in $V^*$ or in a marked pair, it already belongs to an odd class. Otherwise we can give it a second singleton position. This coloring
attains~\eqref{eq:cost}. Each unmarked vertex therefore sees at least
$|V^*|-1$ members of $V^*$, since two nonneighbors could join its singleton
and lower the potential.

Let $U_i$ be the set of unmarked vertices in $A_i$. If $|U_i|\ge k+2$,
then $U_i$ is a clique. Indeed, an unmarked nonedge there would give
one extra triple. At most $t+2$ vertices are now needed on that
side and $t+1$ opposite, since at least one marked pair is on the
first side after adding the nonedge. Their orders are at least
$t+3,t+2$, leaving room to preserve a support witness. Using the two freed labels on vertices of $V^*$ decreases $\Phi$, as shown above. The $|V^*|-1$ neighbors in $V^*$
give $|U_i|\le k+2$. At equality the clique exhausts its degrees on
itself and $V^*$, so its connected side has no marked vertex. If
$p>0$, at least one side thus has at most $k+1$ unmarked vertices, giving
\[
                 \Delta+\defi(H)=|U_1|+|U_2|\le2k+3 .
\]

Suppose $p>0$. Match each marked vertex to a distinct unmarked vertex on the opposite side. Each side has more than $2p$ vertices, and only $2p$ vertices in all are marked. Count $|V^*|-1$ edges into $V^*$ at each unmarked vertex. Apply the \hyperlink{opposite-side-count}{count for opposite sides} with $S=\varnothing$ to each new pair $u,v$. Its marked vertex misses its original mate, giving at least $\Gamma+4-r_u-r_v$ edges beyond the $|V^*|-1$ already counted. The pairs are disjoint, so
\[
 |V^*|\Delta\ge(|V^*|-1)(\Delta+\defi(H))+2p(\Gamma+4)-\defi(H).
\]
Together with $\Delta+\defi(H)\le2k+3$ and $k=2p+\defi(H)+\Gamma$, this gives
\[
 (2\Gamma+4)p+(|V^*|-3)\defi(H)\le2\Gamma+3,
\]
which is impossible for $p\ge1$.

Thus $p=0$ and $t=\defi(H)$. Every outside vertex is unmarked, so both side orders lie in $\{k+1,k+2\}$. They agree because both components are odd. Each vertex of $V^*$ has $\Delta+t$ possible neighbors outside $V^*$, so it misses at least $t$ of them. If the sides have order $k+1$, an outside vertex $v$ has at most $k$ neighbors on its side and hence misses at most $r_v$ members of $V^*$. Counting the missing incidences from both sides gives $|V^*|t\le\sum_v r_v=t$. Thus $t=0$, making the side order $k+1=\Gamma+1$ even.

If the sides have order $k+2$, both are cliques. An outside vertex $v$ misses exactly $1+r_v$ members of $V^*$ and, by the singleton comparison, at most one. Thus every outside vertex is full and misses exactly one member of $V^*$. All $t$ units of deficiency lie in $V^*$, so counting the missing incidences gives $|V^*|t+t=2(k+2)$. The right side is two modulo four because $k+2$ is odd. Since $k+2$ and $\Gamma=2\Delta-n$ are odd, $t=k-\Gamma$ is even. Also $|V^*|$ is odd, so the left side $t(|V^*|+1)$ is divisible by four, a contradiction.

\end{proof}

\subsection{Prescribing the color-class parities in the auxiliary graph}\label{sec:boundary}
In this subsection a color is odd or even according to the number of its edges in $Q$. In applications this count includes the private leaf edges. We color $Q$ together with the edges of a graph $D$, each of which has both ends on one side of $Q$. The weight bound in the next theorem will control how many paths between two cores forbid a given color.
\begin{theorem}\label{src82}
Fix $0<\alpha\le1/100$, and let $\Delta\ge\alpha^{-2}$ be an integer. Let $Q$ be a bipartite multigraph with sides $A$ and $B$, at most $\alpha^2\Delta^2$ edges, and maximum degree at most $\Delta/2$. Let $D$ be a simple graph on a subset of $V(Q)$, with each edge having both ends in $A$ or both ends in $B$. Suppose $|V(D)|+1\le\alpha^2\Delta$ and there is at most one edge of $Q$ between each $u\in A\cap V(D)$ and $v\in B\cap V(D)$. Among the $\Delta+1$ colors, prescribe which $p$ colors occur on an odd number of edges of $Q$, where $0\le p\le\min\{e(Q),\Delta+1\}$, $p\equiv e(Q)\pmod2$ and $2\Delta(Q)\le e(Q)+p$. Assign weights $\omega(v)\ge0$ to vertices of $A\setminus V(D)$, and zero elsewhere. When $e(Q)>0$, set $s_0=\min\{\lfloor\Delta/2\rfloor,(e(Q)+p)/2\}$.

Then $Q\cup D$ has a proper edge-coloring from $[\Delta+1]$ with the prescribed parities in $Q$ and at most $4+4e(Q)/\Delta$ edges of $Q$ per color. The coloring can also satisfy the following conditions.
\begin{enumerate}
\item If $p\le\alpha\Delta$, the odd colors occur on one edge of $Q$ each and avoid $D$.
\item If $\Delta+1-p<\alpha\Delta$, each even color occurs on at most two edges of $Q$, and the sole even color avoids $Q$ when $p=\Delta$. In this range $D$ uses odd colors apart from at most one edge. Such an edge receives an even color absent from $Q$, and every one of the $p$ odd colors occurs on an edge of $Q$ incident with an end of this exceptional edge.
\item For $e(Q)>0$, the vertices incident with edges of any one color in $Q$ have total weight at most $2\max_v\omega(v)+(2/s_0)\sum_v d_Q(v)\omega(v)$, and at most $6\max_v\omega(v)$ if $s_0=(e(Q)+p)/2$.
\end{enumerate}
\end{theorem}
\begin{proof}
If $e(Q)=0$, then $p=0$ and a greedy coloring of $D$ suffices. Thus suppose $e(Q)>0$. Write $q=\Delta+1$ and $d=\lfloor\Delta/2\rfloor$. We first group the vertices so that each color meets at most one vertex in each group. We then adjust the sizes of the color classes on $Q$ to give them the prescribed parities and leave enough colors for the edges of $D$.

\smallskip\noindent\textbf{Grouping the weighted vertices.}
Group the positive-weight vertices of positive degree in decreasing weight order, starting a new group when the total degree would exceed $s_0$. Identify the vertices in each group to a single vertex. The resulting multigraph has maximum degree at most $s_0$. All subsequent matching operations take place in this multigraph. The vertices of $D$ are unchanged because their weights are zero. Consider a group after the first two. Every vertex in the preceding two groups has weight at least the largest weight in the current group, and their degrees sum to more than $s_0$. Thus the largest weight in the current group is at most the sum of $d_Q(v)\omega(v)/s_0$ over the vertices of the preceding two groups. Summation gives $2\max_v\omega(v)+(2/s_0)\sum_v d_Q(v)\omega(v)$, at most $6\max_v\omega(v)$ when $e(Q)\le2s_0$. After restoring the original vertices, each color therefore meets at most one vertex of each group and satisfies the stated weight bound.

\smallskip\noindent\textbf{Balancing and splitting matchings.}
We first partition $E(Q)$ into $s$ matchings whose sizes differ by at most one, where $s\ge s_0$ will be chosen below. Since the maximum degree after identification is at most $s_0$, K\"onig's theorem gives $s$ matchings, allowing empty classes. For two classes $M_i,M_j$ with $|M_i|\ge|M_j|+2$, the alternating paths and even cycles in $M_i\cup M_j$ include a path with one more edge of $M_i$ than of $M_j$. Interchanging the colors on this path decreases the larger class by one edge and increases the smaller class by one. Each such switch decreases the sum of the squared class sizes. Repeating the switch therefore gives $s$ matchings of sizes $\lfloor e(Q)/s\rfloor$ and $\lceil e(Q)/s\rceil$.

Take $s=s_0$ unless $q-p<\alpha\Delta$ and $e(Q)\ge3d$. In that case let $\ell$ be the largest odd integer at most $e(Q)/d$, and set $s=\lfloor e(Q)/\ell\rfloor$. Here $s_0=d$, $\ell\ge3$ and
\[
 d\le s<(1+2/\ell)d\le5d/3,\qquad
 t=e(Q)-\ell s<\ell\le3\alpha^2\Delta<s .
\]
We then start with $s-t$ odd classes of size $\ell$ and $t$ even classes of size $\ell+1$.

Let $p^*$ be the number of odd classes after balancing. If $p^*>p$, every odd class has size at least three. Indeed, a singleton would give $s=s_0$ and all classes would have size one or two. Counting their edges gives $p^*=2s_0-e(Q)\le p$. Group $p^*-p$ of the odd classes into pairs. In each pair choose two edges with no common end, one from each class: the first edge meets at most two edges of the second matching. Give both edges one fresh color. The two remainders and the fresh pair are even. This leaves $p$ odd classes using at most $3s/2$ labels.

Now suppose $p^*\le p$. While there are fewer than $p$ odd classes and a nonempty even matching remains, give one of its edges a fresh color. Each such step creates two odd classes. While an even class remains, at most $s+(p-p^*)/2$ labels have been used. If all occupied classes are odd and there are still fewer than $p$, split two singletons off an odd matching. Repeat until there are $p$ odd classes. A matching of size at least three exists at every such split because $e(Q)\ge p$ and $e(Q)\equiv p\pmod2$.

\smallskip\noindent\textbf{When even labels can be reserved.}
If $q-p\ge\alpha\Delta$, reserve $r=2|V(D)|+1$ even colors for $D$, leaving $q^*=q-r$. Here $s=s_0$, $r\le2\alpha^2\Delta$, $3s/2\le q^*$, and $p\le q-\alpha\Delta\le\min\{q^*,2(q^*-s)\}$. Thus the preceding construction uses at most $q^*$ labels. If $p\le\alpha\Delta$, split each nonsingleton odd matching into a singleton and an even remainder. There are still $p$ odd classes and at most $3s/2+2p<q^*$ occupied labels. Give the matchings their prescribed labels and color $D$ greedily from the reserve.

\smallskip\noindent\textbf{When almost every label is odd.}
Suppose $q-p<\alpha\Delta$, so $s\le5d/3<p$. Only the splitting operations were used. For $e(Q)<3d$ we took $s=s_0=d$ since $e(Q)\ge p>d$. All even classes are then pairs, and at most $2d$ labels are occupied while a pair remains. Once only odd classes remain, at most $p$ labels are occupied. Thus an even label is unused if one exists, and the sole even label avoids $Q$ when $p=\Delta$.

When $e(Q)>5\Delta/4$, all even classes have been split and at least $r=2|V(D)|+1$ further splits were needed. Indeed, splitting every even class would give $4d-e(Q)<3\Delta/4$ odd classes for $e(Q)<3d$, since we started with pairs and triples. For $e(Q)\ge3d$ it would give $s+t<5d/3+3\alpha^2\Delta$. Both bounds are below $p-2r$. If an odd matching and its descendants are split $k\ge1$ further times, its edges now carry $2k+1$ labels. The ends of an edge of $D$ meet at most two edges of that matching, leaving at least $2k-1\ge k$ of its labels available. Summing over the split matchings gives at least $r$ choices on every edge of $D$, enough to color $D$ greedily.

It remains to consider $e(Q)\le5\Delta/4$. Call an edge of $D$ tight if it shares an end with more than $p-2|V(D)|-4$ edges of $Q$. For two distinct edges of $D$ on the same side, at most $d$ edges of $Q$ meet both. For edges on opposite sides, at most four edges of $Q$ meet both. Two tight edges would give $e(Q)>2p-4|V(D)|-8-d>5\Delta/4$. Color the unique tight edge first, if present, with an odd color whenever possible. Otherwise all $p$ odd colors occur at its ends, and since their total degree in $Q$ is at most $2d<q$, an even color exists. Use the even color that is absent from $Q$. Every other edge has at least $2|V(D)|+4$ odd colors free on $Q$, enough to finish greedily. Balancing gave classes of size at most $\lfloor e(Q)/s_0\rfloor+1$. The later operations only split classes or create a pair from two classes of size at least three. Thus the same bound holds at the end and is at most $4+4e(Q)/\Delta$.
\end{proof}

\smallskip\noindent\textbf{Assigning the vertex colors.}
After coloring the auxiliary edges, we choose vertex classes with the corresponding parities. This leaves even palettes for the edges inside the core.
\begin{corollary}\label{src84}
Fix $0<\beta\le1/100$, $0<\tau<1/8$ and $0<\gamma\le1/4$. There are $\eta>0$ and $\Delta_0$ with the following property. Let $\Delta\ge\Delta_0$ be an integer, and let $G$ be a graph of order $2\Delta-1$ and maximum degree at most $\Delta$. Let $J=G[S]$ be an induced subgraph with $|V(J)|\ge\Delta+1$, and set $X=V(G)\setminus S$. Let $Q$ be the auxiliary graph formed by the boundary edges of $S$ and $\Delta-d_G(v)$ private leaf edges at each $v\in S$. Its two sides are $S$ and the union of $X$ with all the private leaves. Set $p(S)=|S|-\Delta-1$ when $|S|$ is odd and $p(S)=2(\Delta+1)-|S|$ when $|S|$ is even. Suppose $e(Q)\le\eta\Delta^2$, $\Delta(Q)\le\Delta/2$, $p(S)\le e(Q)$, and $2\Delta(Q)\le e(Q)+p(S)$. Assume either
\begin{enumerate}
\item $|X|\le\min\{\tau,\beta\}\Delta/10^4$; or
\item $|X|,|V(J)|-\Delta-1\ge\gamma\Delta$ and $\tau\le\gamma^2/100$.
\end{enumerate}
Call a vertex $v$ of $G$ high if $d_Q(v)\ge\tau\Delta$; in case~(1), also declare every vertex of $X$ high. Call the other vertices low. Then the vertices of $G$, the edges of $Q$, and the edges incident with high vertices can be properly colored from $[\Delta+1]$ so that the remaining graph on the low vertices of $J$ has exact even palettes. Each remaining vertex of $J$ excludes at most $(\tau+\beta)\Delta$ colors, and each color is absent from at most $\beta\Delta$ remaining palettes on $J$. Each remaining exterior edge excludes at most $(2\tau+\beta)\Delta$ colors. Let $D$ consist of the edges between high vertices that lie within $S$ or within $X$. In both cases the coloring may start with any edge-coloring of $Q\cup D$ given by Theorem~\ref{src82} with $\alpha=1/100$ and $p=p(S)$.
\end{corollary}
\begin{proof}
\smallskip\noindent\textbf{Colors on the edges of $Q$.}
Write $q=\Delta+1$, $m=|S|-q$, $t=q-m=|X|+3$, and let $Z$ be the set of high vertices. To color the vertices of $S$, we shall partition $S$ into $m$ pairs of nonadjacent vertices and $t$ singletons. We need to give these groups distinct colors so that every color has an even number of requests left in $S$. Each use of a color on a vertex of $S$ or an edge of $Q$ removes one request for that color in $S$. Thus the colors used on an odd number of edges of $Q$ must label pairs when $|S|$ is odd and singletons when $|S|$ is even. There are exactly $p(S)$ labels of the required type, by the formula for $p(S)$. The congruence $e(Q)=\Delta|S|-2e(J)\equiv p(S)\pmod2$ permits us to prescribe these parities on $Q$. In $\overline J$ each vertex has degree $m+d_Q(v)$.

Color $Q\cup D$ first by Theorem~\ref{src82} with $\alpha=1/100$, and set $k_0=4+4e(Q)/\Delta$. At most $2\eta\Delta/\tau$ vertices of $G$ have degree at least $\tau\Delta$ in $Q$. In (1) we also include all of $X$ in $Z$. Taking $\eta$ sufficiently small and $\Delta$ sufficiently large ensures the theorem's size bounds, $k_0+|Z|+|X|+4<\min\{\tau,\beta\}\Delta/10$ in (1), and $k_0+|Z|+4<\gamma^2\Delta/1000$ in (2). In both cases we also require $k_0+3|Z|+5<\beta\Delta/2$. Only the parities and the bound $k_0$ of this coloring will be used.

\smallskip\noindent\textbf{Choosing the groups.}
In (1), we find the pairs and assign the singleton colors with one perfect matching. Delete the edges joining two high vertices from $\overline J$ and add $t$ dummy vertices, one for each singleton label, adjacent to the low vertices permitting that label. This graph has order $2q$ and minimum degree at least $q$. Indeed a low vertex has at least $m+d_Q(v)+t-d_Q(v)$ neighbors, a high vertex at least $m+\tau\Delta-|Z|$, and a dummy at least $|S|-k_0-|Z|$. Lemma~\ref{lem:matching-bound} gives a perfect matching. It labels the singletons and supplies $m=q-t$ pairs with at most one high member each.

For each $x\in X$, choose an unused pair of low vertices, neither of which is adjacent to $x$, and add $x$ to that pair. At most $\Delta/2$ pairs meet its inner neighbors, at most $|Z|$ contain a high vertex, and fewer than $|X|$ have been used. Thus $\Delta/2+|Z|+|X|<m$ leaves a choice. Each resulting group has at most one high member and at most two low members, so its colored edges exclude at most $\Delta/2+|Z|+2\tau\Delta$ labels. A label occurs at the ends of at most $k_0$ edges of $Q$ and at most $|Z|$ vertices of $D$, excluding at most $2k_0+|Z|$ groups. Since $\tau<1/8$ and $k_0+|Z|+|X|+4<\min\{\tau,\beta\}\Delta/10$,
\[
 \Delta/2+2\tau\Delta+2k_0+2|Z|<m=q-|X|-3 .
\]
Hall therefore assigns all $m$ pair labels.

In (2), first give the high vertices distinct colors avoiding their at most $\Delta/2+|Z|$ incident colors. We choose one matching of low nonedges that will supply both the partners of exterior high vertices and the pairs needed afterwards. Let $R=\overline J[S\setminus Z]$. Then $|V(R)|\ge q+m-|Z|$, $\delta(R)\ge m-|Z|$ and $\Delta(R)\le m+\tau\Delta$. By Vizing's edge-coloring theorem for simple graphs, some color class of $R$ is a matching $M$ with
\[
 |M|\ge\frac{e(R)}{\Delta(R)+1}
 \ge\frac{|V(R)|(m-|Z|)}{2(m+\tau\Delta+1)}
 >\frac{|V(R)|}{2}-\frac{\gamma\Delta}{16}.
\]
Indeed $|V(R)|\le2\Delta$, $m\ge\gamma\Delta$ and $(|Z|+\tau\Delta+1)/\gamma<\gamma\Delta/16$. Since $q-m=t\ge\gamma\Delta$ and $m\ge\gamma\Delta$, this gives $|M|>\max\{m,\Delta/2\}+k_0+2|Z|$.

If a high vertex in $S$ needs a partner, it has at least $m-|Z|$ low nonneighbors in $S$. At most $k_0$ forbid its color and at most $2|Z|$ have already been used. For an exterior high vertex, at most $\Delta/2+k_0$ edges of $M$ meet a neighbor in $S$ or a vertex forbidding its color. Choose a surviving edge avoiding the previously used vertices. Use both ends for a pair or one for a singleton, as its color requires. In all, the high classes use at most $2|Z|$ low vertices, leaving at least $m$ edges of $M$ intact. Take as many as there are pair labels left and make the remaining vertices singletons.

Assign the remaining pair labels and singleton labels separately. Each time, match the groups to the unused labels of that type. There are at least $\gamma\Delta-|Z|$ on each side. At most $2\tau\Delta$ edges of $Q$ meet a group, so these edges exclude at most $2\tau\Delta$ labels. Each label occurs on at most $k_0$ edges of $Q$, so at most $k_0$ groups exclude it. The inequality $2\tau\Delta+k_0<\gamma\Delta-|Z|$ gives the labels by Hall's criterion. Give low exterior vertices distinct colors greedily. Other exterior vertices and the incident boundary edges and inner neighbors exclude in total at most $|X|-1+2\tau\Delta<q$.

\smallskip\noindent\textbf{Coloring the stars.}
In both cases finish the stars at the high vertices one at a time. At each center at least $\Delta/2-|Z|-1$ colors remain, at least its uncolored degree. Every leaf is low and excludes at most $\tau\Delta+|Z|+1$ colors. At most $k_0+|Z|+3$ leaves exclude any given color, since all leaves of the star lie on one side of $Q$ and each earlier star used the color at most once. Here $\tau\Delta+k_0+2|Z|+4<\Delta/2-|Z|-1$, so Hall completes the star. The private edges make the inner palettes exact. Each internal edge removes two requests of its color and the completed centers have none left. Thus all request counts stay even. Each remaining inner vertex excludes at most $\tau\Delta+|Z|+1$ colors, and each color is absent from at most $k_0+|Z|+3$ inner palettes. Each remaining exterior edge has two low ends and loses at most $2\tau\Delta+2|Z|+2$ colors.
\end{proof}

\section{Proof of Theorem~\ref{thm:two}: two cores}\label{sec:two}
A color may be requested an odd number of times on each core, even though its total number of requests is even. Consider a path $uxv$ with $u\in A$, $v\in B$, and $x$ outside the two cores. If $ux$ is red and $xv$ is blue, we may interchange red and blue on the path whenever the other color is free at each end. At $x$ both colors are still used. At $u$ and $v$ the color supplied by the path changes. Thus the remaining requests for red and blue change parity on each core. The same holds for any alternating path between the cores whose internal vertices lie outside them.

We first choose such paths when $\defi(J)<\Delta$, proving part~(2). For part~(1), we count the edges between the cores and the two-edge paths through exceptional vertices. If this count is too small, we use the fact that the deficient vertices form a clique to locate the deficiency on one core.

Throughout this section $\varepsilon$ denotes the tolerance in Theorem~\ref{thm:palettes} for length three and density $1/4$. Lemma~\ref{lem:walks} supplies these walks in a core of order $m$ and minimum degree at least $3m/4$.

\subsection{Two cores of small total deficiency}\label{sec:two-small}
\begin{proof}[Proof of Theorem~\ref{thm:two}(2)]
To make each color's request count even on both cores, we enlarge the cores and choose paths of length one or two between them. We assign one path to each edge of a tree on the colors and switch colors starting at the leaves.

Write $q=\Delta+1$ and choose $0<\lambda<\min\{10^{-4},\varepsilon/100\}$. Take $0<\alpha<\lambda^2/100$ sufficiently small for Corollary~\ref{src84}(1) and the separator claim in Theorem~\ref{src71} with $s_0=\lceil2/\lambda\rceil+82$. Choose the theorem's tolerance $\eta<\alpha/10$ and take $\Delta$ sufficiently large.

\smallskip\noindent\textbf{Preparing the boundary.}
Pad $G$ to order $2\Delta-1$ by Lemma~\ref{lem:conformability}\ref{lem:padding}. Among sets $S$ containing the given cores $A,B$, minimize $\defi(G[S])$ and let $Q$ be the auxiliary graph of $S$. The original vertex set $V(J)$ contains both cores, so $e(Q)=\defi(G[S])<\Delta$. In $Q$, the \hyperlink{one-vertex-boundary}{boundary formula} gives degree at most $\Delta/2$ at free vertices. On either core its internal minimum degree gives auxiliary degree at most $\eta\Delta$.

If $e(Q)>p(S)$ and $2\Delta(Q)>e(Q)+p(S)$, move a vertex as in the boundary formula. The new deficiency is below both $\Delta$ and the new parity count. Remove the moved vertex from its core if it belonged to one. Use $S$ for the resulting set, set $J=G[S]$, and take $Q$ to be its auxiliary graph. Set $U=S\setminus(A\cup B)$ and $X=V(G)\setminus S$. The original core bounds, allowing for the loss of one vertex and one internal neighbor, give
\[
 |U|,|X|\le\alpha\Delta,\qquad
 (1-\alpha)\Delta\le |A|,|B|\le(1+\alpha)\Delta,\qquad
 \delta(J[A]),\delta(J[B])\ge(1-\alpha)\Delta.
\]
We distinguish three cases according to the order of $J$ and the number of edges of $Q$. In each case we specify a set $U_0\subseteq U$ of at most $1/\lambda$ vertices, and every vertex of $J-U_0$ has degree at least $(1-\lambda)\Delta$ in $J$.

\begin{enumerate}
\item If $|S|$ is even and $e(Q)\le p(S)$, then $p(S)=|X|+3$. Here $e(Q)<|S|$, so $J$ has maximum degree $\Delta$ and is conformable by admissibility. The boundary has at most $e(Q)\le |X|+3<(\Delta+1)/2$ edges, and $|X|<\Delta/2$. Lemma~\ref{src93}, including its exterior conclusion, leaves exact even palettes. Each inner vertex excludes at most $e(Q)+1$ colors, and each color is absent from at most two inner palettes. Take $U_0=\varnothing$.
\item If $p(S)<e(Q)$ and $2\Delta(Q)\le e(Q)+p(S)$, no vertex was moved, so $\Delta(Q)\le\Delta/2$. Apply Corollary~\ref{src84}(1) with thresholds $\tau=\beta=\lambda$ and $\gamma=1/4$. Indeed $p(S)\equiv e(Q)\pmod2$, $e(Q)<\Delta$, and the exterior has sufficiently small order by the choice of $\alpha$. All exterior edges are colored. Take $U_0=\{v\in S:d_Q(v)\ge\lambda\Delta\}$, which misses both cores and has size at most $1/\lambda$. Only edges of $J-U_0$ remain. Its palettes are exact and even. In the coloring given by the corollary, a color occurs at most twice on the vertices of $S$ and on at most $4+4e(Q)/\Delta\le8$ edges of $Q$. Each inner star with center in $U_0$ uses that color on at most one edge to a surviving vertex. Thus at most $10+|U_0|$ surviving vertices exclude any given color. Each remaining vertex excludes at most $1+\lambda\Delta+|U_0|$ colors.
\item If $|S|$ is odd and $e(Q)\le p(S)$, use the preparation in Lemma~\ref{src92}. It gives a supported saturated extremal vertex-coloring with nonempty classes $V_i$, assigns the $e(Q)$ even colors bijectively to $E(Q)$, and colors the exterior. When $|S|=2\Delta-1$, fix the private omissions by Lemma~\ref{src72}. Set $U_0=\{v\in S:d_Q(v)\ge\lambda\Delta\}$. Every class has size at most $6\alpha\Delta$, since an independent set contains at most $2\alpha\Delta+1$ vertices in either core and at most $\alpha\Delta$ outside them.
\end{enumerate}

\smallskip\noindent\textbf{Enlarging the cores.}
Move each vertex of $U\setminus U_0$ with fewer than $\lambda^2\Delta$ neighbors in the original $B$ into $A$, and symmetrically for vertices with fewer than $\lambda^2\Delta$ neighbors in the original $A$. The two tests cannot both hold, since the vertex has degree at least $(1-\lambda)\Delta$ and $|U|\le\alpha\Delta$. Write $A^*,B^*$ for the enlarged vertex sets. Let $D=J[A^*,B^*]$ and let $T$ be the vertices of $U\setminus U_0$ outside $A^*\cup B^*$. We call the edges of $D$ direct edges. Each vertex of $T$ has at least $\lambda^2\Delta$ neighbors in each original core. Every enlarged-core vertex has at most $r=(\lambda^2+\alpha)\Delta$ neighbors outside its own core. This follows from the original internal degree bound for an original vertex and from the test and $|U|\le\alpha\Delta$ for a moved vertex.

\smallskip\noindent\textbf{Coloring the high stars.}
Only in case (3) do edges incident with $U_0$ remain uncolored. We use all $q$ colors. Besides the vertex colors, only the colors on the edges of $Q$ are excluded, giving at most $e(Q)\le p(S)\le q-3$ additional exclusions in total. At most $6\alpha\Delta+1<q/8$ vertices forbid any given color. The set $U_0$ contains every vertex with more than $q/8$ additional exclusions, and $q\ge12|U_0|+16$. Each requested color is available at a neighbor by Lemma~\ref{src72}, so Lemma~\ref{src51} colors the edges at $U_0$. For each color at most $1+|U_0|$ surviving vertices outside its class exclude it, counting its possible omission and one edge per high star.

In all three preparations the palettes are exact and each of the $q$ colors is requested an even number of times in total. Every edge of $J-U_0$ is still uncolored. We now make the requests even on each enlarged core separately.

\smallskip\noindent\textbf{Choosing the paths.}
Use the direct edges as paths of length one and choose up to $\ell=\lfloor\lambda^2\Delta/2\rfloor$ paths at each vertex of $T$, stopping when we have $\Delta$ paths. At each center, pair distinct edges into the original $A$ with distinct edges into the original $B$. The resulting paths are edge-disjoint. Each center lies on at most $\ell$ paths, and each core endpoint on at most $r$, since each path there uses an edge leaving its core.

Suppose these choices give fewer than $\Delta$ paths, so $e(D)+\ell|T|<\Delta$. Set $Y=U_0\cup T$. Each vertex of $U_0$ contributes at least $\lambda\Delta\ge\ell$ to $\defi(J;Y)$, so $|Y|\ell\le\defi(J;Y)+\ell|T|<2\Delta$. In particular $|Y|\le6/\lambda^2$ and $2\ell\ge |Y|+3$ for large $\Delta$. The \hyperlink{two-core-degree-count}{degree count} for $A^*,B^*,Y$ in $J$, using $\defi(J)=e(Q)$, gives
\[
 2(e(D)+\ell|T|)\ge3\Delta-e(Q)+2|Y|\ell-(|Y|+2)(|Y|+1)
 \ge3\Delta-e(Q)-2>2\Delta-2.
\]
The left side is an even integer greater than $2\Delta-2$, so $e(D)+\ell|T|\ge\Delta$, a contradiction.
\smallskip\noindent\textbf{Assigning the colors to paths.}
A path forbids a color if some vertex on it excludes that color. In case (3), mark each color whose vertex class $V_i$ meets more than $\Delta/9$ of the chosen paths. In the other two cases, leave all colors unmarked. There are at most $27$ marked colors, since the $\Delta$ chosen paths have at most $3\Delta$ vertex occurrences in total. Each unmarked color is forbidden on at most $\Delta/8$ paths. Indeed, in case (3), at most $\Delta/9$ paths meet its class, and at most $(1+|U_0|)r<\Delta/72$ paths meet a vertex outside its class that excludes it. In cases (1) and (2), the vertices excluding the color lie on at most $(10+|U_0|)r<\Delta/72$ paths in total.

Choose one path for each marked color $i$ in turn. Delete $V_i$, the vertices of $U_0$, the at most $1+|U_0|$ other surviving vertices that exclude $i$, and the at most $81$ vertices on earlier marked paths. At most $s_0$ vertices outside $V_i$ were deleted. Both enlarged cores still have more than $\Delta/2$ vertices. Since $|V_i|\le6\alpha\Delta$ and $2\Delta-|S|\le\alpha\Delta+1$, the \hyperlink{bounded-class-separator}{separator claim} in $J$ gives a surviving direct edge or a surviving vertex of $T$. Use the edge if available. At a surviving center choose an edge into each original core, avoiding deleted vertices and the edges of the original paths. There are at least $\lambda^2\Delta$ choices on each side and at most $6\alpha\Delta+s_0+\ell$ exclusions. The paths chosen for marked colors are pairwise vertex-disjoint. A marked path can use an original path edge only when both paths are the same direct edge. If there are $t$ marked colors, retain $\Delta-t$ of the original paths that share no edge with a path chosen for a marked color. Call these the unmarked paths.

\smallskip\noindent\emph{Assigning pairs of colors.}\hypertarget{two-core-path-labels}{}
In both applications each path forbids at most $q/100$ colors and shares a vertex with
at most $q/100$ other paths. Each unmarked color is forbidden on at
most $q/6$ unmarked paths, and there are $t\le q/100$ marked colors.
Here each vertex excludes at most $1+\lambda\Delta+|U_0|$ colors and lies on at most $r+1$ paths. These bounds and the preceding count for an unmarked color give the stated estimates.

Match the unmarked paths to distinct available unmarked colors by Hall's criterion, since $q/100+q/6<q-t$. Start the chain at the unique unmatched color. Each other color has a path, either from the matching or from the earlier choice for a marked color. Append unused unmarked colors until the chain has $\lceil2q/3\rceil$ colors. For each new edge of the chain, use the path assigned to the color just appended. Before reaching this length, more than $q/4$ unmarked paths remain. At most $q/6$ forbid the last color and at most $q/100$ meet the last path, so one extends the chain.

Attach each remaining color as a leaf at a distinct chain vertex, using its own path. At most $q/100$ colors are forbidden on this path. We must also exclude the two end colors of every chain edge whose path it meets. This rules out at most $2q/100$ further parents. Fewer than $q/3$ parents have already been used. Thus a parent is available. The resulting tree has maximum degree three, and paths sharing a color are vertex-disjoint, as in Figure~\ref{fig:two-core-switch}.

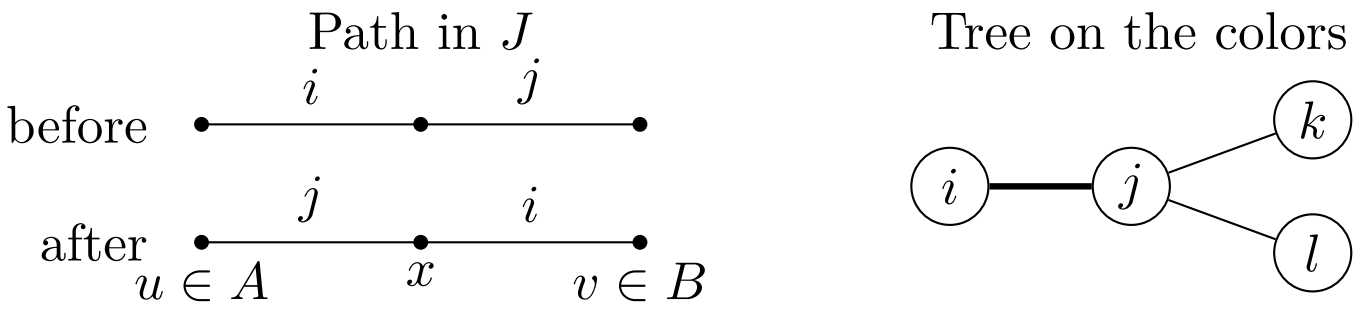
\begin{figure}[ht]
\centering
\begin{tikzpicture}[x=1cm,y=1cm,font=\small,
  col/.style={circle,draw,inner sep=0pt,minimum size=5.1mm}]
  \node at (1.45,1.08) {Path in $J$};
  \node at (6.2,1.08) {Tree on the colors};
  \node[anchor=east] at (-.22,.46) {before};
  \node[anchor=east] at (-.22,-.32) {after};
  \draw (0,.46)--node[above] {$i$} (1.45,.46)--node[above] {$j$} (2.9,.46);
  \draw (0,-.32)--node[above] {$j$} (1.45,-.32)--node[above] {$i$} (2.9,-.32);
  \foreach \xx in {0,1.45,2.9} {
    \fill (\xx,.46) circle (1.4pt);
    \fill (\xx,-.32) circle (1.4pt);
  }
  \node[below] at (0,-.32) {$u\in A$};
  \node[below] at (1.45,-.32) {$x$};
  \node[below] at (2.9,-.32) {$v\in B$};
  \node[col] (ci) at (4.95,.05) {$i$};
  \node[col] (cj) at (6.15,.05) {$j$};
  \node[col] (ck) at (7.35,.49) {$k$};
  \node[col] (cl) at (7.35,-.39) {$l$};
  \draw[very thick] (ci)--(cj);
  \draw (cj)--(ck) (cj)--(cl);
\end{tikzpicture}
\caption{Switching the path $uxv$ changes which of $i,j$ is used at $u$ and at $v$. Both colors are still used at $x$. If $i$ is a leaf of the color tree and is requested an odd number of times on $A$, the switch makes this number even. We can then delete the tree edge $ij$.}
\label{fig:two-core-switch}
\end{figure}

\smallskip\noindent\phantomsection\label{par:two-core-finish}\hypertarget{two-core-finish}{\textbf{Parity correction on the two cores.}}
We give the parity correction in a form also used in Lemma~\ref{lem:two-cut-test}. Let $R$ be the remaining graph, including the selected paths. Its palettes are exact, and each of the $q$ colors is requested an even number of times in total. Set $U'=V(R)\setminus(A\cup B)$. Suppose that for some $1\le b\le q/100$,
\[
 |U'|\le b,\qquad \Delta(R[A,B])\le b,\qquad |A|+|B|\le3q.
\]
Initially, at most $b$ vertices of $A\cup B$ exclude any given color. Each vertex initially excludes at most $b$ colors, except that vertices of an independent set $Z\subseteq U'$ in $R$ may exclude up to $q/2+b$ colors.

The selected paths are edge-disjoint, join $A$ to $B$, and have all internal vertices in $U'\setminus Z$. Each path has two labels available at every vertex of the path. The pairs of labels form the edges of a tree on the $q$ colors. The tree has maximum degree at most three, and each tree edge corresponds to one path. Paths sharing a label are vertex-disjoint, and each vertex belongs to at most $b$ paths. We shall color every edge outside the two cores so that the remaining palettes on each core are exact and even. Each core vertex will exclude at most $3b$ colors, and each color will be absent from at most $16b$ core palettes.

Here the core vertex sets are $A^*,B^*$, with $U'=T$, $Z=\varnothing$ and $b=2\lambda q$. Their total order is at most $2\Delta-1$. The size of $T$ is at most $\alpha\Delta$, each vertex has at most $r$ neighbors in the opposite core, and each lies on at most $r+1$ chosen paths. Each core vertex excludes at most $1+\lambda\Delta+|U_0|$ colors, and at most $6\alpha\Delta+10+|U_0|$ core vertices exclude any given color. These quantities are all at most $b$ for large $\Delta$.

Give each path either of its alternating colorings. Keep both labels reserved at each endpoint until we have made the switches. An internal vertex uses both labels in either orientation, as in Figure~\ref{fig:two-core-switch}. Each vertex has at most $2b$ labels in use or reserved on its paths, and each color has at most six path endpoints because the tree has maximum degree three.

First color the remaining edges inside $U'$ greedily. Since $Z$ is independent, the two ends of any such edge initially exclude at most $q/2+2b$ colors between them. The paths account for at most $4b$ more, and earlier edges inside $U'$ for at most $2b$. Their sum is less than $q$.

Next give each remaining direct edge between $A,B$ a least-used permissible color, counting only edges colored in this step. At either end at most $b+2b+b=4b$ colors are excluded by its initial palette, its paths and earlier direct edges. Thus at least $q/2$ colors are available. There are $e_R(A,B)\le b\min\{|A|,|B|\}\le3bq/2$ edges between the cores. Consider the last edge assigned a given color. When we colored this edge, each permissible color had already been used at least as often as the color we chose. Hence each color is used at most $1+2e_R(A,B)/q\le4b$ times in this step.

It remains to color the stars from $U'$ to the cores. At each center the palette has exactly as many colors as there are edges left, since each colored edge used one color there. A center in $Z$ lies on no path and has at least $q/2-b-|U'|\ge q/2-2b$ colors left. At any other center at least $q-b-2b-|U'|\ge q-4b$ colors remain. We color the stars in turn. At a core leaf the initial exclusions, path labels, direct edges, and preceding stars forbid at most $b+2b+b+b=5b$ colors. For any one color the same four contributions exclude at most
\[
 b+6+2(4b)+|U'|\le16b
\]
leaves. Here the term six allows for both endpoints of each of the three possible paths of that color. Since $5b+16b<q/2-2b$, the Hall criterion gives a bijection from the remaining colors at the center to the edges of its star.

\smallskip\noindent\textbf{Switching along the tree.}
Only the edges within $A$ and within $B$ remain uncolored. Each color is requested an even number of times in total, so it suffices to make its request count on $A$ even. These counts, including unused reserved colors, sum to $2e(R[A])$. Root the color tree. If a leaf color is requested an odd number of times on $A$, switch it with its parent color along their path. This changes just those two parities on each core, as in Figure~\ref{fig:two-core-switch}. Delete the leaf and repeat. At the last vertex of the tree the count is even, since the sum of the counts on $A$ is even. No vertex outside the cores has a request, so each count on $B$ is even as well.

Release the reservations. Each core vertex excludes at most $3b$ colors: at most $b$ initially, $b$ on edges to the opposite core, and $b$ on edges to $U'$. The bound of $16b$ excluded vertices per color already counts both labels at every path endpoint, so it holds after switching.

Here $16b=32\lambda q<\varepsilon(1-\alpha)\Delta$ for sufficiently large $\Delta$. All internal edges of either enlarged core remain uncolored. Its order lies between $(1-\alpha)\Delta$ and $(1+2\alpha)\Delta$, and its minimum degree is at least $(1-\lambda)\Delta-r$, since its vertices have degree at least $(1-\lambda)\Delta$ in $J$ and at most $r$ outside the core. This exceeds three quarters of its order. Lemma~\ref{lem:walks} gives the required density of walks of length three. Theorem~\ref{thm:palettes} completes the two cores.
\end{proof}

\subsection{Edge-disjoint paths between the cores}
We next give a condition that guarantees the paths needed for the parity correction.
\begin{lemma}\label{lem:two-cut-test}
There are constants $0<\gamma<\lambda$ and $\Delta_0$ with the following property. Let $G$ be an admissible graph on $2\Delta-1$ vertices with maximum degree $\Delta\ge\Delta_0$. Let $A,B,U$ partition $V(G)$, where $|U|\le\gamma\Delta$, $\bigl||A|-\Delta\bigr|,\bigl||B|-\Delta\bigr|\le\gamma\Delta$, and $\delta(G[A]),\delta(G[B])\ge(1-\gamma)\Delta$. If
\[
 e_G(A,B)+
 \sum_{\substack{v\in U\\ d_G(v)\ge(1-\gamma)\Delta}}
 \min\{d_G(v,A),d_G(v,B),\lfloor\lambda\Delta\rfloor\}
 \ \ge\ \Delta,
\]
then $G$ has a total $(\Delta+1)$-coloring.
\end{lemma}
\begin{proof}
We choose the paths between the cores before coloring the auxiliary graph, so that we can bound the number of paths on which each color is forbidden.

Write $q=\Delta+1$ and take $\lambda=\min\{10^{-3},\varepsilon/100\}$.
Use Corollary~\ref{src84}(1) with $\tau=\beta=\lambda$ and $\gamma=1/4$.
Choose $\gamma<\lambda/100$ below the tolerance of
Section~\ref{sec:two-small} and at most $\lambda/10^4$ for the exterior order bound in that corollary,
with $2\gamma$ below its deficiency tolerance. Take $\Delta$ sufficiently large.

The inequality in the hypothesis gives $\Delta$ edge-disjoint paths between $A$ and $B$. Use the direct edges, and at each eligible vertex $v$ pair edges from $v$ into $A$ with distinct edges from $v$ into $B$, up to the number in the sum. Let $\omega(v)$ count the chosen paths containing $v$. Each path contains at most three vertices, so $\sum_v\omega(v)\le3\Delta$. A core vertex lies on at most $\gamma\Delta$ paths
by its internal minimum degree, and a center on at most $\lambda\Delta$.

Choose $S\supseteq A\cup B$ minimizing $\defi(G[S])$, and let $Q$ be its auxiliary graph. Comparison
with $A\cup B$ gives $e(Q)\le2\gamma\Delta^2$. If $e(Q)<\Delta$,
Section~\ref{sec:two-small} applies. Otherwise $Q$
has maximum degree at most $\Delta/2$ by minimality at free vertices
and the internal degree bound on the cores. Each path center has at
least $(1-2\gamma)\Delta$ neighbors in the cores, so belongs to $S$
and has auxiliary degree at most $2\gamma\Delta$. Every path vertex
is therefore low. The \hyperlink{one-vertex-boundary}{boundary formula}
gives $p(S)\equiv e(Q)\pmod2$, and the order of $S$ gives $0\le p(S)\le\Delta$.
Thus $p(S)\le e(Q)$ and $2\Delta(Q)\le\Delta\le e(Q)+p(S)$.

Follow the proof of Corollary~\ref{src84}(1) until all vertices, all edges of $Q$, all exterior edges, and the edges joining high vertices inside $S$ have been colored. For the edges of $Q$ and the edges joining high vertices on the same side, apply Theorem~\ref{src82} with the weights $\omega$. These weights are zero at high vertices, $\sum_v d_Q(v)\omega(v)\le6\gamma\Delta^2$,
and the denominator in the weight estimate is
$s_0=\lfloor\Delta/2\rfloor\ge\Delta/3$. Thus a color is forbidden on
at most $(4\lambda+36\gamma)\Delta<q/6$ paths, allowing for its at
most two vertex occurrences. Each path forbids at most
$3(1+2\gamma\Delta)<q/100$ colors and meets at most
$3\lambda\Delta<q/100$ others. The
\hyperlink{two-core-path-labels}{chain and leaf construction in Section~\ref*{sec:two-small}} gives the required tree with no marked colors.

Apply the \hyperlink{two-core-finish}{parity correction on the two cores} from Section~\ref{sec:two-small} (p.~\pageref{par:two-core-finish}) to the uncolored graph in $S$, with $b=2\lambda q$,
$U'=S\setminus(A\cup B)$ and $Z$ its high vertices. The palettes are
exact and globally even, and $Z$ is independent in the uncolored graph.
We have $|U'|\le\gamma\Delta$, and each core vertex has at most $\gamma\Delta$ neighbors in the other core.
Each vertex outside $Z$ excludes at most $1+\lambda\Delta$ colors, and each vertex in $Z$ excludes at most $1+\Delta/2+|U'|$ colors. Each color is absent from at most $2+(4+4e(Q)/\Delta)\le6+8\gamma\Delta$ core palettes, due to its vertex class and the edges of $Q$ of that color. These estimates meet the common bounds for $b$,
and the two core orders sum to less than $3q$. The resulting palettes are exact and even. Both exclusion bounds are at most $16b<\varepsilon(1-\gamma)\Delta$.
All internal edges remain, and the internal minimum degrees exceed
three quarters of the corresponding orders. Lemma~\ref{lem:walks}
and Theorem~\ref{thm:palettes} complete both cores.
\end{proof}

\subsection{Completion of the proof}
\begin{proof}[Proof of Theorem~\ref{thm:two}]
Section~\ref{sec:two-small} proves part~(2). It remains to prove part~(1), where the deficient vertices form a clique. We first handle the case in which one core contains many deficient vertices and their total deficiency exceeds $\Delta$.

\smallskip\noindent\textbf{Assertion (large deficiency on one core).}
For every $\tau>0$ there exist $\eta>0$ and an integer $n_0$ with the following property. Let $G$ be an admissible graph on $n\ge n_0$ vertices with maximum degree $\Delta=(n+1)/2$, whose deficient vertices form a clique. Let $A_0,B\subseteq V(G)$ be disjoint sets satisfying
\[
 \bigl||A_0|-\Delta\bigr|,\bigl||B|-\Delta\bigr|\le\eta\Delta,
 \qquad \delta(G[A_0]),\delta(G[B])\ge(1-\eta)\Delta,
\]
with $|V(G)\setminus(A_0\cup B)|\le\eta\Delta$. Suppose at least $\tau\Delta$ vertices of $A_0$ are deficient and
\[
 \sum_{v\in A_0}(\Delta-d_G(v))\ge\Delta+1.
\]
Then $G$ has a total $(\Delta+1)$-coloring.

\begin{proof}[Proof of the assertion]
To make the requests even for each color, we prescribe the parity of its auxiliary edge class on $B$ and use the private edges at deficient vertices on $A_0$.

Decrease $\tau$ to at most $1/2$.
Choose $0<\alpha_1<\min\{1,\tau,\varepsilon\}/100$ and $0<\eta\le\alpha_1^2/4$.
Use $\alpha_1$ in Theorem~\ref{src82}, and take $n_0$ sufficiently large for this theorem and for Lemmas~\ref{src92} and~\ref{src93} with order margin $1/2$. Then $100(\eta\Delta+1)<\alpha_1\Delta$ and $\eta\Delta+2\le\alpha_1^2\Delta$. Set $q=\Delta+1$.

Among sets containing $B$ and disjoint from $A_0$, choose $S=B\cup U_1$
to minimize $\defi(G[S])$. Write $J=G[S]$, $T=V(G)\setminus S=A_0\cup U_2$,
and $h=|U_1|+|U_2|+1\le\eta\Delta+1$. The order of $J$ is between
$(1-\eta)\Delta$ and $(1+2\eta)\Delta$, and comparison with $B$ gives
$\defi(J)\le2\eta\Delta^2$. Let $Q$ consist of the boundary and private edges of $S$, so $e(Q)=\defi(J)$.
For each $v\in A_0\cup B$, we have $d_Q(v)\le\eta\Delta$.
Moving one vertex $v$ of $U_1\cup U_2$ changes $e(Q)$ by $\Delta-2d_Q(v)$,
so $d_Q(v)\le\Delta/2$. Moving both ends of an edge $uv$ in
$D=G[U_1]\cup G[U_2]$ changes $e(Q)$ by $2(\Delta-d_Q(u)-d_Q(v)-1)$, so
$d_Q(u)+d_Q(v)\le\Delta-1$.

\smallskip\noindent\textbf{Step 1. Correct the parities on $A_0$.}
Reserve $q$ private edges of $A_0$ meeting as many vertices as possible,
hence at least $\tau\Delta$ vertices. We specify how to color them once only the edges of $G[A_0]$ and the private edges there remain uncolored. At that stage at most $\alpha_1\Delta$ vertices of $A_0$ exclude any given color, and each vertex $v\in A_0$ has $\Delta-d_G(v)$ more available colors than uncolored edges of $G[A_0]$ incident with $v$.
Color the other private edges with least-used permissible colors. There
are at least $(1-\eta)\Delta$ choices per edge and at most
$2\eta\Delta^2$ edges, so a color gains at most $4\eta\Delta+1$
exclusions. Hence each color is still absent from fewer than $2\alpha_1\Delta$ palettes on $A_0$.

It remains to color the $q$ reserved edges so that each color is requested an even number of times on $A_0$. Let $s$ be the number of colors whose request count is odd. Since the palette sizes sum to $2e(G[A_0])+q$, the integer $q-s$ is even. It suffices to use each of the $s$ colors once and half of the other $q-s$ colors twice. The graph of
conflicts between these positions has maximum degree at most
$\eta\Delta$, since edges conflict only at their original vertex.
Each position forbids at most $\eta\Delta+1$ colors, since all its
internal edges remain, and each color is permitted at at least
$(\tau-2\alpha_1)\Delta$ positions on distinct vertices. Lemma~\ref{src41} assigns the prescribed colors to the reserved edges. Indeed, each multiplicity is at most two and $2(\eta\Delta+1)+4\eta\Delta<
(\tau-2\alpha_1)\Delta$. The palettes are now exact and even. Each vertex excludes at most $\eta\Delta+1$ colors, and each color is absent from at most $2\alpha_1\Delta+2$ palettes.
The internal minimum degree exceeds three quarters of the order, so
Lemma~\ref{lem:walks} and Theorem~\ref{thm:palettes} finish $A_0$.

\smallskip\noindent\textbf{Step 2. Handle an inner graph of small deficiency.}
For odd $|S|$ with $e(Q)\le p(S)$, we have $|S|\ge q$: a smaller order would give $e(Q)\ge |S|(q-|S|)>p(S)$. Thus $e(Q)\le|S|-q$, and Lemma~\ref{src92} under its order bound with margin $1/2$ colors $G$.

If $|S|$ is odd, $e(Q)>p(S)$ and $2\Delta(Q)>e(Q)+p(S)$, make the one-vertex move. The new inner graph $J'=G[S']$ has even order and deficiency at most $\Delta-p(S)-2\le\Delta-2$, strictly below $p(S')\le2q-|S'|$. If $|S|$ is even from the outset, use $J$ directly when $e(Q)\le\min\{p(S),\Delta-2\}$.

In either case the chosen even graph has deficiency at most $\Delta-2$ and order at least $\Delta+1$. For the latter claim, a nonempty graph on $m\le\Delta$ vertices has deficiency at least $m(\Delta+1-m)\ge\Delta$, by simplicity. Its deficiency is therefore smaller than its order, so it has maximum degree $\Delta$ and is conformable by admissibility. At most $\Delta-2$ edges of $G$ have exactly one end in this even subgraph. The excluded exterior star in Lemma~\ref{src93} cannot occur: before a move every degree in $Q$ is at most $\Delta/2$, while after a move the new deficiency is strictly below $2(\Delta+1)-|V(J')|$. Take all exterior vertices outside $A_0$ as centers for Lemma~\ref{src93}. There are at most $\eta\Delta+1$ such centers, and $\Delta+1\ge12(\eta\Delta+1)+16$ is included in the order threshold. These centers include every exterior vertex with more than $(\Delta+1)/8$ boundary edges, because an $A_0$ vertex has at most $2\eta\Delta+1<(\Delta+1)/8$ such edges. The lemma colors the auxiliary graph and the exterior stars. Its order bound also gives the inner coloring, since admissibility excludes the subdivided clique.

If a vertex of $A_0$ was moved inside, release its edges to $A_0$ and its private omissions when returning it. All exterior vertices outside $A_0$ were chosen as centers, so the remaining uncolored edges of $G$ are exactly $E(G[A_0])$. Every vertex $v\in A_0$ has $\Delta-d_G(v)$ more available colors than uncolored incident edges of $G[A_0]$, and each color is absent from at most $|U_2|+|U_1|+5\le\alpha_1\Delta$ palettes on $A_0$. Step~1 completes $A_0$.

\smallskip\noindent\textbf{Step 3. Prescribe the color-class parities on $Q$.}
In the remaining cases choose $p=\min\{e(Q),p(S)\}$ colors to occur on an odd number of edges of $Q$. In odd order Step~2 gives $p=p(S)$. These colors will label singletons in even order, and pairs or empty classes in odd order. In both cases
\[
 p\le e(Q),\qquad p\equiv e(Q)\pmod2,\qquad 2\Delta(Q)\le e(Q)+p.
\]
Color the whole of $Q\cup D$ by Theorem~\ref{src82}, before assigning vertex colors. In even order the even colors are few, so use the option with odd colors on $D$ apart from at most one edge, whose even color avoids $Q$.

\smallskip\noindent\textbf{Step 4. Assign the vertex colors on both sides.}
Call $v$ high if $d_Q(v)>\alpha_1\Delta$. All high vertices lie in $U_1\cup U_2$. On each side $Y\in\{S,T\}$ we first seek $(|Y|-q)^+$ independent pairs, leaving singletons and $(q-|Y|)^+$ empty classes. For $|Y|>q$, delete the edges between high vertices from the complement on $Y$. The minimum degree remains at least $|Y|-q$, since a high vertex originally had at least $|Y|-q+d_Q(v)$ nonneighbors and loses at most $h<\alpha_1\Delta$. Lemma~\ref{lem:matching-bound} supplies the required pairs on $T$.

On $S$ the pair colors are prescribed. Suppose $b=|S|-q>0$. Let $R$ be the reduced complement on $S$, let $M$ be a maximum matching in $R$, and set $W=S\setminus V(M)$. By maximality, $N_R(w)\subseteq V(M)$ for every $w\in W$, so $e_R(W,V(M))\ge b|W|$. For $xy\in M$, we have $e_R(\{x,y\},W)\le b+\Delta/2$. Indeed, if only one end has a neighbor in $W$, this follows from $\Delta(R)\le b+\Delta/2$, since $d_{\overline J}(v)=b+d_Q(v)$. If both ends have neighbors in $W$, they have the same unique neighbor there, since otherwise two edges to $W$ could replace $xy$. Summing over $xy\in M$ gives
\[
 b(|S|-2|M|)\le (b+\Delta/2)|M|,\qquad
 |M|\ge\frac{b|S|}{3b+\Delta/2}>3b/2
\]
by $b\le2\eta\Delta$. This gives $b+\min\{b,2\}$ candidate pairs, each with at most one high end.

For $b>0$ in odd order, each pair color occurs once on $Q$ and avoids $D$, since $p=b<\alpha_1\Delta$. In even order with $p=p(S)$, each pair color has at most two edges on $Q$, or one on $D$ and none on $Q$. When $b=1$ the sole even color avoids $Q$ and also $D$, since no edge $uv$ of $D$ meets all $p=\Delta$ odd colors by $d_Q(u)+d_Q(v)\le\Delta-1$. Thus in either order each pair color forbids at most $\min\{b,2\}$ candidates. Assign the $b$ colors greedily. When $|S|\le q$ only the empty classes require these labels.

There is one exception, when $|S|$ is even and $e(Q)<p(S)$. Step~2 and parity give $\Delta-2<e(Q)\le p(S)-2\le q-2$, so $e(Q)=\Delta-1$ is even, $p(S)=q$ and $|S|=q$. Use one pair and one empty class. A nonedge exists since $e(Q)>0$, and a high endpoint has more nonneighbors than there are high vertices. Thus we can choose a pair with at most one high end. As $p=e(Q)$, the two even colors avoid $Q$, and at most one occurs on $D$. Give a color avoiding $D$ to the pair and the other to the empty class.

For each $Y\in\{S,T\}$, we have $\bigl||Y|-q\bigr|\le2\eta\Delta+3$, since $|S|+|T|=2q-3$. With pairs and singletons of the prescribed sizes, it has $q-\bigl||Y|-q\bigr|$ singletons, except that the exceptional pair on $S$ uses two more singleton positions. At most $h$ vertices are high. Thus each side has at least $q-3\eta\Delta-6$ low singletons.

For every color labeling a pair or an empty class in $S$, give that color to a distinct low singleton in $T$. There are at most $2\eta\Delta+3$ such colors, including the two in the exceptional case. A pair with at most one high end sees at most $(1/2+\alpha_1)\Delta$ vertices across the boundary. Its color on $Q\cup D$ excludes at most $6+8\eta\Delta$ further vertices of $T$. Even after all earlier choices the number excluded is smaller than the supply of low singletons.

Match each remaining group containing a high vertex to an unused low
singleton on the other side that has no neighbor in the group. The same
neighbor bound applies and at most $h$ such choices are needed. All remaining groups on $S$ are singletons, and all vertices in the groups still to be matched are low. The vertices in each group have neighbors in at most $2\alpha_1\Delta$ groups on the other side. Hall's criterion therefore matches each remaining group to a group on the opposite side with no edge between them. We next assign a common color to each matched pair of groups, including the pairs that contain a high vertex. The union of the two groups contains at most three vertices, at most one of them high. The edges of $Q\cup D$ at these vertices exclude at most $(1/2+2\alpha_1)\Delta+3h$ colors. A color meets at most $2(4+8\eta\Delta)$ vertices of
$Q$ and at most $h$ vertices of $D$. At least $q-2\eta\Delta-3$ colors remain. Since $(1/2+2\alpha_1)\Delta+4h+8+16\eta\Delta<q-2\eta\Delta-3$, Hall's criterion gives the labels.

Color the remaining stars from $U_1$ into $B$ and from $U_2$ into $A_0$.
At each center at least $\Delta/2-h$ colors remain, and the number of remaining colors is at least the number of uncolored edges at that center.
A leaf in $B$ or $A_0$ excludes at most $\eta\Delta+h+1$ colors. For any one color, the edges of $Q$, the earlier stars and the vertex colors exclude it at no more than $4+8\eta\Delta+h+3$ leaves. The Hall criterion colors each star.
On $S$, the parity agreement of the vertex classes and $Q$ gave even
requests for every color. Coloring an internal edge removed two requests for its color, and no vertex of $U_1$ has any requests left. The remaining palettes on $B$ are exact and even. The same bounds show that each vertex of $B$ excludes at most $\eta\Delta+1$ colors and each color is absent from at most $\alpha_1\Delta$ palettes on $B$. Lemma~\ref{lem:walks} and Theorem~\ref{thm:palettes}
complete $B$. At each $v\in A_0$, we have $|\Pal(v)|=d_{G[A_0]}(v)+\Delta-d_G(v)$. Each color is also absent from at most $\alpha_1\Delta$ palettes on $A_0$.
Step~1 finishes $A_0$.
\end{proof}

We return to part~(1). We shall make every vertex of one core full and apply Lemma~\ref{lem:two-cut-test} to the paths between the cores.

Take $\gamma,\lambda$ from Lemma~\ref{lem:two-cut-test}. Choose
$0<\beta<\min\{\gamma,\lambda,1/100\}/10$ and set $\alpha_2=\beta^2/100$.
Take $\eta<\alpha_2\beta/100$ below the tolerances of the assertion for $\tau=\alpha_2$ and of Section~\ref{sec:two-small}, then take $n_0$ sufficiently large.

If both original cores contain at most $\alpha_2\Delta$ deficient vertices,
remove all those vertices from the cores. Otherwise label the original core
with more than $\alpha_2\Delta$ deficient vertices $A_0$. The other core
is full, since a deficient vertex there would see all those vertices of
$A_0$ and has at most $\eta\Delta$ neighbors outside its own core. If
the total deficiency on $A_0$ exceeds $\Delta$, the assertion applies to
the original cores.

In either case move each full exterior vertex with fewer than $\beta\Delta$
neighbors in one current core to the other, making the choices simultaneously.
There were at most $(2\alpha_2+\eta)\Delta$ exterior vertices before this
move, so each moved vertex has internal degree at least
$(1-\beta-2\alpha_2-\eta)\Delta$. Previously retained vertices lost at most
$\alpha_2\Delta$ neighbors to the initial removal. Denote the resulting cores
by $A,B$, with $B$ full and $A$ containing $A_0$ if it was selected. Each
order differs from $\Delta$ by at most $(2\alpha_2+2\eta)\Delta$. If the path count in Lemma~\ref{lem:two-cut-test} is at least $\Delta$, that lemma colors $G$. Thus suppose it is smaller, and set $m=e_G(A,B)<\Delta$.

Set $U=V(G)\setminus(A\cup B)$ and $t=\Delta-m>0$. We have $\defi(G;B)=0$ and $\defi(G;A)\le\Delta$. The \hyperlink{two-core-degree-count}{degree count for two large sets} gives $|A|,|B|\le\Delta$ and
\[
 \defi(G;U)+2t\le\defi(G;A)-\Delta+(|U|+2)(|U|+1)-2e(G[U]).
\]
Each full vertex of $U$ contributes at least $\beta\Delta$ to the path count in Lemma~\ref{lem:two-cut-test}, so there are fewer than $1/\beta$ of them. Every nonedge in $U$ meets a full vertex, since deficient vertices form a clique. Thus there are at most $|U|/\beta$ such nonedges. Subtracting twice the number of edges in $U$ from $(|U|+2)(|U|+1)$ therefore leaves at most $4|U|+2+2|U|/\beta\le3|U|/\beta+2$.

If both original cores had at most $\alpha_2\Delta$ deficient vertices, then $\defi(G;A)=0$ and $|U|\le(2\alpha_2+\eta)\Delta$, so $3|U|/\beta+2<\Delta$, a contradiction. Otherwise $|U|\le\eta\Delta$, giving $\defi(G;U)+2t\le3|U|/\beta+2<\alpha_2\Delta$. Every vertex of $U$ is therefore eligible for the test. A deficient vertex sees all the deficient vertices in $A_0$, and a full one has at least $\beta\Delta$ neighbors in $A$. Thus each has at least $t$ neighbors in $A$, and $\lfloor\lambda\Delta\rfloor\ge t$. Since all contributions from $U$ sum to less than $t$, each equals that vertex's degree into $B$. The test has counted the entire boundary of $B$, of size at least $|B|(\Delta+1-|B|)\ge\Delta$ since $B$ is full and $1\le|B|\le\Delta$. This proves part~(1).
\end{proof}
\Needspace{14\baselineskip}

\section{Proof of Theorem~\ref{thm:one}: one core}\label{sec:one-core}
We first show how to color the vertices and boundary edges when the core has small deficiency. We then modify the given core until we can use either this coloring or Corollary~\ref{src84}.

\subsection{Small deficiency}
We first assign distinct colors to the boundary and private edges. The only obstruction is an exterior vertex incident with all these edges and left without a vertex color.
\begin{lemma}\label{src91}
Fix a positive integer $q$. Let $G$ have a vertex partition $S,U$ and a proper vertex-coloring of $G[S]$ from $[q]$, where $|U|\le q$ and $e_G(S,U)\le q-2$. Obtain $Q$ from $G[S,U]$ by adding private leaf edges at vertices of $S$. Let $I\subseteq[q]$ have size $e(Q)$. Suppose that for each $i\in I$ there is an edge of $Q$ whose end in $S$ has vertex color different from $i$. Then the given coloring extends to a proper coloring of $V(G)\cup E(Q)$ from $[q]$, with distinct colors on $U$ and each color of $I$ used exactly once on $Q$, if and only if every $u\in U$ with $d_Q(u)=e(Q)$ has a color in $[q]\setminus I$ absent from $N_G(u)\cap S$.
\end{lemma}
\begin{proof}
If $u\in U$ meets every edge of $Q$, its incident edges use all colors in $I$, so $u$ needs a color outside $I$ that is absent from its neighbors in $S$. This condition holds automatically if $e(Q)<q/2$, since then $q-|I|>d_G(u,S)$. Conversely, suppose the condition holds. Each edge of $Q$ forbids only the color of its end in $S$, so it permits at least one of any two colors in $I$. By hypothesis each color is permitted on some edge. Hall's theorem gives a bijection from $I$ to $E(Q)$ respecting these restrictions.

If $U=\varnothing$, we are done. Otherwise order $U$ by nonincreasing degree into $S$ and let $u$ be first. If $u$ has no available color, its neighbors in $S$ and its boundary edges together use all $q$ colors. Writing $d=d_G(u,S)$, at least $q-d\ge2$ colors are absent from its neighbors, and at least $q-d$ distinct colors occur on them. Since every color outside $I$ occurs on a neighbor, our condition gives an edge $f$ of $Q$ away from $u$. Color $f$ with one of the absent colors that it permits. This color belongs to $I$, since it was previously blocked at $u$ by an incident edge. Each remaining color is allowed on some edge at $u$, since the neighbors of $u$ in $S$ have at least two distinct vertex colors. Hall's theorem again completes the bijection, now leaving the color of $f$ available at $u$.

Color $U$ greedily in the chosen order $u_1,\ldots,u_{|U|}$, using distinct colors. Set $d_j=d_G(u_j,S)$. If $j\ge2$ and $d_j>0$, each of the first two vertices has at least $d_j$ neighbors in $S$ and each of the next $j-2$ has at least one. Counting edges from these vertices into $S$ gives $2d_j+j-2\le e_G(S,U)\le q-2$. The neighbors in $S$, boundary edges and earlier vertex colors forbid at most $2d_j+j-1<q$ colors. A vertex of boundary degree zero needs only to avoid the earlier colors.
\end{proof}

For an odd-order core, we use the even-class colors once each on the auxiliary edges. We first choose a vertex-coloring that permits this assignment.
\begin{lemma}\label{src92}
Let $G$ be an admissible graph of maximum degree $\Delta$ and order at most $2\Delta-1$, and let $J$ be an induced subgraph of $G$ of odd order with $\defi(J)\le |V(J)|-\Delta-1$. Let $Y=\{v\in V(J):d_J(v)<\Delta\}$, and let $Q$ consist of the boundary edges of $J$ and the $\Delta-d_G(v)$ private edges at each $v\in V(J)$. Then there is a saturated vertex-coloring of $J$ supported on $Y$ that minimizes~\eqref{eq:potential} and has all classes nonempty. It extends to a proper partial total coloring from $[\Delta+1]$ of the graph obtained by adding the private edges to $G$. This coloring uses each even-class color on exactly one edge of $Q$, gives distinct colors to the exterior vertices, and uses only odd-class colors on the exterior edges. This leaves exact even palettes on $J$. At $|V(J)|=2\Delta-1$, the private omissions can be assigned when the internal matching or star is chosen.

For every $\gamma\in(0,1)$ there is $\Delta_0$, depending only on $\gamma$, such that if $\Delta\ge\Delta_0$ and $|V(J)|\le(2-\gamma)\Delta$, then this coloring can be chosen to extend to $G$. For fixed $b>0$ and odd $\ell\ge3$, it also extends when $\Delta$ is sufficiently large and $J$ contains at least $b\Delta^{\ell-1}$ $(u,v)$-walks of length $\ell$ for every $u,v$ with $d_J(u),d_J(v)\ge\Delta-\sqrt\Delta$. The preparation requires no admissibility when a supported saturated extremal vertex-coloring with all classes nonempty is supplied.
\end{lemma}
\begin{proof}
We first construct a vertex-coloring of $J$ with exactly $\defi(J)$ even classes and with an omission available outside each even class. We can then use these colors once each on the edges of $Q$.

\smallskip\noindent\textbf{Choosing the vertex colors.}
Since $\defi(J)\le |V(J)|-\Delta-1<|V(J)|$, we have $\Delta(J)=\Delta$. By admissibility, $J$ has a coloring with $p\le\defi(J)$ even classes. If $\defi(J)=0$, this coloring already has the required classes. Thus suppose $\defi(J)>0$. We have $p\equiv\defi(J)\pmod2$ by Lemma~\ref{lem:parity}.

We use Kempe changes to find a coloring with exactly $\defi(J)$ even classes. Interchanging two colors on one component of their induced subgraph changes the number of even classes by zero or two. In a $(k-1)$-degenerate graph any two $k$-vertex-colorings are joined by such changes. Indeed, delete a vertex $v$ of degree at most $k-1$ and lift the changes given by induction. If $v$ would join two components of the changing colors, it sees one color twice and hence at most $k-2$ distinct colors. First move $v$ to a spare color different from its own. After the last change give $v$ its target color.

Suppose $x,y$ are distinct deficient vertices. If $x,y$ belong to the same odd class and $p=\defi(J)$, the coloring is already saturated and supported on $Y$. Otherwise, if their colors agree, give $x$ a different color absent from its neighbors. This leaves at most $\defi(J)$ even classes. Moving from an even class cannot increase their number, and when $p<\defi(J)$ parity leaves room for an increase of two. Add $xy$ if absent. The maximum degree is still at most $\Delta$, so Lemma~\ref{lem:pairs} gives a coloring with $|V(J)|-\Delta-1\ge\defi(J)$ even classes. Join the two colorings of this graph by Kempe changes. At some step there are exactly $\defi(J)$ even classes. The edge $xy$ ensures that $x,y$ have different colors at this step, so no even class contains $Y$.

It remains to consider the case in which $x$ is the only deficient vertex. Set $H=J-x$. It suffices to find a $\Delta$-vertex-coloring of $H$ with exactly $d_J(x)=\Delta-\defi(J)$ odd classes. Giving $x$ a new singleton color will then leave precisely $\defi(J)$ even classes, all avoiding $x$.

Since $d_J(x)\ge2$, each component of $J$ contains a full vertex and hence at least $\Delta+1$ vertices. Thus $J$ is connected. Every nonempty induced subgraph of $H$ sends an edge to its complement in $J$, so $H$ is $(\Delta-1)$-degenerate.

We shall interpolate between two $\Delta$-vertex-colorings of $H$, one with at least $d_J(x)$ odd classes and one with at most $d_J(x)$. To obtain them, we remove one color from a $(\Delta+1)$-vertex-coloring of $H$ as follows. The number of odd classes stays the same or decreases by two. Discard an empty color if possible. Otherwise $|V(H)|<2(\Delta+1)$ gives a singleton. Uncolor its vertex and discard the color. Follow a path to a vertex of degree less than $\Delta$ in its component. If the uncolored vertex has neighbors of all $\Delta$ colors, each color occurs on exactly one neighbor. Give the uncolored vertex the color of the next vertex on the path and leave that next vertex uncolored. As soon as a color is missing, use it and stop. Only the discarded singleton and the last color change size.

Delete $x$ from the original coloring of $J$. If its class was even, $H$ has $\Delta+2-p\ge d_J(x)+2$ odd classes. If it was odd, either the original coloring suffices or $p\le\defi(J)-2$, giving $\Delta-p\ge d_J(x)+2$ odd classes. Discarding a color leaves at least $d_J(x)$ odd classes. To obtain the coloring with at most $d_J(x)$ odd classes, recall that only $x$ was deficient in $J$. Deleting $x$ reduces the degree of each of its neighbors by one, so $\defi(H)=d_J(x)<|V(H)|$. Thus $H$ has a full vertex and is conformable by admissibility. Its conformable coloring has at most $d_J(x)$ odd classes, and discarding a color preserves this bound. Interpolation now gives the desired count, since both endpoint counts and $d_J(x)=\defi(H)$ are even.

In each case we have found a saturated coloring supported on $Y$. Among these colorings minimize~\eqref{eq:potential}, and then maximize the number of nonempty classes. Lemma~\ref{src63} shows that all classes are nonempty. Admissibility was used only to obtain this partition; if a supported saturated extremal vertex-coloring with all classes nonempty is supplied, start with it instead.

\smallskip\noindent\textbf{Coloring the boundary and exterior.}

We may arrange that an odd class misses $Y$. Otherwise every odd class meets $Y$. Take a singleton $\{u\}$, which exists since $|V(J)|<2(\Delta+1)$. For each class $V_i$, count $|V_i\cap Y|+|V_i\cap N_J(u)|$. The total is $|Y|+d_J(u)<\defi(J)+\Delta+1$. Each odd class contributes at least one. Since exactly $\defi(J)$ classes are even, some even class contributes at most one.

Exchange $u$ with its neighbor in this even class if it has one, and otherwise with any member outside $Y$. In the first case the class misses $Y$. In the second it contains at most one vertex of $Y$ and has size at least two. The exchange is proper and preserves all sizes. The new singleton misses $Y$, and another odd class still meets $Y$, since there are $\Delta+1-\defi(J)\ge3$ odd classes. Thus support is preserved.

Each even color is allowed on some edge of $Q$ by support. The odd class missing $Y$ supplies a color absent from all inner boundary endpoints. Lemma~\ref{src91} now colors $Q$ and the exterior vertices, since both $e(Q)$ and the exterior order are at most $\Delta-2$.

Let $X=V(G)\setminus V(J)$ and number its vertices $1,\ldots,|X|$. There are $\Delta+1-\defi(J)\ge2(\Delta+1)-|V(J)|\ge |X|+3$ odd-class colors. Index $|X|+1$ of them modulo $|X|+1$. Whenever vertex $i$ has an odd-class color, give its color index $i$. This is possible since the exterior vertex colors are distinct. Color edge $ij$ by $i+j$ modulo $|X|+1$. At $i$ these colors are distinct and avoid $i$ since $j\ne0$. All boundary edges have even-class colors.

At $v\in V(J)$ the remaining palette has size $d_J(v)$. An odd color is excluded on its class, an even color on its class and one further vertex. Thus all request counts are even. At order $2\Delta-1$ the exterior is empty, so all edges of $Q$ are private and their colors may be assigned when needed.

\smallskip\noindent\textbf{Completing the inner edges.}
If $J$ satisfies the walk hypothesis, apply Lemma~\ref{src102} directly. Now suppose $|V(J)|\le(2-\gamma)\Delta$. Delete the vertices whose deficiency in $J$ exceeds $\sqrt\Delta$. There are at most $\sqrt\Delta$ of them since $\defi(J)\le\Delta$. The remaining minimum degree is at least $\Delta-2\sqrt\Delta$. By the bound on $|V(J)|$, Lemma~\ref{lem:walks}(1) gives at least $\gamma\Delta^2/4$ walks of length three between every two surviving vertices for sufficiently large $\Delta$. This verifies the hypothesis of Lemma~\ref{src102} with $b=\gamma/4$.
\end{proof}

\Needspace{5\baselineskip}
For an even-order core, we instead use one singleton class for each auxiliary edge. The following lemma also colors the exterior and, under an order bound, the core itself.
\begin{lemma}\label{src93}
Let $G$ be a graph with maximum degree at most $\Delta$ and order at most $2\Delta-1$. Let $J$ be an induced subgraph of $G$ of even order with $|V(J)|\ge\Delta+1$. Suppose $J$ is conformable relative to $\Delta$ and $\defi(J)\le\min\{2(\Delta+1)-|V(J)|,\Delta-1\}$. Let $Q$ consist of the boundary edges of $J$ and the $\Delta-d_G(v)$ private edges at each $v\in V(J)$. Assume the boundary has at most $\Delta-2$ edges and that, when $\defi(J)=2(\Delta+1)-|V(J)|\ge(\Delta+1)/2$, no vertex outside $J$ is incident with every edge of $Q$. Then a proper vertex-coloring of $G$ and a proper edge-coloring of $Q$, both from $[\Delta+1]$, can be chosen so that each edge of $Q$ avoids the colors of its original ends and the remaining palettes on $J$ are exact and even. Each vertex of $J$ excludes at most $\defi(J)+1$ colors, and each color is absent from at most two palettes on $J$. If $Z$ is a set of exterior vertices containing every exterior vertex incident with more than $(\Delta+1)/8$ boundary edges and $\Delta+1\ge12|Z|+16$, then these colors can be chosen so that all edges at $Z$ can also be colored.

For every $\lambda\in(0,1)$ there is $\Delta_0$ such that, if $\Delta\ge\Delta_0$ and the exterior has order at most $(1-\lambda)\Delta$, then these colors can be chosen to extend throughout the exterior.

For every $\gamma\in(0,1)$ there is $\Delta_1$ such that, if $\Delta\ge\Delta_1$, $\defi(J)\le\Delta-2$, and $|V(J)|\le(2-\gamma)\Delta$, then the inner edges can also be colored, provided that for even $\Delta$ the graph $J$ is not $K_{\Delta+1}$ with one edge subdivided once.
\end{lemma}
\begin{proof}

We construct the vertex-coloring of $J$ from pairs and singletons. We need exactly $\defi(J)$ singletons, one for each edge of $Q$. Start with a conformable coloring and let $s\le\defi(J)$ be its number of odd classes. Within each class, pair the vertices and leave one singleton if the class is odd. This gives $(|V(J)|+s)/2\le(|V(J)|+\defi(J))/2\le\Delta+1$ groups. If the sole deficient vertex $x$ is a singleton, pair it with a nonneighbor $y$, breaking the old pair at $y$ if necessary. Such a vertex exists because $d_{\overline J}(x)=|V(J)|-\Delta-1+\defi(J)>0$. This does not increase the singleton count. Split further pairs until exactly $\defi(J)$ singletons remain, retaining the pair at $x$ when it exists. Parity permits this, and $\defi(J)<|V(J)|$ ensures that at least one pair remains.

For the final assertion, the groups already suffice if $\delta(J)\ge3$. Thus suppose $N_J(x)=\{y,z\}$ for some $x$. We choose the groups so that $y,z$ receive different colors. Here $\defi(J)\le\Delta-2$, so $x$ is the only deficient vertex and $\defi(J)=\Delta-2$. Since $|V(J)|$ and $\defi(J)$ are even and $\defi(J)\le2(\Delta+1)-|V(J)|$, $\Delta$ is even and $|V(J)|$ is $\Delta+2$ or $\Delta+4$. At order $\Delta+2$, every vertex of $J-x$ has degree $\Delta$ except $y,z$, of degree $\Delta-1$. Thus $J-x=K_{\Delta+1}-yz$, giving the excluded subdivision.

At order $\Delta+4$, add $yz$ to $J-x$ if it is absent. The maximum degree remains at most $\Delta$, since $y,z$ each lost the edge to $x$. Lemma~\ref{lem:pairs} gives two independent pairs and otherwise singletons on its $\Delta+3$ vertices. Pair $x$ with a singleton outside $\{y,z\}$, which exists since the two pairs cover just four vertices. Use these three pairs and the $\defi(J)=\Delta-2$ remaining singletons in $J$. Since $yz$ was an edge when we chose the pairs, $y$ and $z$ lie in different classes.
Give the groups distinct colors. Each singleton color is allowed on an edge of $Q$ whose endpoint in $J$ lies outside its class, since the sole deficient vertex, if present, lies in a pair. These $\defi(J)$ colors form the set $I$ in Lemma~\ref{src91}. If some exterior vertex is incident with all $e(Q)\ge(\Delta+1)/2$ edges of $Q$, the excluded equality in the statement gives $(|V(J)|+\defi(J))/2<\Delta+1$, so an unused color is available at its center. Lemma~\ref{src91} colors $Q$ and the exterior vertices.

The vertex-coloring and the edge-coloring of $Q$ leave exact palettes on $J$, each excluding at most $\defi(J)+1$ colors. Pair and singleton colors are each excluded at two vertices, and unused colors nowhere. Since $|V(J)|$ is even, all request counts are even and each color is absent from at most two palettes.

In the exterior each color is forbidden at most twice, once on a vertex and once on a boundary edge. The boundary gives at most $\Delta-2$ additional exclusions in total. A vertex $x$ with exterior degree $d$ and exactly $d$ available colors has $\Delta-d$ boundary edges, so $d\ge2$. If $d\ge3$, each requested color is available at some neighbor of $x$, since at most two exterior vertices forbid it. For $d=2$ all boundary edges meet $x$, and its neighbors have distinct vertex colors. Thus Lemma~\ref{src51} colors the specified exterior stars.

To color all exterior edges, first color the stars centered at exterior vertices incident with more than $\sqrt\Delta$ boundary edges. There are at most $\sqrt\Delta$ such vertices, so Lemma~\ref{src51} applies for large $\Delta$. Each end of a remaining edge excludes its vertex color, at most $\sqrt\Delta$ boundary colors and at most $\sqrt\Delta$ colors on edges to the centers. Together the ends exclude at most $4\sqrt\Delta+2\le\lambda(\Delta+1)/100$ colors. Lemma~\ref{src52} finishes the exterior.

It remains to color the edges of $J$ under the hypotheses of the final assertion. In particular, $\defi(J)\le\Delta-2$, and when $\Delta$ is even, $J$ is not the excluded subdivided clique. Let $U$ consist of the vertices of inner deficiency greater than $\sqrt\Delta$, so $|U|\le\sqrt\Delta$. Apply Lemma~\ref{src51} to their stars. The additional exclusions total at most $\Delta-2$, and each color is forbidden at most twice. Every inner vertex has degree at least two. At a degree-two vertex the two neighbors are full in $J$ and have distinct vertex colors by our choice of pairs. Hence every requested color is available at some neighbor, as required.

\hypertarget{even-core-stars}{}On $J-U$ the palettes stay exact and even, since each colored edge removes two requests of its color. Each remaining vertex excludes at most $1+2\sqrt\Delta$ colors: its vertex color, its original exclusions, and colors on edges to $U$. Each color is absent from at most $2+\sqrt\Delta$ palettes: the original two and at most one per center. If $|V(J)|\le(2-\gamma)\Delta$, the walk estimate in the proof of Lemma~\ref{src92} gives at least $\gamma\Delta^2/4\ge(\gamma/16)|V(J-U)|^2$ walks of length three per ordered pair. Since $|V(J-U)|\ge\Delta/2$, both exclusion bounds meet the tolerance in Theorem~\ref{thm:palettes} for large $\Delta$. This completes the inner coloring.
\end{proof}

\subsection{Completing the palettes of an odd core}
Some colors may be excluded at too many vertices for the prescribed-palette theorem. We complete those colors first by the matchings from Theorem~\ref{src71}.
\begin{lemma}\label{src102}
For every $b>0$ and odd integer $\ell\ge3$ there is $\Delta_0$ with the following property. Let $\Delta\ge\Delta_0$ and let $H$ be a graph of odd order $n\le2\Delta-1$ with maximum degree at most $\Delta$ and $0\le\defi(H)\le n-\Delta-1$. Let $Y$ be a subset of the deficient vertices, with $|Y|\ge2$ or $Y$ equal to the whole deficient set of size at most one. Fix an extremal saturated $(\Delta+1)$-vertex-coloring supported on $Y$ and a legal assignment of omissions. Suppose that for every $u,v$ of degree at least $\Delta-\sqrt\Delta$ there are at least $b\Delta^{\ell-1}$ $(u,v)$-walks of length $\ell$ in $H$. If $n<2\Delta-1$, then $H$ has an edge-coloring with the prescribed palettes. If $n=2\Delta-1$, there is a choice of omissions for which $H$ has an edge-coloring with the resulting palettes.
\end{lemma}
\begin{proof}
We first complete the colors that are excluded at many vertices. We then color the stars at vertices of low degree so that we can apply the prescribed-palette theorem to the remaining graph. Let $\varepsilon\le1/8$ be a palette tolerance for length $\ell$ and density $b/2^\ell$. Set $T=\{v:d_H(v)\ge\Delta-\sqrt\Delta\}$ and $U=V(H)\setminus T$. Then $|U|\le\sqrt\Delta$ by the deficiency bound. If $n=2\Delta-1$, choose the omissions by Lemma~\ref{src72}. If $n<2\Delta-1$, keep the given assignment. Let $W_i$ be the augmented class of color $i$. Call color $i$ large if $|W_i|\ge\varepsilon n/8$. The choice of omission vertex does not affect $|W_i|$. There are at most $16/\varepsilon$ large colors, since $\sum_i|W_i|=n+\defi(H)\le2n$. Let $h$ denote their number.

For any subgraph $D$ of maximum degree at most $h$, deleting $U$ and $E(D)$ destroys at most
\[
 \bigl((\ell-1)\sqrt\Delta+\ell h\bigr)(2\Delta)^{\ell-2}
 \le b\Delta^{\ell-1}/2
\]
walks of length $\ell$ between vertices of $T$, by Lemma~\ref{lem:walks}(2) and the choice of sufficiently large $\Delta$. Thus at least $(b/2^\ell)n^{\ell-1}$ survive. First take $D$ empty. Since $|U|\le\sqrt\Delta$, Theorem~\ref{src71} applies with $T$, $\beta=\varepsilon/8$ and density $b/2^\ell$. For each of the $h$ large colors $i$, give color $i$ to the edges of its perfect matching in $H-W_i$. This satisfies every request for $i$. Let $Q$ be the union of these edge-disjoint matchings. Then $\Delta(Q)\le h$.

Call a color active if some vertex still requests it. Before coloring the stars at $U$, we check that each vertex requesting an active color has a neighbor that also requests it. An odd class contains at least one vertex and an even class at least two. The number of vertices in excess of these minima is $|V(H)|-(\Delta+1)-\defi(H)\le\Delta-2-\defi(H)$. At large order each completed class accounts for at least four excess vertices, and an active class accounts for at least $|W_i|-3$. Hence $\defi(H)\le\Delta-2-4h$ and $|W_i|\le\Delta+1-\defi(H)-4h$. If $h>0$, the minimum remaining degree is at least $\Delta-\defi(H)-h>|W_i|$, so each requested active color is available at a neighbor. When $h=0$, Lemma~\ref{src72} gives the same conclusion. An assignment can fail only at order $2\Delta-1$, where we chose the omissions by that lemma.

Apply Lemma~\ref{src51} to $H-E(Q)$ with the $r=\Delta+1-h$ remaining colors and centers $U$. The additional exclusions total at most $\defi(H)\le r-3$. Each remaining color is excluded only on the corresponding set $W_i$, of size less than $\varepsilon n/8<r/8$. Every vertex outside $U$ has at most $\sqrt\Delta<r/8$ additional exclusions, and $r\ge12\sqrt\Delta+16$ for large $\Delta$.

After coloring these stars the remaining graph is $H[T]-E(Q)$. Its palettes are exact and even, since a colored edge removes two requests and a completed center has none left. Each remaining vertex excludes at most $1+2\sqrt\Delta$ colors, and each active color is absent from at most $\varepsilon n/8+\sqrt\Delta$ remaining palettes. Both are at most $\varepsilon|T|$ for large $\Delta$, since $|T|\ge n-\sqrt\Delta$. The same walk count with $D=Q$ gives the required density on $T$. Theorem~\ref{thm:palettes} completes the coloring.
\end{proof}

\subsection{Completion of the proof}
\begin{proof}[Proof of Theorem~\ref{thm:one}]
We shall add or remove a small number of vertices of $W$ and show that there are still enough walks in the resulting core to apply Theorem~\ref{thm:palettes}. By decreasing $c$ and $b$, we may assume $0<c,b\le1/2$. By Lemma~\ref{lem:conformability}\ref{lem:padding}, add isolated vertices to reach order $2\Delta-1$. This preserves admissibility and the hypotheses on $W$.

\smallskip\noindent\textbf{Step 1. Preserving the walk count.}
Take $0<\alpha\le\min\{1/6,c/4,b/(\ell 2^\ell)\}$. Suppose $|W'\oplus W|\le\alpha\Delta$ and $\delta(G[W'])\ge\Delta/2$. For endpoints in $W\cap W'$, deleting $W\setminus W'$ destroys at most
\[
 (\ell-1)\alpha\Delta(2\Delta)^{\ell-2}\le b\Delta^{\ell-1}/2
\]
walks of length $\ell$, by Lemma~\ref{lem:walks}(2). For $x\in W'$, we have $d_G(x,W\cap W')\ge\delta(G[W'])-|W'\setminus W|\ge\Delta/3$. Taking the first and last neighbors there gives, by Lemma~\ref{lem:walks}(3), at least $(\Delta/3)^2b\Delta^{\ell-1}/2\ge (b/32)\Delta^{\ell+1}$ walks of length $\ell+2$ between any two vertices of $W'$. Since $|W'|\le2\Delta$, the palette theorem applies to this walk bound with density $b/2^{\ell+6}$. Denote its tolerance by $\varepsilon$.

\smallskip\noindent\textbf{Step 2. Choosing a nearby core.}
Form the auxiliary graph of $W$. Its degrees on $W$ sum to $\defi(G[W])\le\eta\Delta^2$, and its degrees on original vertices outside $W$ sum to at most the same amount. Allow a vertex to change sides only if its degree in this initial auxiliary graph exceeds $\sqrt{\eta}\Delta$. There are at most $2\sqrt{\eta}\Delta$ such vertices. Choose $S$ minimizing $\defi(G[S])$ subject to these restrictions, and let $Q$ be its auxiliary graph. By the \hyperlink{one-vertex-boundary}{boundary formula}, every movable vertex has auxiliary degree at most $\Delta/2$. A fixed vertex has gained at most $2\sqrt{\eta}\Delta$ incidences, so its auxiliary degree is at most $3\sqrt{\eta}\Delta\le\Delta/2$ for sufficiently small $\eta$.

If $e(Q)>p(S)$ and $2\Delta(Q)>e(Q)+p(S)$, make the one-vertex move from the boundary formula. In this case use $S,Q$ for the resulting core and its auxiliary graph. Let $X=V(G)\setminus S$. In all cases
\[
 |S\oplus W|\le2\sqrt{\eta}\Delta+1\le\alpha\Delta/2,\qquad |S|\ge(1+c/2)\Delta .
\]
Without a last move, $e(Q)\le\defi(G[W])$ and $\Delta(Q)\le\Delta/2$. After a last move, $e(Q)<p(S)$. We choose $\eta$ after fixing the constants in the coloring lemmas, and then take $n_0$ sufficiently large.

\smallskip\noindent\textbf{Step 3. Completing the small-deficiency case.}
Suppose $e(Q)\le p(S)$. Set $J=G[S]$ and $U=\{v\in S:d_J(v)<\Delta-\sqrt\Delta\}$. For odd $|S|$, Lemma~\ref{src92} colors the exterior and prepares the inner palettes. Lemma~\ref{src102} completes them once we count walks between the vertices outside $U$.

For even $|S|$, we have $\defi(J)=e(Q)\le p(S)=|X|+3\le\Delta-2$, since $|S|\ge(1+c/2)\Delta$. Thus $J$ has a full vertex and is conformable by admissibility, which also excludes the subdivided clique. The excluded exterior star in Lemma~\ref{src93} would require both $\Delta(Q)>\Delta/2$ and $e(Q)=p(S)$, contrary to Step~2. The exterior has order at most $(1-c/2)\Delta$. Apply Lemma~\ref{src93} to color it and use its \hyperlink{even-core-stars}{inner star coloring} at $U$. On $J-U$ the palettes are exact and even. Each vertex excludes at most $1+2\sqrt\Delta$ colors, and each color is absent from at most $2+\sqrt\Delta$ palettes.

In both cases $\defi(J)\le\Delta$, so $|U|\le\sqrt\Delta\le\alpha\Delta/2$. Thus $W'=S\setminus U$ satisfies $|W'\oplus W|\le\alpha\Delta$ and $\delta(G[W'])\ge\Delta-2\sqrt\Delta\ge\Delta/2$. Step~1 supplies the walks for Lemma~\ref{src102} in the odd case and for Theorem~\ref{thm:palettes} in the even case, where both exclusion bounds are at most $\varepsilon|W'|$.

\smallskip\noindent\textbf{Step 4. Completing the remaining case.}
Here $p(S)<e(Q)$, $2\Delta(Q)\le e(Q)+p(S)$, and no last move occurred. Choose $0<\beta<\min\{1/100,\varepsilon/10,c/1000\}$ and set $\gamma=\beta/10^4$. Apply Corollary~\ref{src84} with error $\beta$ and order margin $\gamma$. For $|X|\le\gamma\Delta$ take star threshold $\tau=\beta$, so that its small-exterior condition holds. Otherwise take threshold $\tau=\gamma^2/100$. Both $|X|$ and $|S|-\Delta-1$ are then at least $\gamma\Delta$. In both cases $\Delta(Q)\le\Delta/2$, $e(Q)\equiv p(S)\pmod2$, and we choose $\eta$ below the two deficiency tolerances of the corollary.

Let $W'$ be the remaining low inner vertices. At most $e(Q)/(\tau\Delta)$ inner vertices are high, since their auxiliary degrees sum to $e(Q)$. Choose $\eta$ small enough that $\eta/\tau\le\alpha/2$ for both thresholds. Then $|W'\oplus W|\le\alpha\Delta$ and $|W'|\ge\Delta$. Every colored inner edge has a high endpoint, so the remaining inner graph is exactly $G[W']$. Its palettes are exact and even by the corollary. Each degree is the number of requested colors at that vertex, at least $\Delta+1-(\tau+\beta)\Delta\ge\Delta/2$. Each vertex excludes at most $(\tau+\beta)\Delta\le\varepsilon|W'|$ colors, and each color is absent from at most that many palettes. Thus Step~1 and the palette theorem color the inner graph.

When $|X|\le\gamma\Delta$, every exterior vertex was high, so its edges are already colored. In the other case the exterior has order at most $(1-c/2)\Delta$, and each remaining exterior edge excludes at most $(2\tau+\beta)\Delta<c(\Delta+1)/200$ colors. Lemma~\ref{src52} with margin $c/2$ finishes the exterior. Discarding the private edges and added isolated vertices gives the required total coloring.
\end{proof}

\section{Proof of Theorem~\ref{thm:bip}: a bipartite core}\label{sec:bipartite}

To balance the requests for each color on the two sides of a bipartite core, we first balance the signed incidence counts of the colors. We also control the size of each color class so that few vertices exclude its color.

\begin{lemma}[Signed incidences and class sizes]\label{lem:signed-size-balance}
Let $r$ be a positive integer, let $G$ have a proper edge-coloring from $[r]$, and let $A,B\subseteq V(G)$ be disjoint. Then $G$ has a proper edge-coloring from $[r]$ with color classes $M_1,\ldots,M_r$ such that their signed sums
\[
 s_i=|V(M_i)\cap A|-|V(M_i)\cap B|
\]
satisfy $|s_i-s_j|\le2$ and $\bigl||M_i|-|M_j|\bigr|\le3$ for all $i,j\in[r]$.
\end{lemma}
\begin{proof}
Choose a proper edge-coloring minimizing $\sum_i s_i^2$ and, subject to this, $\sum_i|M_i|^2$. The components of $M_i\cup M_j$ are alternating paths and even cycles. For each such component $D$, let $\omega_D$ be its contribution to $s_i-s_j$. Only path endpoints contribute, so $|\omega_D|\le2$. Interchanging $i,j$ on $D$ transfers $\omega_D$ units of signed sum from $i$ to $j$.

If $s_i-s_j>2$, some $\omega_D$ is positive. Since $0<\omega_D<s_i-s_j$, the interchange decreases $s_i^2+s_j^2$. Hence $|s_i-s_j|\le2$ for every pair.

It remains to bound the differences between the class sizes. We may switch a group of components if this preserves $s_i,s_j$ or exchanges them. To find such groups, adjoin $s_j-s_i$ to the integers $\omega_D$. These terms sum to zero. We partition them into zero-sum groups of at most three terms. Indeed, first remove zeros and opposite pairs. If any terms remain, they are all $1$ and $-2$, or all $-1$ and $2$, and form zero-sum triples. In a group the actual component contributions therefore sum to either $0$ or $s_i-s_j$, according as the extra term is absent or present. Interchanging the colors on those components preserves $s_i,s_j$ or exchanges them.

If $|M_i|-|M_j|\ge4$, some group contains more $i$-edges than $j$-edges. Its excess is at most three, since each alternating component contributes at most one. Interchanging on this group decreases $|M_i|^2+|M_j|^2$ and preserves $s_i^2+s_j^2$, contrary to the second minimum.
\end{proof}

\begin{proof}[Proof of Theorem~\ref{thm:bip}]
We construct a total $(\Delta+1)$-coloring of $G$. We start with a maximum edge cut and distinguish two cases according to the number of missing crossing edges. If few crossing edges are missing, we use perfect matchings to color the last stars. In the other case we choose the vertex colors so that each color is requested equally often on the two sides of the remaining bipartite graph.

Let $\varepsilon>0$ and $m_0$ be the tolerance and order threshold in the bipartite case of Theorem~\ref{thm:palettes}, for length three and walk density $1/2$. Fix
\[
 \beta=\min\{\varepsilon/100,1/100\},\qquad
 \tau=\beta^3/10^6,\qquad \eta=\tau^4/2 .
\]
Choose $n_0$ large enough that the degree hypothesis gives $\Delta\ge\max\{100/\beta,2m_0,\tau^{-4}\}$, and let $G$ satisfy the hypotheses of the theorem.

\smallskip\noindent\textbf{Step 1. Choosing a maximum edge cut.}
Add isolated vertices to obtain order $2\Delta-1$, preserving the given edge cut and creating no new $\Delta$-regular component. Let $A,B$ be the sides of a maximum edge cut, with $|A|\ge|B|$. Since $(1-\eta)\Delta^2\le e_G(A,B)\le\Delta\min\{|A|,|B|\}$, we have $|A|,|B|\ge(1-\eta)\Delta$. Write
\[
 |A|=\Delta+c-1,\qquad |B|=\Delta-c,
 \qquad 1\le c\le\eta\Delta,
\]
and let $m=|A|\,|B|-e_G(A,B)\le\eta\Delta^2$ be the number of missing crossing edges. Moving a vertex to the other side cannot increase the size of the edge cut, so every internal degree is at most $\Delta/2$.

Attach $\Delta-d_G(v)$ private omission edges at each original vertex $v$. For an original vertex $v$, let $g_v$ be its internal degree plus its deficiency, or equivalently $\Delta$ minus its crossing degree. Let $h_v$ count its missing crossing neighbors. Then
\[
 g_v=c+h_v\quad(v\in A),\qquad
 g_v=1-c+h_v\quad(v\in B).
\]
Summing on the two sides gives
\[
 \sum_{v\in A}g_v=c|A|+m,\qquad
 \sum_{v\in B}g_v=m-(c-1)|B|.
\]
In particular $m\ge(c-1)|B|$. Counting all crossing incidences gives
\[
 \sum_v g_v=(2\Delta-1)\Delta-2e_G(A,B)\le 2\eta\Delta^2=\tau^4\Delta^2 .
\]

For the initial edge-coloring, partition the $\Delta+1$ colors into two sets $I_1$ and $I_2$ with
\[
 |I_1|=\min\{\lceil\Delta/2\rceil,m+1\},\qquad |I_2|=\Delta+1-|I_1|.
\]
If $|I_1|<\lceil\Delta/2\rceil$, then $m=|I_1|-1<\Delta/2<|B|$. Thus $m\ge(c-1)|B|$ forces $c=1$ and $g_v\le m+1=|I_1|$ for every $v$. In particular every internal degree is at most $|I_1|$ in this case and also when $|I_1|=\lceil\Delta/2\rceil$, by the choice of a maximum edge cut.

\smallskip\noindent\textbf{Step 2. The case $|I_1|\le\beta\Delta$.}
Here $|I_1|=m+1$, $|A|=\Delta$ and $|B|=\Delta-1$.
Set $T=\{v\in B:d_G(v,A)<|A|\}$. Then $|T|\le m$.
Every vertex of $B\setminus T$ is adjacent to all of $A$ and already has degree $\Delta$.
We color the stars centered at the vertices of $B\setminus T$ last.

Give the internal and private edges on $B$ distinct colors in $I_2$.
These edges have $m$ incidences with vertices of $B$, counting two for each internal edge and one for each private edge.
For each $j\in I_2$, let $b_j\le2$ count the incidences on edges of color $j$.
Color $1+b_j$ vertices of $A$ with $j$.
These sizes sum to $|I_2|+m=\Delta$. Lemma~\ref{src41} gives independent classes,
since the internal maximum degree in $A$ is at most $m+1$ and $6(m+1)<\Delta$.
Give the vertices of $T$ distinct vertex colors in $I_1$.

Color the internal and private edges on $A$ from $I_1$.
An internal edge $uv$ meets at most $g_u+g_v-2=h_u+h_v\le m$ other edges there,
so color the internal edges greedily and then the private edges, using $g_u\le |I_1|$.
By Lemma~\ref{lem:signed-size-balance} the numbers $c_i$ of original endpoints
in these colors can be made to differ by at most two.
Their mean is $(\Delta+m)/(m+1)\ge1/\beta$, so every $c_i\ge2$.
When $m\ge1$ this mean is at most $(\Delta+1)/2$, hence $c_i\le\Delta/2+3$.

Color the crossing stars at $T$ in turn. At a center, match its crossing
neighbors to its unused colors. Both sets have size at least $\Delta-m$,
as the private edges complete its degree to $\Delta$. A neighbor excludes
at most $1+(m+1)+|T|$ colors from its vertex, its previously colored edges in
$A$ and the earlier stars. At most $\Delta/2+3+|T|$ neighbors exclude any given color. This follows from the bounds on $c_i$ and $1+b_j$, since each earlier star uses a color at most once.
If there is a star then $m\ge1$, and the two bounds sum to less than $\Delta-m$.
The Hall criterion following Lemma~\ref{src41} gives the required matching.

It remains to color the vertices of $B\setminus T$ and their incident edges. For each such vertex we need a different color on every edge to $A$ and one further color for the vertex itself. Form a bipartite graph between $A$ and the $\Delta+1$ colors, joining each vertex to the colors it still requests. Each vertex of $A$ has degree $|B\setminus T|$. Each color $j\in I_2$ has the same degree, since it occurs on $|T|-b_j$ crossing edges and $1+b_j$ vertices of $A$. Each $i\in I_1$ occurs on at least $|T|-1$ crossing edges and at $c_i\ge2$ other vertices of $A$, so its degree is at most $|B\setminus T|$.

Add one vertex on the side containing $A$. Join it to each color by as many edges as that color needs to reach degree $|B\setminus T|$. The two sides now have the same size. Comparing their degree sums shows that the new vertex also has degree $|B\setminus T|$. Repeated applications of Hall's theorem decompose the resulting regular bipartite multigraph into perfect matchings, one for each $v\in B\setminus T$. In the matching assigned to $v$, give each edge $vx$ the color matched to $x$, and give $v$ the color matched to the new vertex. This vertex color lies in $I_1$, since the new vertex has no neighbor in $I_2$. All vertex colors on $A$ lie in $I_2$.

\smallskip\noindent\emph{The remaining case $|I_1|>\beta\Delta$.}
Both color sets now have at least $\beta\Delta$ colors.

The choice of the constants gives $1,c\le\tau^4\Delta$. Let $U=\{v:g_v>\tau\Delta\}$. Since $\sum_vg_v\le\tau^4\Delta^2$, $|U|\le\tau^3\Delta$.
Write $A_0=A\setminus U$ and $B_0=B\setminus U$. Call the vertices of $U$ exceptional and those of $A_0\cup B_0$ ordinary.

Let $J$ consist of the internal edges, the private edges, and the crossing edges meeting $U$, together with a new vertex $z$ and the edges $zv$ for $v\in U$. Since $d_J(v)=\Delta+1$ at each $v\in U$, a proper $(\Delta+1)$-edge-coloring lets $v$ receive the color of $zv$ as its vertex color, avoiding all other incident colors. Properness at $z$ makes these vertex colors distinct. The edge count and degrees outside $U$ satisfy
\[
 e(J)\le\tau^4\Delta^2+|U|\Delta+|U|\le3\tau^3\Delta^2,
 \qquad d_J(v)\le\tau\Delta+|U|\quad(v\notin U).
\]
The degree estimate includes private leaves and $z$, using $1\le\tau^4\Delta$ and $d_J(z)=|U|$.

Let $d=|A_0|-|B_0|$. For a proper edge-coloring of $J$, write $M_i$ for the matching of color $i$. Before assigning vertex colors to the ordinary vertices, the number of color-$i$ requests on $A_0$ minus the number on $B_0$ is
\[
 t_i=d-|V(M_i)\cap A_0|+|V(M_i)\cap B_0|.
\]
Thus the \emph{signed demand} $t_i$ is $d$ minus the signed incidence sum of $M_i$. If $t_i>0$, using vertex color $i$ on $t_i$ vertices of $A_0$ cancels this difference. If $t_i<0$, we use it on $-t_i$ vertices of $B_0$. In one parity case we will also use a color with $t_i=0$ on a nonadjacent pair, one vertex on each side.

At each ordinary vertex the number of requests is one plus its uncolored crossing degree. Every uncolored edge contributes one on each side, so subtracting the two request totals gives
\begin{equation}\label{eq:signed}
 \sum_i t_i=|A_0|-|B_0|.
\end{equation}
When no pair is reserved, it suffices to arrange that $\sum_i|t_i|=|A_0|+|B_0|$. Together with the preceding identity this gives $\sum_{t_i>0}t_i=|A_0|$ and $\sum_{t_i<0}(-t_i)=|B_0|$. If we reserve a pair, the corresponding totals for the colors with nonzero demand must be $|A_0|-1$ and $|B_0|-1$.

\smallskip\noindent\textbf{Step 3. Assigning edges to the two color sets.}
Write $q=\Delta+1$. Assign the edges of $J$ to $I_1,I_2$, putting exactly $|I_1|$ edges at each $u\in U$ in $I_1$. Give each vertex in $A_0$ weight $1$, each vertex in $B_0$ weight $-1$, and every other vertex of $J$ weight zero. The weight of an edge is the sum of the weights of its ends. Let $\omega$ be the sum of the weights of the edges assigned to $I_1$. Then $\sum_{i\in I_1}t_i=|I_1|d-\omega$. We seek $\omega=|B_0|+|I_1|d$, since this gives total demands $-|B_0|$ in $I_1$ and $|A_0|$ in $I_2$ by~\eqref{eq:signed}. Step~4 will give each individual demand the required sign.

\smallskip\noindent\emph{An assignment reaching or exceeding the target.}
Start with all internal and private edges in their own side's set
and each edge $uz$ in the opposite set. Count all original ends of edges in $I_1$ with sign $+1$ on $A$ and $-1$ on $B$. Once each vertex of $U$ has exactly $|I_1|$ incident edges assigned to $I_1$, the ends in $U$ contribute $|I_1|(|U\cap A|-|U\cap B|)$, so the target for this count is $|B_0|+|I_1|(|A|-|B|)$. Initially the count is $c|A|+m-|U\cap B|$, and assigning crossing edges leaves it unchanged. Since $|B|=|B_0|+|U\cap B|$, the amount available above the target is, with $r=|I_1|-c$,
\[
 c|A|+m-|B|-|I_1|(|A|-|B|)=m-r+(c-1)(c+\Delta-2|I_1|)\ge m-r\ge0.
\]
Here $2|I_1|\le\Delta+1$ and $m\ge |I_1|-1$. Also $r>6|U|+1$, since
$|I_1|>\beta\Delta$, $c,1\le\tau^4\Delta$, and $|U|\le\tau^3\Delta$.

At $u\in U$, let $I_u$ be $I_1$ if $u\in A$ and $I_2$ if $u\in B$. Step~1 gives $d_{\rm in}(u)\le |I_1|\le |I_u|$, where $d_{\rm in}(u)$ is its internal degree.

If $U\ne\varnothing$, choose a vertex of $U$ with the most missing crossing neighbors and assign every crossing edge within $U$ at this vertex to the other end's set. Assign the other crossing edges within $U$ arbitrarily. Let $k_u\le |U|$ count the edges so assigned to $u$'s own set.

At $u$ move $(g_u+k_u-|I_u|)^+$ internal or private edges to the other set, taking private edges first. At most $(d_{\rm in}(u)+k_u-|I_u|)^+\le k_u$ internal edges move. If any are needed, $d_{\rm in}(u)>|I_u|-|U|>2|U|$, so we can choose them all with their other ends outside $U$. Thus a transfer at $u$ uses no edge needed at another center. When we move edges at $u$, exactly $|I_u|$ incident edges remain assigned to its side's color set. If none is needed, the opposite set holds at most $|U|+1$ edges, including $uz$. The unassigned crossing edges at $u$ fill the remaining places.

Let $T$ consist of the vertices at which we moved an edge to the other set. Moving a private edge decreases the signed count by one, and moving an internal edge decreases it by two. At $u\in T$ the decrease is at most $h_u-r+2k_u$, by $g_u\le c+h_u$ and $|I_u|\ge |I_1|$. If $T=\{u\}$, either $k_u=0$ or another vertex has at least $h_u$ missing crossing neighbors. In the latter case $2h_u\le m+1$, since two vertices share at most one missing edge. Thus $h_u+2k_u\le m$ in either case, using $m\ge r>6|U|+1$. If $|T|\ge2$, only missing edges with both ends in $T$ are counted twice, so $\sum_{u\in T}h_u\le m+|U|\,|T|$. The total decrease is at most
\[
 m-|T|(r-3|U|)\le m-r .
\]
The same bound holds for $|T|\le1$. Hence $\omega\ge |B_0|+|I_1|d$.

\smallskip\noindent\emph{Attaining the target.}
We next find an assignment below the target and determine which intermediate weights are possible. Keep the assignments of edges with both ends in $U$. We may reassign all other edges, including each $uz$. Each $u\in U$ has at most $(1-\tau)\Delta$ ordinary neighbors on either side, by its crossing degree $\Delta-g_u$ and its internal degree at most $\Delta/2$. For each $I\in\{I_1,I_2\}$, at least $|I|-|U|\ge (|I|/q)(1-\tau)\Delta$ places remain in $I$. At each $u\in U$, fill the remaining places in $I_1$ with the available edges of least weight. This takes at least a fraction $|I_1|/q$ of the negative ends and leaves at least a fraction $|I_2|/q$ of the positive ends. Among edges with no end in $U$, assign those of negative weight to $I_1$ and those of positive weight to $I_2$. The edge weights in $J$ sum to $\Delta d$, so $\omega\le |I_1|\Delta d/q$, below the target by $(|I_1|\,|A_0|+|I_2|\,|B_0|)/q>1$.

At each star, order the unfixed edges by increasing weight. Starting with the lightest edges assigned to $I_1$, exchange consecutive edges until the heaviest edges are assigned to $I_1$. The weight of each unfixed edge at $u$ is $-1$, $0$, or $1$. The edge $uz$ has weight zero, so consecutive edges in this order differ in weight by at most one. Thus the attainable star weights form an integer interval. If the star has an ordinary neighbor, the interval contains two consecutive values, since each set receives an unfixed edge. A private edge at an ordinary vertex has weight $1$ or $-1$, so assigning it to one color set or the other also gives two consecutive values. Changing the assignment of an internal edge between ordinary vertices changes the weight by two. The star contributions and the private edges at ordinary vertices give an interval of consecutive integers. If it contains at least two integers, including or excluding an edge of weight $2$ or $-2$ extends that interval without a gap. Thus every integer between the two bounds is attainable.

It remains to consider the case in which no ordinary vertex has a private edge or a neighbor in $U$. The ordinary vertices induce a single $\Delta$-regular component, since each such component has at least $\Delta+1$ vertices and $|V(G)|=2\Delta-1$. An edge of $G[A_0]$ assigned to $I_1$ contributes two to $\omega$, and an edge of $G[B_0]$ assigned to $I_1$ contributes minus two. These assignments are independent. Thus the possible values of $\omega$ are precisely the even integers from $-2e(G[B_0])$ to $2e(G[A_0])$. This interval stays the same if we change the sizes of the color sets while keeping both larger than $|U|$. Indeed, at each $u\in U$ only the edges to other vertices of $U$ are fixed. Its private edges and $uz$ can fill the remaining places without changing $\omega$. The preceding bounds place the target in this interval. Hence we can attain it whenever it is even. If the target and $d$ are both odd, move one color from $I_1$ to $I_2$ if $d>0$, and from $I_2$ to $I_1$ if $d<0$. The target decreases by $|d|$ and is now even. The lower end of the interval is still at most $|I_1|\Delta d/q$, which is below the new target by $(|I_1|\,|A_0|+|I_2|\,|B_0|)/q>1$.

It remains to consider the case in which $d$ is even and $|B_0|$ is odd. Both sides of the component then have odd order. As the component is conformable and regular of even order, its vertex classes in a conformable coloring split into independent pairs. Some pair $u,v$ crosses the sides. Reserve it and take $|I_1|=\lceil\beta\Delta\rceil$ for $d\ge0$ and $|I_1|=q-\lceil\beta\Delta\rceil$ for $d<0$. This choice only lowers $|B_0|+|I_1|d$ and leaves one color set large enough to color the pair in Step~4. The even target $|B_0|-1+|I_1|d$ is still above the lower bound. It gives total demands $-(|B_0|-1)$ and $|A_0|-1$. Each individual demand is even, since $d$ is even and ordinary internal edges have weight $\pm2$.

\smallskip\noindent\textbf{Step 4. Coloring the two assigned subgraphs.}
In all cases both sets have at least $1+\beta\Delta/2$ colors, and
hence at most $(1-\beta/2)\Delta$. The ordinary side sizes satisfy
\[
 (1-2\tau^3)\Delta\le |A_0|,|B_0|\le(1+\tau^3)\Delta
\]
by $c,1\le\tau^4\Delta$ and $|U|\le\tau^3\Delta$.

For each $I\in\{I_1,I_2\}$, color the assigned subgraph as follows. Outside $U$ every degree is at most $(\tau+\tau^3)\Delta<|I|/4$. First color the edges inside $U$ greedily, using $|I|>2|U|$. At each $u\in U$ in turn, match its remaining edges to the colors unused there. Both sets have the same size, at least $|I|-|U|$, since its assigned degree is $|I|$. Each other endpoint forbids at most $|U|$ colors from earlier stars, and each earlier star forbids a given color at only one endpoint. Since $2|U|<|I|-|U|$, the Hall criterion following Lemma~\ref{src41} supplies the matching. The remaining edges have both ends of degree less than $|I|/4$ and can be colored greedily.

Apply Lemma~\ref{lem:signed-size-balance} to each assigned subgraph with signed sets $A_0,B_0$. The mean demands are $-|B_0|/|I_1|$ and $|A_0|/|I_2|$, with $|B_0|,|A_0|$ replaced by $|B_0|-1,|A_0|-1$ when a pair was reserved. By the bounds on the sizes of the sides and the color sets, both means have absolute value strictly between one and $4/\beta$. Within either color set the integer demands differ by at most two. A positive demand in $I_1$ would force every demand there to be at least $-1$, contrary to its mean. Similarly, every demand in $I_2$ is nonnegative. In both sets $|t_i|\le4/\beta+2<5/\beta$.

Suppose we reserved the nonadjacent pair $u,v$. The $q-\lceil\beta\Delta\rceil$ colors in the larger set have even demands of the same weak sign and mean magnitude less than two. Each of these demands therefore has absolute value zero or two. At least $q-\lceil\beta\Delta\rceil-(1+\tau^3)\Delta/2>2\tau\Delta$ have demand zero. Since $u,v$ have no neighbors in $U$ and together meet at most $2\tau\Delta$ internal edges, give them a common zero-demand color missing at both.

The numbers of edges per color within each set differ by at most three. Since $e(J)\le3\tau^3\Delta^2$ and $\min\{|I_1|,|I_2|\}\ge\beta\Delta/2$, each color appears on at most $6\tau^3\Delta/\beta+3\le\tau^2\Delta$ edges. The last inequality uses $\tau\le\beta/9$ and $1\le\tau^4\Delta$.

\smallskip\noindent\textbf{Step 5. Assigning vertex colors and completing the palettes.}
Give each $u\in U$ the color $i$ of $zu$. These vertex colors are distinct because all the edges $zu$ meet at $z$. If $t_i\ne0$, choose $|t_i|$ nonneighbors of $u$, one at a time, on the side prescribed for color $i$. Use only vertices of internal degree at most $\tau^2\Delta$. At most $\tau^2\Delta$ vertices exceed this bound, since all internal degrees sum to at most $\sum_v g_v\le\tau^4\Delta^2$. Step~3 gives at least $(\tau-2\tau^3)\Delta$ ordinary nonneighbors. Among them exclude the vertices above this degree bound, the ends of color-$i$ edges, all vertices already chosen, the vertex of the reserved pair on this side, if a pair was reserved, and the internal neighbors of earlier choices for $i$. At most
\[
 3\tau^2\Delta+5|U|/\beta+1+(5/\beta)\tau^2\Delta
 <(\tau-2\tau^3)\Delta
\]
vertices are excluded, using $|U|\le\tau^3\Delta$ and $\tau=\beta^3/10^6$. Thus every choice is possible and its color class is independent.

Assign the remaining colors independently on each side by Lemma~\ref{src41}, with multiplicities $|t_i|\le5/\beta$. All colors used on $U$ have already received their required vertices. After removing these vertices and the reserved pair, if present, each side has at least $\min\{|A_0|,|B_0|\}-5|U|/\beta-1>3\Delta/4$ positions left. A position forbids at most $\tau\Delta+|U|$ incident colors, at most $2\tau^2\Delta$ positions forbid any given color, and the internal maximum degree is at most $\tau\Delta$. The exclusion bound in the lemma is therefore at most
\[
 \frac5\beta(\tau\Delta+|U|)+2\tau^2\Delta+\frac{10}\beta\tau\Delta
 \le(20\tau/\beta+2\tau^2)\Delta<\Delta/2.
\]
This gives independent classes of the required sizes.

Only the edges of $R=G[A_0,B_0]$ remain uncolored. For each $v\in V(R)$, its vertex color and its $\Delta-d_R(v)$ colored incident edges leave $|\Pal(v)|=(\Delta+1)-1-(\Delta-d_R(v))=d_R(v)$. Before assigning the ordinary vertex colors, the excess of color-$i$ requests on $A_0$ over those on $B_0$ was $t_i$. For $t_i\ne0$, assigning color $i$ to $|t_i|$ vertices on the prescribed side removes this excess. The reserved pair, if present, removes one request from each side for its color.

A vertex excludes at most $\tau\Delta+|U|+2\le2\tau\Delta$ colors. A color occurs on at most $\tau^2\Delta$ edges of $J$ and at most $5/\beta+1$ original vertices, including its possible exceptional vertex or its reserved pair. Thus at most $2\tau^2\Delta+5/\beta+1\le3\tau^2\Delta$ vertices exclude it, since $\tau^4\Delta\ge1$.

To apply the bipartite case of Theorem~\ref{thm:palettes}, let $n'=\max\{|A_0|,|B_0|\}$. Then $\Delta/2\le n'\le(1+\tau^3)\Delta$ and $\delta(R)\ge(1-2\tau)\Delta\ge(1-3\tau)n'$. Lemma~\ref{lem:walks}(1) gives at least $(1-3\tau)(1-6\tau)(n')^2\ge(n')^2/2$ walks of length three between any two vertices on opposite sides. Both exclusion bounds are at most $6\tau n'\le\varepsilon n'$. Since $n'\ge m_0$, Theorem~\ref{thm:palettes} colors $R$. Discard the private edges and the edges at $z$ to recover the total coloring of $G$.\qedhere

\end{proof}

\smallskip\noindent\textbf{AI Statement.} The authors provided key mathematical ideas, including the edge-addition process, and directed the development of the proofs. ChatGPT 6 Astra assisted in developing the arguments and polishing the draft under the authors' continuous input and direction. The authors take full responsibility for the content of this paper.

\end{document}